\documentclass[letterpaper]{article} 
\PassOptionsToPackage{dvipsnames}{xcolor}
\usepackage{aaai2027}  
\usepackage[hyphens]{url}  
\usepackage{graphicx} 
\usepackage{natbib}  
\usepackage{caption} 
\usepackage{algorithm}
\usepackage{algpseudocode}

\usepackage{newfloat}
\usepackage{listings}
\DeclareCaptionStyle{ruled}{labelfont=normalfont,labelsep=colon,strut=off} 
\floatstyle{ruled}
\newfloat{listing}{tb}{lst}{}
\floatname{listing}{Listing}

\usepackage{booktabs}

\usepackage{amsmath,amssymb,amsfonts,amsthm}  
\usepackage{bm} 
\usepackage{array}
\usepackage{tabularx}

\usepackage{multirow}
\usepackage{colortbl}
\usepackage{xcolor}
\usepackage{siunitx}
\usepackage{threeparttable}

\usepackage{subcaption}
\usepackage{enumitem}
\usepackage{comment}  

\usepackage{pifont} 
\usepackage{tikz}
\usetikzlibrary{arrows.meta,positioning,calc,decorations.pathreplacing}
\usepackage{bibentry}
\usepackage[edges]{forest}

\newtheorem{assumption}{Assumption}

\newtheorem{theorem}{Theorem}
\newtheorem{proposition}{Proposition}
\newtheorem{lemma}{Lemma}
\newtheorem{corollary}{Corollary}
\newtheorem{remark}{Remark}

\newtheorem{innercustomthm}{Theorem}
\newenvironment{customthm}[1]
  {\renewcommand\theinnercustomthm{#1}\innercustomthm}
  {\endinnercustomthm}

\definecolor{bestyellow}{HTML}{FFFFC7}
\definecolor{mpblue}{HTML}{DAE8FC}

\newcommand{\best}[1]{\textbf{\num{#1}}}
\newcommand{\mpbetter}[1]{\underline{\num{#1}}}
\newcommand{\yellowcell}[1]{%
  \cellcolor{bestyellow}\textbf{\num{#1}}}

\newcommand{\cmk}{\ding{51}}
\newcommand{\xmk}{\ding{55}}

\def\c{\mathcal}
\def\argmin{\arg\min}

\def\c{\mathcal}

\title{A GPU-Mirror-Prox Solver for Continuous Network Routing and Design}

\author{
Ngan Ha Duong\textsuperscript{\rm 1},
George Iosifidis\textsuperscript{\rm 1},
Ruth Misener\textsuperscript{\rm 2},
Georgios Paschos\textsuperscript{\rm 2},
Neil Yorke-Smith\textsuperscript{\rm 1}
}
\affiliations {
\textsuperscript{\rm 1}Delft University of Technology, \\
\textsuperscript{\rm 2}Amazon Science, SCOT, Luxembourg\\
\{nduong, g.iosifidis\}@tudelft.nl,
rmisener@amazon.co.uk,
paschosg@amazon.com,
n.yorke-smith@tudelft.nl
}

\begin{document}

\maketitle

\begin{abstract}

Motivated by the success of GPU-based first-order solvers such as cuPDLPx, we revisit the problem of multi-commodity routing and network design (MCND) which arises in transportation and communication systems, among many other domains. We study the generalized continuous version of MCND with a path-based formulation, convex costs and resource constraints, where modelling flexibility comes with poor scaling in the number of paths. We propose a context-specific GPU Mirror-Prox solver (GPU-MP) adapted to the geometry of routing and resource decisions; and we enhance it with restarts, fast initialization and congestion-based steps to improve its performance. The mirror map, data layout and CUDA kernels are co-designed so that all operations remain closed-form and GPU-parallelizable. GPU-MP benefits from Mirror-Prox's $\mathcal{ O}(1/T)$ minimax convergence and logarithmic dependency on paths. It outperforms industry-grade solvers: experiments on a middle-mile logistics problem show that GPU-MP remains memory-feasible on large instances where Gurobi and cuPDLPx run out of memory, outperforms them in medium instances, and is comparable in smaller ones. Our approach represents the first design and implementation of a GPU realisation of Mirror-Prox for such MCND problems, highlighting the benefits of tailored GPU-FOMs. 
\end{abstract}

\begin{links}
    \link{Extended version}{https://arxiv.org/abs/2612.15305}
\end{links}

\section{Introduction}
\label{sec:introduction}

Large-scale mathematical programming is being reshaped by the combination of GPUs and first-order methods (FOMs) \cite{beck-book}. Classical solvers for linear and convex optimization depend on matrix factorizations, which require substantial memory and sequential operations.  In contrast, FOMs rely on sparse matrix-vector multiplications, 
well suited for parallelization in GPUs \cite{Bell-SpMV}. Following the success of the primal-dual hybrid gradient algorithm (PDHG) \cite{chambolle2011first}, GPU-FOM solvers such as cuPDLPx \cite{lu2025cupdlpx} are already competitive with industry-grade CPU-based solvers on linear programs (LPs) \cite{lu2025overviewgpubasedfirstordermethods}.  This success suggests a further step: rather than 
a generic optimization representation, one can tailor the first-order geometry, data structures and GPU implementation to the structure of the targeted problem.

We pursue this direction for the fundamental class of multi-commodity routing and network design (MCND) problems that arise whenever multiple demands share a network of resources.  For instance, MCND is central in content-delivery overlays and wide-area communication networks \cite{gate2026wan}, and is a core tool for demand routing and capacity planning in transportation systems \cite{crainic2021network}. Within this class of problems, we focus on the challenging path-based formulation. Each commodity $k\in\mathcal K$, representing an origin--destination demand, is assigned a set $\mathcal P_k$ of eligible paths, and the routing variable $x_p$ specifies the demand fraction routed over path $p\in\mathcal P_k$, adhering to a simplex constraint. Edge variables $y_e$ decide the resource investment at each edge $e$, which in turn determine the available network capacity. The objective is to minimize a convex function of capacity provision and routing costs. Path formulations are useful as they encode path-wide desirable properties or constraints, such as admissible routes, latency constraints and so on.  Unfortunately, this modelling power comes at a cost, namely that the number of paths can be too large to tackle with generic solvers at a resolution sufficient for timely operational decisions \cite{middle-mile-sinha2026regionalize}.

Our aim is to deliver a \emph{GPU-FOM framework for continuous MCND problems}.  The starting point is the Mirror-Prox (MP) method \cite{mirror-prox-nemirovski-2004}, one of the pillars of network optimization. The success of MP stems from its generality, as it solves Variational Inequality problems at rate $\c O(1/T)$; and its versatility, as it adapts to problem geometry to achieve dimension-favourable convergence. Technically, we dualize the edge-capacity (edge resource, in general) constraints to obtain a convex-concave problem, which we prove meets the conditions of MP, and propose a mixed mirror geometry comprising an entropic map for the routing variables and Euclidean maps for the resource and dual variables. This enables closed-form updates and leads to bounds with logarithmic-only dependency on the number of paths (Thm.~\ref{thm:convergence-cont-mirror-prox}).  In comparison, standard PDHG would have the simplex constraints in the constraint matrix with $\c O(P)$ convergence contribution; we compare PDHG with MP in Sec.~\ref{sec:discussion-pdhg}.

Our second contribution is the co-design of the algorithm and GPU implementation around the problem structure. At the algorithm level, the mixed mirror geometry makes each MP iteration a sequence of parallelizable operations that avoid atomics, simplex projections and GPU-wide reductions. At the implementation level, the data layout follows the path structure: routing variables are stored by commodity and the path--edge incidence representation supports both edge-load and path-gradient computations with fast coalesced memory access. Moreover, we use problem-specific kernels, rather than generic GPU primitives,  to reduce memory traffic, cross-kernel synchronization, and CPU--GPU communication. This bespoke design maximizes the benefits of GPU.

Our third contribution is a set of practical improvements for MP. Firstly, while the dual space is indeed bounded as required by MP, calculating this bound naively \cite{Uzawa1958IterativeMethods} may lead to a step with unnecessary-slow convergence; we remedy this with a tighter edge-wise initial calculation and, further, by adapting the diameter at runtime through edge congestion measurements. Secondly, instead of using this fixed theoretical step, we enlarge it whenever the MP's \emph{descent condition} is satisfied, and fall-back to a safe value otherwise. Thirdly, we restart the algorithm to select among the last-iterate solution or the ergodic average (MP's default output), based on the KKT residuals; this reduces the algorithm's inertia and exploits any trajectory shifts. These interventions are specifically selected to be GPU-parallelizable.

We evaluate our framework on a variant of the continuous MCND problem inspired by middle-mile transportation services, where $\sim\!10k\!-\!100k$ commodities are transferred from warehouses to delivery stations via intermediate hubs. Path formulations of such problems encode, in addition to the route, various operational constraints, resulting in hundreds of millions of path variables. On representative synthetic datasets, we show that our method achieves $\sim0.02\%$ optimality gap with negligible average capacity violation. It becomes $1.5$--$3.4\times$ faster than the state-of-the-art GPU-FOM solver cuPDLPx on instances with $\!>\!25$ million paths, and beyond $80$ million paths, it also outperforms Gurobi.
On the largest instances, both baselines run out of memory, whereas our GPU-MP continues to return solutions. 

\section{Background \& Related work}\label{sec:State-of-art}

\paragraph{GPU first-order optimization.} FOMs replace the matrix factorizations of simplex and interior-point methods with sparse matrix--vector products \cite{beck-book, lu2025overviewgpubasedfirstordermethods}, and thus are well-suited for GPUs. PDHG was introduced for image processing \cite{zhu2008efficient} and later analyzed as a general method for convex--concave problems \cite{chambolle2011first}. PDLP combined PDHG with diagonal preconditioning, adaptive steps and restarting \cite{applegate-NEURIPS2021}; its convergence was proved in \citet{applegate-faster-Math-Prog2022}. These ideas were implemented on GPUs in cuPDLP \cite{gpu-cupdlp-or25} and cuPDLPx \cite{lu2025cupdlpx}, which uses the restarted Halpern PDHG and primal-weight adaptation, among other improvements. While these solvers operate on generic Euclidean LP representations, PDHG can also, in principle, handle general distance functions~\cite{ChambollePock2016} and non-bilinear convex--concave couplings \cite{hamedani2021primal}; we discuss these variants in relation to the more general, in terms of applications, Mirror-Prox method in Sec.~\ref{sec:discussion-pdhg}.

\paragraph{GPU network optimization.}
Some GPU-based methods parallelize individual routing primitives, including shortest-path computation \cite{shortest-path-gpu-2025}, concurrent path evaluation~\cite{kikuta-globecom2015}, and global routing in VLSI design~\cite{ijcai2023p720}. Others decompose the optimization into GPU-parallel subproblems using Lagrangian relaxation~\cite{WANG20181}, ADMM~\cite{gate2026wan}, message passing~\cite{sreekumar2025largescalenetwork}, or decompositions for power-flow problems
\cite{11078538, degleris2024gpuacceleratedsecurityconstrained}. \citet{boyd-gpus-networks} instead apply PDHG directly to a fixed-capacity multicommodity-flow formulation. 
Related optimal-transport problems have been tackled with GPU-friendly methods \cite{LindbackWangJohansson2023LightspeedOT, ShiLiZengTuYan2025OptimalFlowTransport, ICLR2025_c4b652b7, burns2026logaveragedmirrorproxfast}, where the transport cost is linear and there are no capacity decisions. In contrast, we retain the simplex path constraints, optimize jointly the routing and edge resources (capacities), and co-design the mirror geometry, data structures and CUDA kernels. 
This yields closed-form, GPU-parallelizable updates and a convergence bound with logarithmic dependence on the path count.

\paragraph{Mirror methods.}
Mirror Descent (MD) adapts first-order updates to the decision set's geometry 
\cite{beck-md}. Mirror-Prox (MP) extends this principle to variational inequalities and convex--concave problems, attaining the optimal $\mathcal O(1/T)$ convergence \cite{mirror-prox-nemirovski-2004}; with stochastic and adaptive variants subsequently developed \cite{mirror-prox-stochastic-nemirovski-2011, Nesterov2007DualExtrapolation,adaptEGMM}. MP is a powerful method as it handles non-linear saddle couplings and operators that do not arise from a single convex objective. Indeed, it has been used in problems such as transit assignment \cite{SzetoJiang2014}, network games \cite{Bianchi2022SMVIP}, convergence to Wardrop equilibria \cite{KricheneDrighesBayen2015}, adversarial routing \cite{vu2021fast}, and optimal transport \cite{burns2026logaveragedmirrorproxfast}. 
The closest methods to our setting apply penalty-based MD to routing over fixed-capacity networks \cite{mertikop-infocom,num-md-ton25}. They neither optimize capacities nor provide a GPU implementation. Our method instead handles the decided capacity constraints through dual variables and maps the primal--dual updates to custom CUDA kernels.

\section{Problem Formulation} \label{sec:prelimi}

We study a general version of the continuous MCND problem with path-routing and edge capacity-provisioning decisions. The network is modelled with a directed graph $\mathcal{G} = (\mathcal{V}, \mathcal{E})$, where $\mathcal{V}$ is the set of nodes and $\mathcal{E}$ the set of available edges, and transfers a set $\mathcal{K}$ of $K$ commodities with flow demand $o_k \!\ge\! 0$, $k\! \in\! \mathcal{K}$. Let $\mathcal{P}_k$ be the set of eligible paths for commodity $k \in \mathcal{K}$, and $\mathcal{P} = \bigcup_{k \in \mathcal{K}} \mathcal{P}_k$ the set of all $P$ paths. 
We decide with $x_p\!\in\![0,1]$ the portion of commodity $k$ that traverses path $p\!\in\! \c P_k$, and collect these variables in the routing vector $x\!=\!(x_p, p\in \c P)$ that belongs to the multi-simplex:
\[
\c X\doteq \Bigg\{ x\in [0,1]^P  \ \ \Bigg \vert \ \sum_{p\in \c P_k} \!x_{p}=1, \ \forall k\in \c K \Bigg\}.
\]
Similarly, $y_e\!\in\! [0,1]$ decides the portion of the maximum capacity $c_e$ that will be installed at edge $e$, and we define the respective vector $y\!=\!(y_e, e\in\c E$) that belongs to \(\c Y\doteq [0,1]^E\).

We aim to minimize the total routing and capacity cost:
\begin{align}
	f(x,y)=\sum_{e\in\c E} \ell_e(x)+\sum_{e\in\c E} b_ey_e, \notag
\end{align}
where $b_e$ is an edge-specific cost, and $\ell_e$ a convex routing function of the load traversing edge $e$, with typical examples:
\begin{align*}
&\ell_e(x)\!=\!\sum_{k\in\mathcal{K}}\sum_{p\in\mathcal{P}_k|p \ni e} a_e o_k x_p, \ &&\text{\emph{(linear cost)}} \\ 
&\ell_e(x)\!=\!a_e\bigg(\! \sum_{k\in\c K}\sum_{p\in\c P_k| p \ni e}\mathbf \!\!o_k x_p\!\bigg)^2 &&\text{\emph{(quadratic cost)}}
\end{align*}
where $a_e, e\in \c E$ is an edge-specific routing cost parameter.

Accordingly, we formulate the convex MCND problem: 
\begin{align}
	\mathbb{P}_1\!: 
	\min_{x, y} \  
	& \  f(x,y) \notag \\
	\ \ \text{s.t.}\ \  
	& \sum_{k\in\mathcal{K}} \sum_{p\in\mathcal{P}_k|p\ni e} \!\!o_k x_p \le c_e y_e, 
	\quad  e\in\mathcal{E}, \label{eq:const2} \\
	& x\in \c X,\, {y}\in \c Y. \notag
\end{align}
And we also study a simpler problem that appears in the solution pipeline of $\mathbb{P}_1$, and is of independent interest:  
 \begin{align}
	\mathbb{P}_2\ \ :  \ \ 
	\min_{x} \   f(x)\doteq  \sum_{e\in\mathcal{E}} \ell_e(x) \quad \text{s.t.} \quad x\in \c X,
\end{align}
with no capacity decisions. We use the following additional assumptions, which are common in network optimization.

\begin{assumption}[Convexity and strict feasibility]\label{ass:strict-feasibility}\leavevmode\\
\textbf{(a)} $f\colon\mathcal{X}\times\mathcal{Y}\to\mathbb{R}$ is convex, continuous and smooth.\\
\textbf{(b)} $\forall k \in \mathcal{K}$, the set $\mathcal{P}_k$ of eligible paths is nonempty.\\
\textbf{(c)} There exists a Slater point $(\bar{x},\bar{y})\in\mathcal{X}\times\mathcal{Y}$ such that 
\[
\sum_{k\in\mathcal{K}}\sum_{p\in\mathcal{P}_k|p\ni e} o_k\bar{x}_p < c_e\bar{y}_e \qquad \forall e\in\mathcal{E}.
\]
\end{assumption}

$\mathbb P_1$ captures a broad class of MCND problems in communication, transportation and
other networked systems \cite{4118456, leblanc1989continuous}.
With linear objectives and constraints, it includes the continuous relaxation of the capacitated fixed-charge MCND problem \cite{crainic2021network}. In fact, GPU-MP is designed for the general version of $\mathbb P_1$ where the objective and constraints are convex functions. Hence, it can tackle a broader class of problems; for instance, when the capacity cost stems from a convex pricing scheme \cite{courcoubetis2003pricing}; or when the capacities are concave functions $\varphi_e(y)$, e.g., if $y$ is wireless bandwidth and $\varphi_e$ the link throughput. We note that although variables $y$ are redundant for some of these problems, we keep them explicit so as to build a framework which can handle nonlinear and total-capacity budget  constraints, and is amenable to GPU parallelization without problem-specific modifications. In general, tackling such problems at scale remains an open challenge, whereas classical techniques like Lagrange decompositions or column-generation are designed for specific cases \cite{ouorou2000survey, bertsekas1998network} and do not leverage GPUs.

\section{Algorithm Design}\label{sec:continuous}
To streamline the presentation, and without loss of generality, we develop our framework for $\mathbb P_1$ with linear constraints and convex cost functions. We present extensions {with non-linear constraints} in Appendix~D. 

The proposed algorithm operates on a convex-concave Lagrange function obtained by dualizing constraint \eqref{eq:const2}:
\begin{multline*}
\mathcal{L}(x,y,\lambda) = f(x,y) \\
+ \sum_{e\in \c E}\lambda_e\Bigg(\sum_{k\in\mathcal{K}} \sum_{p\in\mathcal{P}_k|p\ni e}\!\!\! o_kx_p - c_ey_e\Bigg),
\end{multline*}
which is then used to define the saddle point problem:
\begin{align}
\min_{x\in \c X, y\in \c Y}\max_{\lambda\in \Lambda} \mathcal{L}(x,y,\lambda). \label{VI}
\end{align}
The set $\Lambda \!\subset\! \mathbb{R}_+^E$ is the dual optimization domain which, under the stated assumptions,  is bounded and contains the non-empty set of optimal dual variables $\Lambda^\star$  \cite{Uzawa1958IterativeMethods}:
\begin{align*}
\Lambda^\star \subseteq \Lambda \doteq
\bigg\{ \lambda \in \mathbb{R}^{E}_+: 0 \le \lambda_e \le R_e, \ \forall e \in \c E
\bigg\},
\end{align*}
where $R\!\doteq\!(R_e, e\!\in\!\c E)$ are edge upper bounds. Set $\Lambda^\star$ is characterized with Lemma~2 in Appendix~B, and is calculated during the initialization stage -- we return to this aspect later. 

{Mirror-Prox works with the saddle operator $A(z)\doteq(\nabla_x\mathcal{L}(z),\nabla_y\mathcal{L}(z),-\nabla_\lambda\mathcal{L}(z))$ of the decisions $z\!\doteq\!(x,y,\lambda)$. Its building block is the \emph{prox mapping}:
\begin{align}
	\text{Prox}_{z'}(\xi)=\argmin_{z\in\mathcal{Z}}\Big\{\langle\xi,z\rangle+D_\omega(z,z')\Big\},
	\label{eq:proximal-operator-func}
\end{align}
where $\mathcal{Z}\doteq\mathcal{X}\times\mathcal{Y}\times\Lambda$ is the primal--dual domain, $z'$ is the prox-centre; and
\[
D_{\omega}(z,z')
=
\omega(z)-\omega(z')
-\langle\nabla\omega(z'),z-z'\rangle
\]
is the Bregman divergence of a strongly convex distance-generating function $\omega$. For $\omega=\frac{1}{2}\|\cdot\|_2^2$, the prox mapping reduces to a projected gradient step.
Each MP iteration applies \eqref{eq:proximal-operator-func} twice from the same centre $z_t$ with step size $\eta$, namely a predictor step $z_t'=\text{Prox}_{z_t}(\eta A(z_t))$ and a corrector step $z_{t+1}=\text{Prox}_{z_t}(\eta A(z_t'))$.
}

The choice of $\omega$ affects the cost of \eqref{eq:proximal-operator-func} and the convergence bound. Thus, it should be tailored to the geometry of $\c Z$ to obtain favourable convergence constants. To that end, as $\mathcal{Z}$ is a product of three very different sets, we propose the mixed-weighted function:
\begin{align}
&\omega(z)=\gamma_x\,\omega_x(x)+\gamma_y\,\omega_y(y)+\gamma_\lambda\,\omega_\lambda(\lambda) \label{eq:distance-function}, \ \ \text{with} \\ 
&\omega_x(x)\!=\! \sum_{k\in\mathcal K}\!\sum_{p\in\mathcal P_k}\!\! x_p \log x_p, \ \omega_y(y)\!=\! \frac{\|y\|_2^2}{2},  \;\omega_\lambda(\lambda)\!=\!\frac{\|\lambda\|_2^2}{2}, \notag
\end{align}
and some positive weights $\gamma_x$, $\gamma_y$, $\gamma_\lambda$. This function combines the entropic regularization, which is dimension-optimal for simplices, with the standard Euclidean regularizers for the box-shaped dual and allocation decision sets.

{
The weights decide how the common step $\eta$ is scaled in each block. Any positive weights give a valid setup with the $\mathcal{O}(1/T)$ rate and only affect its constant. For example, one can use uniform weights $\gamma_x=\gamma_y=\gamma_\lambda=1$, though these ignore the differences between the blocks in size and coupling.
We therefore adopt the mixed-setup construction of \citet{mirror-prox-nemirovski-2004} that uses problem information to construct parameters $\gamma_x$, $\gamma_y$, $\gamma_\lambda$.
Let $L_{ij}$ be the partial Lipschitz constant of the $i$-th block of $A$ with respect to block $j$. We measure the size of each block by $\Theta_i\doteq\max\omega_i-\min\omega_i$ over its domain, $i\in\{x,y,\lambda\}$ and let $M_{ij}\doteq L_{ij}\sqrt{\Theta_i\Theta_j}$. With $i,j\in\{x,y,\lambda\}$, we set:
\begin{align}
\gamma_i\doteq\frac{\sigma_i}{\Theta_i},\quad
\sigma_i\doteq\frac{\sum_{j}M_{ij}}{M_{\mathrm{tot}}},
\quad
M_{\mathrm{tot}}\doteq\sum_{i,j}M_{ij}.
\label{eq:gamma_k}
\end{align}
}
We provide the full analysis in Appendix~B.

Using the proposed mapping, the algorithm admits closed-form solutions for each block of variables, as stated next.
\begin{lemma} \label{lem:closed-form-mirror-prox-updates}
Given the steps $\eta_x\!=\!\eta/\gamma_x, \eta_y\!=\!\eta/\gamma_y, \eta_\lambda\!=\!\eta/\gamma_\lambda$ and an operator evaluation ${g} \!=\! A(v)\!=\!(g_x, g_y, g_\lambda)$, the MP operation $\tilde z\!=\!\text{Prox}_z(\eta A(v))$ is implemented as follows:
	\begin{itemize}
		\item Update of $x$ (entropy projection):
		\[ 
		\widetilde{x}_p = \frac{x_p \exp(-\eta_x g_{x,p})}{\sum_{q\in\mathcal P_k} x_q \exp(-\eta_x g_{x,q})}, \quad \forall k\in \c K, p\in\mathcal P_k.
		\]
		\item Update of $y$ (Euclidean projection on $[0,1]$): 
		\[ 
		\widetilde{y}_e = \max \Big\{ 0, \min \big \{ 1, y_e - \eta_y g_{y,e}\big)\big \}\Big\} , \ \ \ \forall e\in\c E.
		\]
		\item Update of $\lambda$ (Euclidean projection on $[0,R_e]$): 
		\[ 
	\widetilde{\lambda}_e = \max\Big\{0,\min \big\{ R_e,\lambda_e - \eta_\lambda g_{\lambda,e}\big\} \Big\}, \quad \forall e\in\c E.
		\]
	\end{itemize}	
\end{lemma}
\begin{proof}[Proof sketch]
{As $\omega$ and $\mathcal{Z}$ are separable, the prox-mapping splits per block. The entropic prox over each simplex gives a softmax \citep{beck-md}, while the Euclidean prox over the boxes separates per edge and reduces to a gradient step followed by edge-wise clipping (Appendix~B1).}
\end{proof}

Alg.~\ref{alg:mirror-prox-mcnd} presents the pseudo-code of the method. The initialization requires the solution of a non-trivial problem so as to bound the dual domain and decide the steps. Specifically, we calculate the global Lipschitz $L$ of the operator $A$, and set $\eta\!=\!1/\sqrt{2}L$ following \citet{mirror-prox-nemirovski-2004} and modulate the domain specific steps as described above. We cast this initialization problem as an instance of $\mathbb{P}_2$ and solve it with an accelerated Mirror-descent GPU-parallelizable routine, $\Call{Init}{f,\text{instance}}$. After the two operator computations and related  updates (lines 5--8), we run \textsc{ConvergenceCheck} (only every $T_c$ iterations) to assess the relative KKT residuals of the ergodic average and last iterate.  Finally, \textsc{SelectBest} returns the feasibility-first better of the two stored solutions. All the auxiliary routines are defined in Appendix~A.  Its performance is stated in next theorem (proved in Appendix~B).

\begin{theorem}\label{thm:convergence-cont-mirror-prox}
{
Let $\bar z_T=(\bar x_T,\bar y_T,\bar\lambda_T)$ be the ergodic iterate of Alg. \ref{alg:mirror-prox-mcnd} after $T$ iterations with step $\eta=1/(\sqrt2L)$.
Its saddle-point gap
\[
\varepsilon_{\mathrm{sad}}(\bar z_T)\doteq\max_{\lambda\in\Lambda}\mathcal L(\bar x_T,\bar y_T,\lambda)-\min_{x\in\mathcal X,\,y\in\mathcal Y}\mathcal L(x,y,\bar\lambda_T)
\]
satisfies $\varepsilon_{\mathrm{sad}}(\bar z_T)\le\sqrt2L/T$. For $\mathbb P_1$, this yields:
\begin{align*}
&\varepsilon_{lin}(\bar z_T)\le\ \frac{2\|R\|_2}{T}\Bigg(\nu_B\sqrt{\textstyle\sum_k\log P_k} \!+ c\sqrt{\tfrac{E}{2}}\Bigg). \\
&\varepsilon_{quad}(\bar z_T)\le \frac{2}{T}\Bigg( \sqrt2\,\nu_W\nu_B \Big(\textstyle\sum_k\log P_k\Big)  \\ 
&\qquad \qquad \ +\!  \|R\|_2\Big(\nu_B\sqrt{\textstyle\sum_k\log P_k} + c\sqrt{\tfrac{E}{2}}\Big) \Bigg),
\end{align*}
where $c\!\doteq\!\max_{e\in\c E} c_e$, $m_k\!\doteq\!\max_{p\in \c P_k} |p|$, $P_k\!\doteq\!|\c P_k|$, and:
\begin{align*}
&\nu_B\!\doteq\!\sqrt{\textstyle\sum_k o_k^2 m_k}, \ \nu_W\!\doteq\!\sqrt{\textstyle\sum_k o_k^2\max_{p\in\c P_k}\textstyle\sum_{e\in p}a_e^2}
\end{align*}
}%
\end{theorem}

\begin{proof}[Proof sketch]
{We view \eqref{VI} as a monotone variational inequality with operator $A$ and apply the mixed-setup analysis of Mirror-Prox \citep{mirror-prox-nemirovski-2004}. Its conditions hold for $\mathbb{P}_1$: $A$ is monotone and Lipschitz; $\mathcal{Z}$ is compact; and the softmax updates of Lemma~\ref{lem:closed-form-mirror-prox-updates} keep $x$ in the relative interior of $\mathcal{X}$, where the entropy is differentiable. 
It remains to calculate the problem-specific constants and step sizes, and construct the distance function $\omega(z)$. The number of paths enters these constants only through the entropy term $\Theta_x = \sum_k \log P_k$. The full proof is in Appendix~B3.}
\end{proof}

\paragraph{Discussion.}
\label{sec:discussion-pdhg}

There are some important remarks in order here. First, we note that PDHG variants underlying cuPDLP use Euclidean proximal geometry and require a linearly-coupled convex--concave formulation. PDHG can
be partially extended to non-Euclidean maps
\cite{ChambollePock2016} and nonbilinear couplings
\cite{hamedani2021primal}; however, these require modified
algorithms. MP instead provides a general
operator-level framework as it is formulated directly for monotone
Lipschitz variational inequalities, with smooth 
saddle problems as a special case
\cite{mirror-prox-nemirovski-2004}. Consequently, it 
covers equilibrium models that need not arise from a common
scalar potential, permits block-specific prox geometries, and
accommodates nonlinear couplings or constraints. Hence it is suitable for a broader class of problems, including MCND with convex constraints and costs, pertinent traffic assignment problems and network games.

\begin{algorithm}[t]
{\small
	\begin{algorithmic}[1]
				\State {\bfseries Input:} 
                $A$; check period $T_c$; tolerances $\epsilon_p,\epsilon_g$; max budget $T_{\max{}}$
                \State {\bfseries Initialize:} 
                $\{z_1,(R_e)_e,q^\star,\eta_x,\eta_y,\eta_\lambda,\eta\} \gets \Call{Init}{f,\text{instance}}$;
                $S\!\gets\!0,\ W\!\gets\!0$;
                $\mathrm{stop}\gets\mathrm{false}$, $t\gets 0$
                \Repeat
                \State $t \gets t+1$
				\State $A_t \gets A(z_t)$ \hfill\emph{(current operator evaluation)}
				\State $z_{t'} \gets \operatorname{Prox}_{z_t}\!\left(\eta A_t\right)$ \hfill\emph{(predictor step)}
				\State $A_{t'} \gets A(z_{t'})$ \hfill\emph{(predictor operator evaluation)}
				\State $z_{t+1} \gets \operatorname{Prox}_{z_t}\!\left(\eta A_{t'}\right)$ \hfill\emph{(corrector step)}
				\State $S \gets S + \eta\,z_{t'}$;\quad $W \gets W + \eta$ \hfill\emph{(ergodic accumulation)}
				\If{$t \bmod T_c = 0$}
				\State $\bar z_t \gets S/W$ \hfill\emph{(ergodic average)}
				\State $q^\star \gets \max\{\,q^\star,\ q(\lambda_{\bar z_t}),\ q(\lambda_{z_{t+1}})\,\}$ \hfill\emph{(dual bound)}
                \State $\mathrm{stop} \gets \Call{ConvergenceCheck}{\bar z_t,\,z_{t+1},\,q^\star,\,\epsilon_p,\,\epsilon_g}$
				\EndIf 
                \Until{$\mathrm{stop}\ \vee\ t \ge T_{\max}$} \hfill\emph{(convergence \textbf{or} budget)}
                \State $\bar z \gets S/W$ \hfill\emph{(refresh average at exit)}
                \State \Return $\Call{SelectBest}{\bar z,\ z_{t+1};\ \epsilon_p}$
	\end{algorithmic}
    }
	\caption{GPU-MP}
	\label{alg:mirror-prox-mcnd}
\end{algorithm}

In terms of \emph{complexity}, Mirror-Prox incurs the standard extra-gradient overhead as it requires two operator $A$ evaluations. For linear costs, the objective of $A$ is constant and can be precomputed, but $A$ still depends on the current point through $y$ and $\lambda$. For nonlinear costs the load-dependent gradients must also be recomputed. For comparison, PDHG performs one LP matrix application and transpose per iteration. On the other hand, MP relies on closed-form updates, Lemma~\ref{lem:closed-form-mirror-prox-updates}. PDHG can also avoid the projections by encoding the $K$ simplex constraints in the constraint matrix~\cite{
lu2025overviewgpubasedfirstordermethods}, but this introduces $P$ nonzero matrix entries and $K$ multipliers. Hence, a PDHG iteration requires:
\[
\mathcal W_{\mathrm{PDHG}} \leq 2Pm_{\max}+4P+5E+K
\]
work units, where \( m_{\max}\!=\!\max_{k\in\mathcal K}m_k\). MP avoids the simple encoding, but its double operator evaluation leads to: 
\[
\mathcal W_{\mathrm{MP}} \leq 4Pm_{\max}+6P+2(P-K)+8E,
\]
where $2(P\!-\!K)$ counts the additions in the commodity normalizations. While the exact workload comparison depends on the problem, MP is generally more demanding -- as our own experiments verify. The full analysis is in Appendix~B.

In terms of \emph{convergence}, Alg.~\ref{alg:mirror-prox-mcnd} achieves the optimal ergodic $\c O(1/T)$ gap for general convex problems (as PDHG), i.e., requires $\c O(1/\epsilon)$ iterations to obtain an $\epsilon$-accurate solution
\cite{mirror-prox-nemirovski-2004,chambolle2011first}.  Its key advantage is the logarithmic dependence of the gap on the path-count, which is the dominating dimension for MCND.  In contrast, the standard Euclidean PDHG bound scales linearly, as the number of paths affects both the operator norm and the Euclidean primal radius. 
We note that contemporary PDLP solvers benefit also from preconditioning, adaptive primal-weight updates, and other enhancements \cite{lu2025overviewgpubasedfirstordermethods}; and for LPs satisfying the sharpness criterion, PDLP achieves $\c O(\log(1/\epsilon))$ \cite{applegate-faster-Math-Prog2022}.  These are promising directions for improving GPU-MP.

\begin{table*}[tb]
    \centering
    \small
    \setlength{\tabcolsep}{3pt}
    \renewcommand{\arraystretch}{1.08}
    \begin{tabular}{@{}
        >{\raggedright\arraybackslash}p{0.25\linewidth}
        >{\raggedright\arraybackslash}p{0.20\linewidth}
        >{\raggedright\arraybackslash}p{0.25\linewidth}
        >{\raggedright\arraybackslash}p{0.26\linewidth}
        @{}}
        \toprule
        \textbf{GPU objective}
        & \textbf{Alternative (considered)}
        & \textbf{GPU-MP design}
        & \textbf{Effect} \\
        \midrule

        Avoid coupled projections
        & Projected primal updates 
        & Saddle-point reformulation
        & Independent edge-wise dual updates \\

        Avoid inter-block synchronization, divergence, and load imbalance
        & Euclidean simplex projection
        & Entropic mirror map
        & Closed-form, commodity-wise softmax updates; no sorting \\

        Avoid GPU-wide reductions
        & Per-iteration step adaptation
        & Fixed step with periodic retuning
        & Reduction-free MP iterations \\

        Favour coalesced memory access
        & Single incidence layout
        & Two directional incidence layouts
        & Coalesced reads in both directions \\

        Avoid atomic contention
        & Path-wise atomic scatter
        & Edge-wise gather with shared-memory reduction
        & Atomic-free edge loads; \(7.2\times\) faster
        (App.~D) \\

        Reduce launches \& memory traffic
        & Generic SpMV; stored intermediates
        & Fused kernels with recomputation, single stream
        & Fewer launches and global-memory accesses \\

        Balance precision and throughput
        & FP32 or mixed precision
        & FP64 on the A100
        & Numerical robustness at small cost \\

        \bottomrule
    \end{tabular}
    \caption{GPU-MP algorithm--hardware co-design choices and their effects.}
    \label{tab:codesign}
\end{table*}

\section{GPU Implementation \& Co-Design} \label{sec:implementation}

\begin{figure*}[t]
	\centering
	\includegraphics[width=0.91\textwidth]{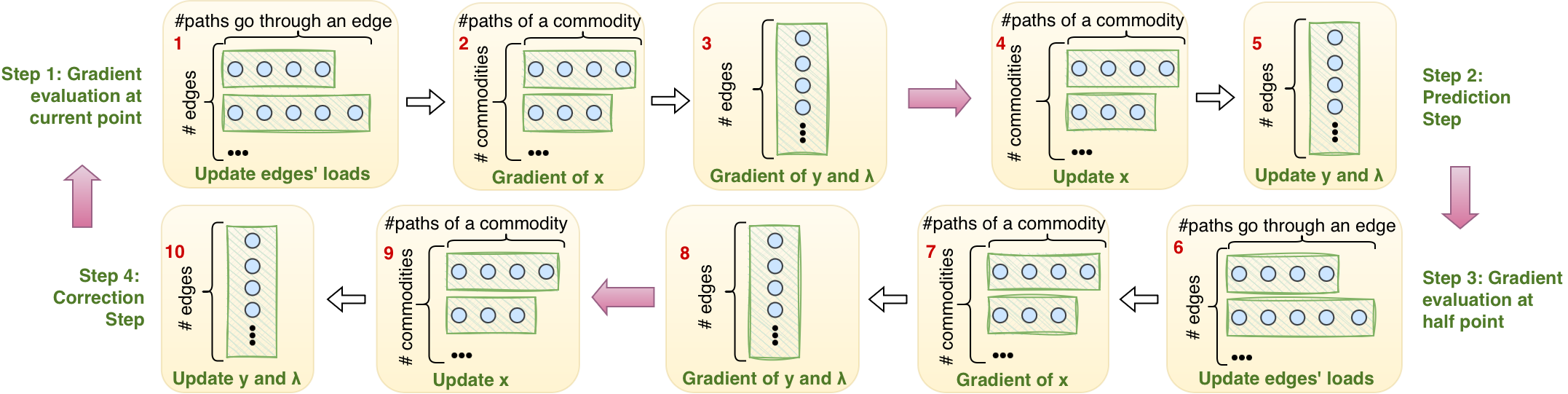}
	\caption{Each GPU-MP iteration contains four steps. The sub-steps (1--10) are largely independent, but still partially serialized (white arrows) by design since the overhead of a two-stream implementation exceeds its benefits (Appendix~C). The work within each sub-step is dispatched to parallel GPU threads (blue circles). The CUDA block/thread layout follows the problem structure. 
    }
	\label{fig:mirror-prox-steps}
\end{figure*}

GPUs give the highest performance when many threads perform similar work, access nearby memory locations, and avoid data-dependent execution. This favours FOMs whose iterations have a fixed computational pattern, block-confined reductions, and branch-free computation. Our  design choices aim exactly at this goal. 
As a result, MP runs entirely on the GPU with an iteration free of atomics, expensive projections, and per-iteration global reductions (Table~\ref{tab:codesign}).
To our knowledge, this is the first GPU implementation of MP for MCND. 
The main steps of each 
iteration are illustrated in Figure~\ref{fig:mirror-prox-steps}.

\subsection{Practical Enhancements for Mirror-Prox}
While MP is a powerful and general framework, its GPU implementation for this class of problems requires specific enhancements, to avoid unnecessary slow convergence and overheads. We summarize next our main interventions and refer the reader to Appendix~C for details and ablation studies.

\underline{Initialization:} As explained in Sec. \ref{sec:continuous}, Alg. \ref{alg:mirror-prox-mcnd} needs an initial $z_1$, the step sizes, and dual domain bounds. All these require to find a Slater point $(\bar x, \bar y)$ (defined in Assumption \ref{ass:strict-feasibility}), which is a computationally challenging and not prescribed by MP itself. Here, we fill this gap by casting the Slater-finding problem as an instance of $\mathbb P_2$ and use a GPU-implemented Mirror descent algorithm that reuses the kernels of Alg.~\ref{alg:mirror-prox-mcnd}, see Appendix~A. We then set ${x_1}$ to the uniform point or the Slater routing $\bar{{x}}$; $y_{1,e} = {\mu_e(\bar{{x}})}/{c_e}$ and $\lambda_{1,e}\!=\!b_e/c_e, \forall e\in\c E$.

\underline{Dual bound:} MP needs a bounded dual domain $\Lambda\! =\! \{\lambda : 0 \le \! \lambda_e \le \! R_e,\ \forall e\}$, which we can calculate following \citet{Uzawa1958IterativeMethods}, see Appendix~B. However, this analysis returns a loose bound, and hence an unnecessarily small step which slows convergence.  We propose a heuristic to find a tighter box at initialization, and then also adjust it during runtime. The main idea is simple: we measure the congestion for each edge separately and expand the respective dual dimension accordingly. This allows us calculating a step that is larger (hence improves convergence) without risking divergence. 

\underline{Step size:} The theoretically-calculated MP step, even after our improved dual-bound, can be smaller than the geometry of some MP iterations actually allows. Inspired by \citet{mirror-prox-nemirovski-2004}, we replace it with a larger step, verify a cheap condition and update it only every $T_{\mathrm{step}}$ iterations. 
The MP loop thus stays reduction-free on most iterations, while we expedite the convergence.

\underline{Restart:} Every $T_{\mathrm{restart}}$ iterations, we evaluate a scalar metric and restart the algorithm when the restart condition is satisfied. On restart we perform two actions: re-initialize at the ergodic average or last iterate, based on their respective KKT residuals; and reset the running ergodic-averages so as to mitigate inefficient inertia (due to slow initial iterates).

The pseudo-code of the method with these enhancements is summarized in Alg.~8 (Appendix~A). We henceforth use the term \emph{GPU-MP} to refer to the enhanced algorithm.

\subsection{Theoretical analysis for the enhancements}
Theorem~\ref{thm:convergence-cont-mirror-prox} covers Alg.~\ref{alg:mirror-prox-mcnd}. 
We say that an enhancement \emph{preserves the guarantee} if on a box that contains an optimal multiplier, the gap after $T$ iterations is still $\c O(1/T)$, with a constant that depends only on the problem data and the starting point.
The enhancements of Alg.~8 are motivated by this guarantee, but not all of them preserve it, as we next outline. 
In Appendix~B6, we extend the MP analysis to them. 
For a box $R$, let $\Lambda_R\doteq\prod_{e\in\mathcal E}[0,R_e]$, $\mathcal Z_R\doteq\mathcal X\times\mathcal Y\times\Lambda_R$ and $\Theta(z)\doteq\max_{u\in\mathcal Z_R}D_\omega(u,z)$.

\begin{theorem}\label{thm:enhanced}
Consider Mirror-Prox on $\mathcal Z_R$ with any steps $\eta_t>0$, started at any $z_1\in\mathcal Z_R$ with $x_1\in\mathrm{ri}(\mathcal X)$. After $T$ iterations,
\begin{equation}\label{eq:main-gap}
\varepsilon^{R}_{\mathrm{sad}}(\bar z_T)\le\frac{\Theta(z_1)+V_T}{W_T},\quad W_T\doteq\sum_{t=1}^{T}\eta_t,\quad V_T\doteq\sum_{t=1}^{T}b_t,
\end{equation}
where the residual $b_t$ is non-positive whenever $\eta_t\|A(z_{t'}) - A(z_t)\|_* \le \|z_{t'} - z_t\|$ (ASC), which holds for every $\eta_t \le 1/L$.
\end{theorem}

With the $\omega$-centre and the constant step $1/(\sqrt{2}L)$, we have $\Theta(z_1)=1$ and $V_T\le0$, and \eqref{eq:main-gap} recovers Theorem~\ref{thm:convergence-cont-mirror-prox}. 
For the enhancements of Alg.~8:
\begin{itemize}
    \item Warm start preserves the guarantee. It only changes the constant from $\sqrt{2}L$ to $\sqrt{2}L\,\Theta(z_1)$. Compared with the $\omega$-centre, the capacity and dual parts of $\Theta(z_1)$ decrease, while the routing part does not (Remark~5). The net effect has no sign a priori.
    \item Our analysis does not yield the guarantee for the adaptive dual box. The bound in \eqref{eq:main-gap} holds for every fixed box, and a smaller box gives a smaller $L$, a larger step and hence a larger $W_T$. However, the box changes during the run and may miss
    $\Lambda^\star$, though the update rule is designed to avoid it. In that case, the problem changes and every saddle point of the restricted problem is infeasible (Prop.~1).
    \item Adaptive step preserves the guarantee if (ASC) is checked at every iteration. Then $V_T \le 0$ and every accepted step is at least $1/(\sqrt{2}L)$, so the bound is never worse than with the constant step.
    Our implementation checks (ASC) only every $T_{\mathrm{step}} > 1$ iterations to keep the loop reduction-free. In this case, \eqref{eq:main-gap} still holds, and we gain from larger $W_T$ while the residual $b_t$ of the unchecked iterations is not controlled in advance. 
    \item Our analysis does not yield the guarantee for restarts, but one can apply Theorem~\ref{thm:enhanced} to every segment with the restart point $z_\tau$ in place of $z_1$. The guarantee of Alg.~8 is then the bound of its last segment, which only counts the iterations of this segment.
\end{itemize}

We note that the algorithm stopping test uses the relative capacity residual and the relative duality gap between the current objective value and the best lower bound, which is valid whether or not $\Lambda_R$ contains an optimal multiplier. Hence, every solution that meets the stopping test is certified to have a capacity residual and a relative duality gap within the tolerances, for any box, step size or restart schedule.

\subsection{Co-Design: From Algorithm to Kernels}

GPU-MP is aligned with the best design practices of prior GPU-FOMs \cite[for instance]{gate2026wan,burns2026logaveragedmirrorproxfast}, and employs further improvements to maximize the co-design gains; see Appendix~C for a comparison.

\textbf{Algorithm-level co-design.} The algorithmic framework itself was designed so that the operations that stall a GPU are removed. 
First, we dualize the capacity constraints, the couple commodities, to avoid expensive projections onto the simplex-capacity intersection, which is non-separable in commodities and does not admit a closed form; and avoid the need to tune hyper-parameters in penalty methods as in
\cite{num-md-ton25}. 
Second, we solve the saddle problem in a single-loop MP iteration over $(x,y,\lambda)$ without inner (nested) optimizations as, e.g., a dual-ascent alternative \citep{boyd2011distributed} would need and, in turn, would require a second GPU-friendly solver. Third, the mixed mirror geometry ensures all variables are updated with closed-form calculations. The entropic map is essentially a simple softmax operation, without any simplex projections that could diverge within a warp \citep{Duchi-simplex-projection, Condat-simplex-projection}.
Finally, we use the periodically-verified step as described above, thus keeping the MP loop free from grid-wide reductions that a per-iteration adaptive step would induce.

\textbf{Data-layout \& kernel mapping.} 
A GPU serves adjacent addresses in one coalesced transaction but penalizes scattered access, so the layout must match the way the operator reads memory. The path--edge incidence that needs to be traversed in both directions, is kept in two flat forms: edge--to--path (paths per edge) and path--to--edge (edges per path), which supports the edge-load and path-gradient kernels with coalesced access. The thread mapping then follows the decision space geometry: one thread per edge for element-wise $y$-$\lambda$ updates (Lemma~\ref{lem:closed-form-mirror-prox-updates}), and one block per commodity for the entropic $x$-update.
The softmax denominator (path aggregation) of $x$-update, which would naively require a per-thread \texttt{atomicAdd}, is reduced within a block in two levels: warp shuffles across registers, then a shared-memory reduction across warps. Thus, it never reaches global memory, and no atomic operation appears anywhere in the loop.

\paragraph{Engineering Enhancements.}  

Unlike other GPU implementations of FOMs, we use fused, tailored kernels that keep intermediate values on-chip rather than calling generic cuSPARSE SpMV, which would compute only part of the operator and write intermediates to global (slower) memory for a second kernel to finish. For the same reason, the $y$ and $\lambda$ updates are fused into one edge kernel and launched on a single stream, as the overhead of a two-stream version outweighed the parallelism gained (Appendix~D). Finally, we implement the edge load as a block-per-edge gather, rather than a thread-per-path scatter, which is $7.2\times$ slower per call (Appendix~D), since hub edges carry thousands of paths (e.g., up to some 150K 
on a medium instance) and \texttt{atomicAdd} would serialize on them. 
The per-iteration loop thus contains no library call, no atomic, and no host--device transfer.

\begin{table*}[t]
\centering
\begin{threeparttable}
\small
\setlength{\tabcolsep}{5.2pt}
\begin{tabular}{@{}c rr rr rrrrr r@{}}
\toprule
\multicolumn{3}{c}{\textbf{Instance}}
& \multicolumn{2}{c}{\textbf{cuPDLPx}}
& \multicolumn{5}{c}{\textbf{GPU-MP}}
& \multicolumn{1}{c}{\textbf{Gurobi}} \\
\cmidrule(lr){1-3}
\cmidrule(lr){4-5}
\cmidrule(lr){6-10}
\cmidrule(l){11-11}
\multicolumn{1}{c}{FC--SC--DS}
& \multicolumn{1}{c}{\shortstack{Commod. (K)\\($\times 10^3$)}}
& \multicolumn{1}{c}{\shortstack{Paths (P)\\($\times 10^6$)}}
& \multicolumn{1}{c}{\shortstack{Gap\\(\%)}}
& \multicolumn{1}{c}{\shortstack{Time\\(s)}}
& \multicolumn{1}{c}{\shortstack{Gap\\(\%)}}
& \multicolumn{1}{c}{\shortstack{Time\\(s)}}
& \multicolumn{1}{c}{\shortstack{\# viol.\\edges}}
& \multicolumn{1}{c}{\shortstack{Viol.}}
& \multicolumn{1}{c}{\shortstack{Avg. viol.\\(\%)}}
& \multicolumn{1}{c}{\shortstack{Time\\(s)}} \\
\midrule[0.6pt]

25--6--40
& \num{0.5}
& \num{0.62}
& $<10^{-4}$ & \num{3}
& \num{0.02} & \num{67}
& \num{20} & \num{9e-4} & \num{4e-5}
& \textbf{2} \\

120--20--240
& \num{10}
& \num{9.8}
& $<10^{-4}$ & \num{55}
& \num{0.02} & \underline{47}
& \num{576} & \num{0.06} & \num{5e-4}
& \textbf{46} \\

70--15--100
& \num{2}
& \num{25.7}
& $<10^{-4}$ & \num{325}
& \num{0.02} & \underline{177}
& \num{238} & \num{2} & \num{1e-3}
& \textbf{127} \\

220--30--600
& \num{60}
& \num{83.9}
& $<10^{-4}$ & \num{913}
& \num{0.02} & \textbf{439}
& \num{1823} & \num{0.68} & \num{7e-4}
& \num{494} \\

\addlinespace[2pt]

120--20--240
& \num{10}
& \num{111.1}
& \num{7500154} & \num{2144}
& \num{7501546} & \textbf{695}
& \num{621} & \num{0.96} & \num{2e-3}
& OOM \\

60--10--120
& \num{7}
& \num{151.6}
& -- & OOM
& \num{6907227} & \textbf{6862}
& \num{140} & \num{0.72} & \num{5e-5}
& OOM \\

90--18--180 
& \num{16}
& \num{209.2}
& -- & OOM
& \num{19820425} & \textbf{4283}
& \num{572} & \num{25} & \num{2e-4}
& OOM \\
120--20--240
& \num{25}
& \num{277.6}
& -- & OOM
& -- & OOM
& -- & -- & --
& OOM \\
\bottomrule
\end{tabular}
\begin{tablenotes}[flushleft]
\item[]
Bold marks the faster result between GPU-MP and Gurobi. Underlined entries mark cases where GPU-MP is faster than cuPDLPx, but slower than Gurobi. When Gurobi fails to provide a solution, the Gap columns report the objective value. `OOM' indicates out-of-memory early termination.
\end{tablenotes}
\caption{Solution of $\mathbb{P}_1$ with linear cost and constraints function, for instances with increasing number of paths. 
}
\label{tab:results-linear}
\end{threeparttable}
\end{table*}

\section{Experiments}\label{sec:experiments}

We assess GPU-MP and compare it with cuPDLPx and Gurobi, on an MCND problem arising in logistics.

\subsection{Datasets \& Configurations}

In detail, we consider a variant of the middle-mile network routing and design, where the goal is to minimize the cost of transporting commodities from Fulfilment Centres (FCs) to Delivery Stations (DSs) via Sort Centers (SCs).  This is a key problem in modern logistics, with instances reaching hundreds of million of paths \cite{middle-mile-TRB-paper}. We use a dataset generator to create instances of varying difficulty.  The experiments were conducted on a computing cluster with a memory configuration that favours Gurobi.  cuPDLPx runs under default configuration (stopping error $10^{-4}$) and extended time limit to 7200s for large instances. We use Gurobi 12.0.0 with parameters \texttt{OptimalityTol}, \texttt{BarConvTol} set to $10^{-4}$. The algorithm terminates when the relative primal infeasibility $r_\text{primal}$ and relative duality gap $r_\text{gap}$ fall below $10^{-4}$. 
In this way, the two GPU methods use the same threshold for the same stopping criteria.

The evaluation metrics include the optimality gap:
\[
{{\small
\text{gap(\%)} = \frac{\text{objective}_\text{method A} - \text{Gurobi objective}}{\text{Gurobi objective}}\times100,
}}
\] 
\normalfont
and three feasibility metrics: the number of edges whose flow exceeds the capacity (\texttt{\#viol. edges}); the excess flow summed over these edges (\texttt{Viol.}); and the average violation rate relative to capacity (\texttt{Avg. viol.}). We also define the normalized total infeasibility $\mathcal{I}(x,y)\doteq$
\[
  \frac{\big\|\big(\textstyle\sum_{p\in\mathcal{P}_k}x_p-1\big)_{k}\big\|_2}{1+\sqrt{K}} +\frac{ \big\|([\sum_{p \ni e}o_kx_p-c_ey_e]_+)_{e}\big\|_2}{1+\|(c_e)_e\|_2}.
\]
Appendix~D details the datasets and software configurations.

\subsection{Evaluation Results} \label{subsection:Results}

Table~\ref{tab:results-linear} reports the results for linear cost functions.  Gurobi provides optimal solutions before running out-of-memory (OOM), and cuPDLPx achieves small optimality gap.  GPU-MP achieves violation rate $< 0.001\%$ and gap $\sim$$0.02\%$ for almost all instances, matching the stopping criterion. When Gurobi is OOM, the solutions of the GPU methods are similar (gap $\sim$$0.02\%$). In terms of wall-clock time, GPU-MP is faster than cuPDLPx. For small instances, GPU-MP is slower than both baselines. For instances with $\sim$$7$M--$25$M paths, GPU-MP is slower by $1.1\times$--$1.7\times$; and for $\!>\!25$M paths, it is faster than cuPDLPx by $1.5\times$ to $3.4\times$.  Finally, GPU-MP produces solutions with negligible violation on instances exceeding $150$M paths, whereas Gurobi is OOM on instances of $\sim$$100$M paths and cuPDLPx can provide solutions up to $127$M paths. 
Fig.~7 in Appendix~D shows the instances each method solves within a time budget for linear but also for quadratic cost where Gurobi runs OOM much earlier. Tables 6 and 7 therein provide experiments on more instances.

Table \ref{tab:iteration-comparison-main} compares GPU-MP and cuPDLPx in terms of iterations (until convergence) and average time per iteration. We verify that GPU-MP needs substantially less iterations (up to $\times 7$ fewer), whereas its iteration duration can be up to $\sim 2.5$ times longer. This is expected since it includes 2 prox steps. In other words, MP pays more per iteration but needs fewer of them. In the appendix, Table~12 includes results for more instances and Table~13 dissects the per-iteration time of MP, where the edge-load calculations (required for the gradients) take $\sim 70\%$ of the overall time budget. Comparing also the reported times in Tables \ref{tab:iteration-comparison-main} and \ref{tab:results-linear}, we verify that MP's initialization takes at most $1.5\%$ of its total solution time - an advantage of our specialized GPU-FOM initialization.

\begin{table}[t]
\centering
\footnotesize
\setlength{\tabcolsep}{2.2pt}
\begin{tabular}{@{}lcccc@{}}
\toprule
& \multicolumn{2}{c}{cuPDLPx}
& \multicolumn{2}{c}{GPU-MP} \\
\cmidrule(lr){2-3}
\cmidrule(l){4-5}
\multicolumn{1}{l}{$(E,K,P)$}
& \multicolumn{1}{c}{Iter. $(\times 10^3)$}
& \multicolumn{1}{c}{ms/iter.}
& \multicolumn{1}{c}{Iter. $(\times 10^3)$}
& \multicolumn{1}{c}{ms/iter.} \\
\midrule  
$(4.4\mathrm{k},10\mathrm{k},9.8\mathrm{M})$
    & 25.6  & 1.91  & 12  & 3.96 \\
$(2.3\mathrm{k},2\mathrm{k},25.7\mathrm{M})$
    & 53.8  & 5.74  & 13  & 13.6 \\
$(12.7\mathrm{k},60\mathrm{k},58.7\mathrm{M})$
    & 27.2  & 12.3  & 5   & 27.2 \\
$(12.5\mathrm{k},60\mathrm{k},83.9\mathrm{M})$
    & 48.6  & 17.7  & 11  & 39.9 \\
$(4.5\mathrm{k},10\mathrm{k},111\mathrm{M})$
    & 80.6  & 25.7  & 11  & 63.2 \\
\bottomrule    
\end{tabular}
\caption{Iteration count and avg time for instances with different number of edges $E$, commodities $K$ and paths $P$.}
\label{tab:iteration-comparison-main}
\end{table}

\begin{figure}[t]
\centering
\includegraphics[width=0.9\columnwidth]{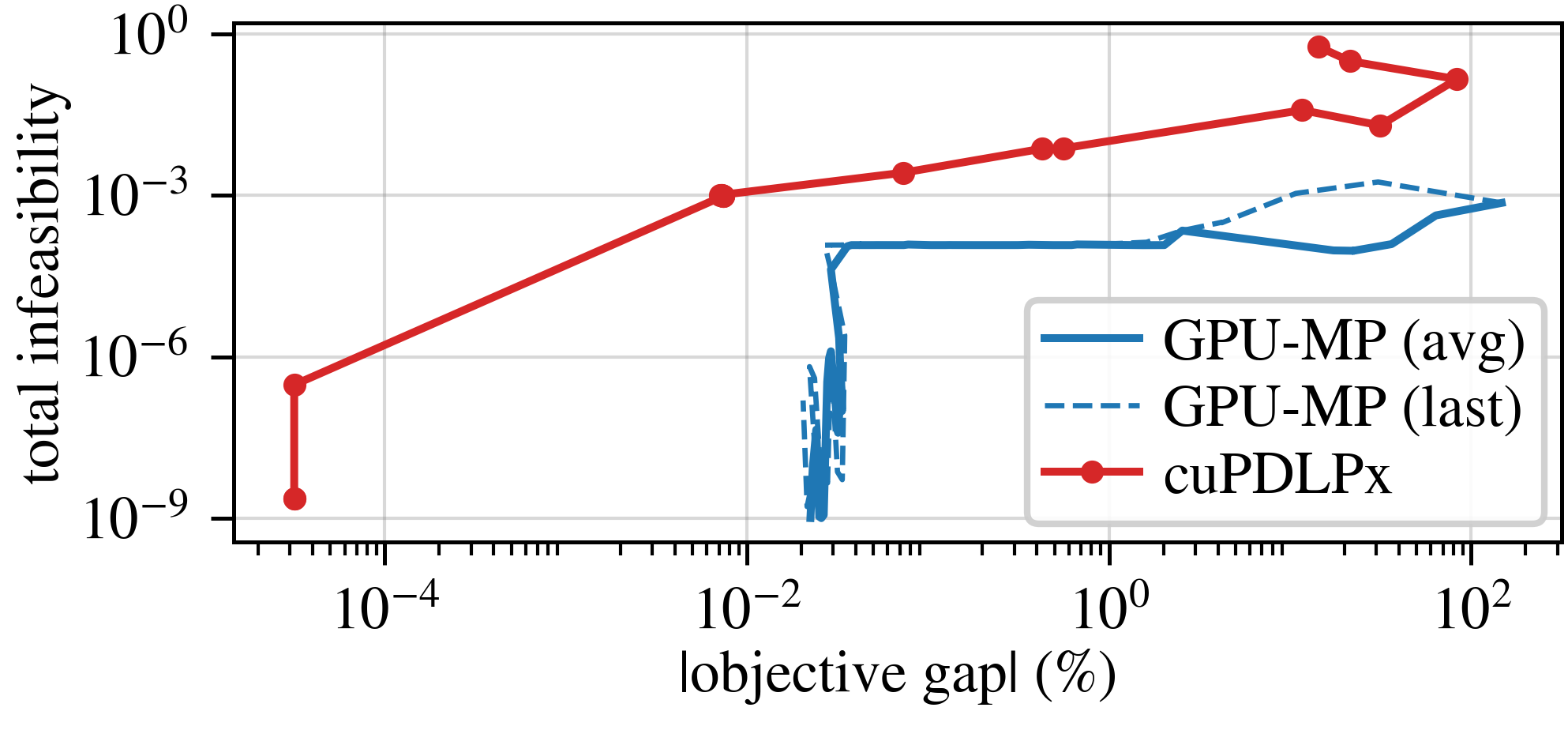}
    \caption{Gap and infeasibility on instance $120$-$20$-$240$, $P\!=\!10M$ for increasing wall-clock time budget.}
    \label{fig:gap_vs_infeasibility-main}
\end{figure}

We conduct additional experiments to understand the transient behavior of GPU-MP and cuPDLPx. Fig. \ref{fig:gap_vs_infeasibility-main} plots their normalized total infeasibility and optimality gap, when stopped at a wall-clock time-budget that increases from 0.01 seconds to 55 seconds. The initial points (small budget) are those on the right-top corner, while the ideal result is the lower-left corner. Overall, MP offers the more feasible iterate at matched accuracy. In particular, at a $1\%$ gap, its curve lies $\sim 2$ orders of magnitude below cuPDLPx, i.e., at comparable objective quality the MP iterate is closer to feasibility. Figures 8 and 9  in Appendix~D extend this comparison by reporting the KKT residuals and constraint violations, on different instances, 
while Tables~10 and~11 show their solution quality at common targets on the objective gap and the total infeasibility.
It is evident that the error profile of the two methods differs in a way that matters under a time limit. The error of a generic GPU solver is distributed across all constraints, including those whose violation makes the solution meaningless. On the other hand, Mirror Prox with the proposed map geometry is usable even on instances where the time budget does not suffice to reach the target error.

Further experiments are deferred to Appendix~D, 
and summarized here.
The same GPU-MP framework handles quadratic costs and convex non-linear constraints, with gaps below $0.1\%$ on the instances that Gurobi can solve, while Gurobi runs out of memory for instances with $\ge 0.6$M paths (Tables~7 and~8).
Our ablations (Tables~16 to~20) show that the adaptive dual box makes MP practical at scale. Without this enhancement, MP does not converge within two hours on the tested instances with $9.8$M paths and more. On top of it, the other enhancements yield a further speed-up of up to $7.1\times$. For example, we assessed the performance of our step rule in Fig. 11, showing that our adaptive step outperforms every fixed step multiplier we tested. 
The appendix also evaluates how the GPU design choices impact the convergence (Tables~14 and~15).
We verified the convergence of GPU-MP in Fig. 10, observing it decays faster than $\mathcal O(1/T)$ bound.

\section{Conclusion and Outlook} \label{sec:conclusions}

We presented a problem-specific GPU Mirror-Prox solver for continuous multi-commodity routing and network design. By co-designing a mixed mirror geometry with problem-specific data layouts and CUDA kernels, GPU-MP combines the desirable $\mathcal{O}(1/T)$ convergence and logarithmic path-count dependence with streamlined GPU execution based on closed-form, fully parallelizable iterations. Experiments on large synthetic middle-mile logistics instances show that GPU-MP achieves approximately $0.02\%$ optimality gap with negligible capacity violation and remains memory-feasible beyond 150 million paths, where cuPDLPx and Gurobi run out of memory. Beyond MCND, our proposal can contribute to accelerating variational inequalities and online decision-making problems on modern GPU architectures. Interesting directions for future work include the design of practical enhancements such as adaptive preconditioning and reducing the prox map workload; and naturally, to employ GPU-MP as a continuous-relaxation engine for fixed-charge network-design and other discrete MCND problem variants.

\bibliography{aaai2027}

\newpage

\section*{Appendix Overview}

This appendix complements the paper in four directions:
\emph{(i)} it provides the complete algorithmic pipeline; \emph{(ii)} the supporting theoretical analysis; \emph{(iii)} the details of the GPU co-design; and \emph{(iv)} additional empirical evidence. The sections are self-contained and may be read selectively as follows. 

\begin{itemize}
    \setlength{\itemsep}{4pt}
    \item \textbf{Appendix~\ref{appendix:additional-subroutines}: Auxiliary Routines.}
    Contains the following subsections:
    \begin{enumerate}[leftmargin=2em, labelsep=0.5em]
        \item[\textbf{A1}:] The Support Solver Routine;
        \item[\textbf{A2}:] Initialization Routine;
        \item[\textbf{A3}:] Termination \& Solution Selection Routines, including also the full GPU-MP pipeline.
    \end{enumerate}
    
    \emph{Detailed Contents}: support solver and its GPU implementation; Slater-point calculation; dual-bound initialization; mixed-geometry step calculation; convergence check; solution selection; GPU-MP pipeline; function calls and dependencies.

    \item \textbf{Appendix~\ref{appendix:proofs}: Theoretical Proofs and Analysis.}  With the following subsections:
    \begin{enumerate}[leftmargin=2em, labelsep=0.5em]
        \item[\textbf{B1}:] Proof of Lemma 1;
        \item[\textbf{B2}:] Dual Domain Restriction;
        \item[\textbf{B3}:] Proof of Theorem 1;
        \item[\textbf{B4}:] Iteration Complexity of MP and PDHG
        \item[\textbf{B5}:] Convergence Comparison with PDHG.
        \item[\textbf{B6}:] Convergence analysis for enhanced algorithm
    \end{enumerate}

\emph{Detailed Contents}: Lemma 2 (bounded dual domain); Assumptions of MP; Derivation of Mixed-map geometry; Lipschitz constants calculation; Analysis of PDHG; Convergence analysis for enhanced algorithm

    \item \textbf{Appendix~\ref{appendix:implementation-details}: Implementation Details.} Contains the subsections:
    \begin{enumerate}[leftmargin=2em, labelsep=0.5em]
        \item[\textbf{C1}:] GPU - Algorithm Co-Design;
        \item[\textbf{C2}:] Practical Enhancements. 
    \end{enumerate}

    \emph{Detailed Contents}: GPU background and key elements; Algorithm Implementation details; Co-design principles; Practical enhancements details; Comparison with other GPU implementations; Details of adopted enhancements.

    \item \textbf{Appendix~\ref{appendix:additional-results}: Experiment Details \& Additional Results.}
    With the following subsections:
    \begin{enumerate}[leftmargin=2em, labelsep=0.5em]
        \item[ \textbf{D1}:] Dataset Description;
        \item[\textbf{D2}:] Experiment Setting;
        \item[\textbf{D3}:] Additional experiment results; 
        \item[\textbf{D4}:] Transient Behaviour of GPU-MP \& cuPDLPx;
        \item[\textbf{D5}:] Scalability \& Convergence Experiments; 
        \item[\textbf{D6}:] GPU Design Evaluations and Ablations. 
    \end{enumerate}

    \emph{Detailed Contents}: dataset generation details; experiments with quadratic objective; experiments with non-linear constraints; comparison of cuPDLPx and GPU-MP; scalability and convergence plots; timing analysis of GPU-MP; parameter sensitivity; Ablations for enhancements and GPU design.

\end{itemize}

We note that, in some subsections, we locally redefine a few variables and parameters to facilitate the presentation within these subsections.

\appendix

\section{Auxiliary Routines} \label{appendix:additional-subroutines}

\subsection{A1. The Support Solver Routine} 
Algorithm~\ref{alg:mirror-prox-mcnd} requires several quantities that are not available in closed form, such as a Slater vector $(\bar x,\bar y)$ and a dual lower bound $q(\lambda^0)$, which define the radius $R_e$ of the dual set (Lemma~\ref{lem:bounded-dual-domain}). Fortunately, the calculation of these quantities can be stated as an instance of the uncapacitated problem $\mathbb{P}_2$, and differ only in the edge cost $\ell_e$. Hence, we explain here how we can solve $\mathbb{P}_2$ efficiently and parallelize it in a GPU.

Recall that $\mathcal{X}$ is the product of the $|\c P_k|$-dimension simplices, $k\in\c K$. Now, to facilitate the presentation below, instead of using the cost functions $\ell_e:\c X\mapsto \mathbb R_+$ defined in Section \ref{sec:prelimi}, we redefine these costs as \(\phi_e\big(\mu_e(x)\big)\), where $\phi_e:\mathbb R_+\mapsto \mathbb R_+$ is a convex differentiable function that maps the total edge load to the incurred cost for each edge, and 
\[
\mu_e(x)\doteq \sum_{k\in\mathcal K}\sum_{p\in\mathcal P_k:\,p\ni e} o_k x_p
\]
returns the total load traversing that edge. Hence, our goal is to design a support solver for the restated $\mathbb{P}_2$:
\begin{equation}
    \min_{x\in\mathcal X}\ f(x) \doteq \sum_{e\in\mathcal E}\phi_e\big(\mu_e(x)\big),
    \label{eq:P2generic}
\end{equation}
The gradient of this function has the path-wise form:
\begin{equation}
    \big[\nabla f(x)\big]_p \;=\; o_{k(p)}\sum_{e\in p}\phi_e'\big(\mu_e(x)\big),
    \qquad p\in\mathcal P_k .
    \label{eq:P2grad}
\end{equation}
We tackle \eqref{eq:P2generic} with the accelerated exponential-weights method of \citep{vu2021fast}. This is an extension of the standard Mirror Descent method that achieves faster convergence. We note that this method is designed for convex problems (as $\mathbb{P}_2$) not convex-concave formulations. 

The main iteration of the method is the so-called \emph{logit map}
\begin{equation}
    \Lambda_p(x)\doteq\frac{\exp(x_p)}{\sum_{q\in\mathcal P_k}\exp(x_q)},
    \qquad p\in\mathcal P_k, k\in\mathcal K,
    \label{eq:logit}
\end{equation}
i.e, the commodity-wise softmax of the $x$-block in Lemma~\ref{lem:closed-form-mirror-prox-updates}. The method's advantage stems from the extrapolation and weighted step $\gamma^{ew}_t$. The method keeps temporary variables registers $\hat x$ and $x^{tmp}$ for the needs of this mixing, and adapts the step at each iteration. It returns the final iterate $x_T$ after a fixed number of iterations $T$, or whenever an adopted termination criterion is satisfied. We name this routine \textsc{AccelExpWeights} and summarize its pseudocode in Alg. \ref{alg:amd}. 

\begin{algorithm}[t]
\caption{Accelerated Exponential Weights}
\label{alg:amd}
\begin{algorithmic}[1]
{\small{
\Function{AccelExpWeights}{$(\phi_e)_e$; $\beta$; $T$; $\mathrm{stop}(\cdot)$; $T_{\mathrm{chk}}$}
  \State $\hat x_0\!\leftarrow\!0$, $x_0\!\leftarrow\!0$, $\alpha_0\!\leftarrow\!0$, $\gamma_0^{ew}\!\leftarrow\!1/\beta$ \hfill\emph{(initialize)}
  \For{$t=1,2,\dots,T$}
     \State $x^{tmp}_t \leftarrow \Lambda(\hat x_{t-1})$ \hfill\emph{(softmax per commodity)}
     \State $x_t \leftarrow \alpha_{t-1}x_{t-1}+(1-\alpha_{t-1})x^{tmp}_t$
     \State $\gamma_t^{ew} \leftarrow \tfrac12\big[2\gamma_{t-1}^{ew}+\gamma_0^{ew}+\sqrt{4\gamma_{t-1}^{ew}\gamma_0^{ew}+(\gamma_0^{ew})^2}\,\big]$
     \State $\alpha_t \leftarrow \gamma_{t-1}^{ew}/\gamma_t^{ew}$
     \State $\bar x^{tmp}_t \leftarrow \alpha_t x_t+(1-\alpha_t)x^{tmp}_t$
     \State $g_t \leftarrow \nabla f(\bar x^{tmp}_t)$ \hfill\emph{(compute edge loads, then \eqref{eq:P2grad})}
     \State $\hat x_t \leftarrow \hat x_{t-1}-(1-\alpha_t)\gamma_t^{ew} g_t$
     \If{$t \bmod T_{\mathrm{chk}}=0$ \textbf{and} $\mathrm{stop}(x_t)$}
        \State \textbf{break}
     \EndIf
  \EndFor
  \State \Return $x_t$
\EndFunction
}}
\end{algorithmic}
\end{algorithm}

For our problem above, Algorithm~\ref{alg:amd} achieves convergence $\mathcal{O}\!\left(\beta\Theta_x/T^2\right)$, which stems by tailoring the analysis of \citep{vu2021fast} to the parameters of $\mathbb P_2$. In particular, recall that $\Theta_x$ is the diameter of $\c X$, and we defined here $\beta$ to be the Lipschitz constant of the $\nabla f(x)$. For the interested reader we provide further details of this derivation in the sequel.

First, let us define $B$ as the flow-weighted incidence matrix, with $B_{ep}=o_{k(p)}\mathbf{1}_{\{p\!\ni e\}}$, so that we can write $\mu_e(x)=[Bx]_e$. Recall also that 
\begin{align*}
&\nu_B=\sqrt{\sum_{k\in \c K}o_k^2 m_k}, \ \ m_k=\max_{p\in\mathcal P_k}|p|, \ \  \Theta_x=\sum_{k\in \c K}\log|\mathcal P_k|.
\end{align*}
Using the $x$-block norms $\|x\|_x=\sqrt{\sum_k\|x_k\|_1^2}$ and $\|\xi\|_{x,*}=\sqrt{\sum_k\|\xi_k\|_\infty^2}$ (the standard $\ell_1$ and $\ell_\infty$ norms of entropic Bregman), the triangle and Cauchy--Schwarz inequalities for any pair of vectors $\Delta x$ and $u$ we get:
\begin{equation}
    \|B\Delta x\|_2\le \nu_B\|\Delta x\|_x ,
    \qquad
    \|B^{\top}u\|_{x,*}\le \nu_B\|u\|_2 .
    \label{eq:Bbounds}
\end{equation}
Consequently, if every $\phi_e'$ is $\kappa$-Lipschitz then $\nabla f$ is $\beta$-Lipschitz with respect to $\|\cdot\|_x$ with
\begin{equation}
    \beta\;\le\;\kappa\,\nu_B^{2}. \label{eq:smoothness}
\end{equation}
Indeed, $\forall x,x'\in\mathcal X$, if we let $\phi'(\cdot)\doteq(\phi'_e(\cdot), e\in\c E)$, we get:
\begin{align*}
    &\|\nabla f(x)-\nabla f(x')\|_{x,*} 
    =\big\|B^\top\big(\phi'(Bx)-\phi'(Bx')\big)\big\|_{x,*} \\
    &\le\nu_B\,\big\|\phi'(Bx)-\phi'(Bx')\big\|_2 \le\nu_B\,\kappa\,\|Bx-Bx'\|_2 \\
    &\le\nu_B\,\kappa\,\nu_B\,\|x-x'\|_x =\kappa\,\nu_B^2\,\|x-x'\|_x,
\end{align*}
which concludes this analysis.

\subsubsection{GPU implementation}
Finally, we stress that Algorithm \ref{alg:amd} itself is fully parallelized for the GPU. Namely, the support solver keeps four path-length vectors $(x, \hat x, x^{tmp}, \bar x^{tmp})$, the gradient, and the edge-load vector, and it runs entirely on the GPU. Actually, it reuses the kernels of Algorithm~\ref{alg:mirror-prox-mcnd}, including the edge-load reduction (one block per edge, over the edge-to-path list), the path-wise gradient \eqref{eq:P2grad} (over the path-to-edge list), and the commodity-wise softmax \eqref{eq:logit} with an in-block reduction (hence using only the fast memory). 
Lines 5, 8, and 10 of Algorithm~\ref{alg:amd} are element-wise updates that can be implemented with one thread per path. The scalar sequences $\{\gamma_t^{ew},\alpha_t\}$ are data-independent (same for all instances) and can be precomputed. Therefore, the iteration of this support algorithm contains no per-iteration GPU-wide reductions, and the only global reductions are the feasibility test and the objective evaluation, performed every $T_{\mathrm{chk}}$ iterations.

\subsection{A2: Initialization Routine} 

\begin{algorithm}[t]
\begin{algorithmic}[1]
{\small{
\Function{Init}{$f$, instance}
  \State $(\bar x,\bar y) \gets \Call{FindSlaterPoint}{\text{instance}}$ 
  \State $\mu_e \gets \sum_{k}\sum_{p\in \c P_k:\,e\in p} o_k \bar x_p,\ \forall e$ \hfill\emph{(edge loads at $\bar x$)}
  \State $s_e \gets c_e \bar y_e - \mu_e > 0,\ \forall e$ \hfill\emph{(per-edge Slater margin)}
  \State $q_0 \gets q(0)\!=\!\min_{x\in\mathcal X,y\in\mathcal Y} f(x,y)$ \emph{(dual bound at $\lambda_0\!=\!0$)}
  \State $R_e \gets \frac{f(\bar x,\bar y) - q_0}{s_e}, e\!\in\! \c E$ \hfill\emph{(edge dual radius, Lem.~\ref{lem:bounded-dual-domain})}
  \State $\eta_x,\eta_y,\eta_\lambda,\eta \!\gets \!\Call{ComputeMixedSetup}{f,\text{instance},\{R_e\}}$ %
  \State $x_1 \gets x_\mathrm{uniform}$;\quad $y_{1} \gets 0$;\quad $\lambda_1 \gets 0$
  \State \Return $z_1=(x_1,y_1,\lambda_1)$, $\{R_e\}$, $q_0$, $(\eta_x,\eta_y,\eta_\lambda)$, $\eta$
\EndFunction
\State
\Function{InitWarm}{$f$, instance}
  \State $(\bar x,\bar y) \gets \Call{FindSlaterPoint}{\text{instance}}$ 
  \State $\mu_e \gets \sum_{k}\sum_{p\in \c P_k:\,e\in p} o_k \bar x_p,\ \forall e$ \hfill\emph{(edge loads at $\bar x$)}
  \State $q_0 \!\gets\! q(0)\!=\!\min_{x\in\mathcal X,y\in\mathcal Y} f(x,y)$ \emph{(dual bound at $\lambda_0=0$)}
  \State $R_e = \kappa_{\mathrm{floor}}\,\frac{b_e}{c_e}, e\!\in\!\c E$ \hfill\emph{(practical edge dual radius)}
  \State $\eta_x,\eta_y,\eta_\lambda,\eta \!\gets \!\Call{ComputeMixedSetup}{f,\text{instance},\{R_e\}}$ 
  \State $x_1 \gets \bar x$;\quad $y_{1,e} \gets \mu_e/c_e,\ \forall e$;\quad $\lambda_{1,e} \gets b_e/c_e$
  \State \Return $z_1=(x_1,y_1,\lambda_1)$, $\{R_e\}$, $q_0$, $(\eta_x,\eta_y,\eta_\lambda)$, $\eta$
\EndFunction
}}
\end{algorithmic}
\caption{Initialization for Algorithm~\ref{alg:mirror-prox-mcnd}}
\label{alg:init}
\end{algorithm}

Algorithm \ref{alg:mirror-prox-mcnd} requires an initialization routine to calculate the mixed setup and the parameters such as the steps $\eta, \eta_x,\eta_y,\eta_\lambda$, the edge dual domain bound $(R_e)_e$ (Lemma~\ref{lem:bounded-dual-domain}), and the dual lower bound $q_0$. We provide two variants that share most computations and differ only in the dual domain bounds $(R_e)_e$ and initial point $z_1$, see Algorithm~\ref{alg:init}.

\textbf{$\Call{Init}{\cdot}$} (\emph{prox-center start}). This variant is considered in the proof of Theorem~\ref{thm:convergence-cont-mirror-prox} and is called by Alg.~\ref{alg:mirror-prox-mcnd}. It sets $x$ at the $\omega$-center of the product of simplices, $x_1=\big(\tfrac{1}{P_k}\mathbf 1_{P_k}, k\!\in\!\c K \big)$, where $\mathbf 1_{P_k}$ is the unit vector of length $P_k$, and sets $y_1\!=\!0$, $\lambda_1\!=\!0$. Its dual bounds follow the rule of
Lemma~\ref{lem:bounded-dual-domain}.

\textbf{$\Call{InitWarm}{\cdot}$} (\emph{feasible warm start}). This is a practical enhancement used by Alg.~\ref{alg:mirror-prox-mcnd-full}. It uses the Slater point to warm-start every block: $x_1=\bar x$, $y_{1,e}=\mu_e/c_e$, and $\lambda_{1,e}=b_e/c_e$, where with slight abuse of notation we defined $\mu_e=\mu_e(\bar x)$ which is the total flow traversing edge $e$ under routing $\bar x$. Its dual bounds follow the adaptive rule detailed in Appendix~\ref{appendix:implementation-details}.

\begin{algorithm}[t]
\begin{algorithmic}[1]
{\small{
\Function{ComputeMixedSetup}{$f$, instance, $\{R_e\}$}
  \State $\nu_B \gets \sqrt{\sum_{k} o_k^2 m_k}$; $m_k=\max_{p\in \c P_k}|p|$; $c\gets\max_e c_e$ $\nu_W \gets \sqrt{\textstyle\sum_k o_k^2\max_{p\in\c P_k}\textstyle\sum_{e\in p}a_e^2}$
  \State $\Theta_x \gets \sum_k \log P_k$;\quad $\Theta_y \gets E/2$;\quad $\Theta_\lambda \gets \tfrac12\|R\|_2^2$ %
  \State $L_{ij}\!\gets\!0$; $L_{x\lambda},L_{\lambda x}\!\gets\!\nu_B$;\ \ $L_{y\lambda},L_{\lambda y}\!\gets\!c$;  $L_{xx}\!\gets\!2\nu_W\nu_B$ (quad. cost only) %
  \State $M_{ij} \gets L_{ij}\sqrt{\Theta_i\Theta_{j}},\ \forall i,j\!\in\!\{x,y,\lambda\}$;\quad $ L \gets \sum_{ij} M_{ij}$
  \ForAll{$i \in \{x,y,\lambda\}$}
     \State $\sigma_i \gets \big(\textstyle\sum_{j} M_{ij}\big)/ L$;\quad $\gamma_i \gets \sigma_i/\Theta_i$;\quad $\mu_i \gets \sqrt{\gamma_i}$
  \EndFor
  \State $\eta \gets 1/(\sqrt 2\, L)$;\quad $\eta_i \gets \eta/\gamma_i,\ \forall i$ %
  \State \Return $(\eta_x,\eta_y,\eta_\lambda),\ \eta$
\EndFunction
}}
\end{algorithmic}
\caption{Geometry-aware Step Calculation}
\label{alg:mixed}
\end{algorithm}
\begin{algorithm}[t]
\begin{algorithmic}[1]
{\small{
\Function{FindSlaterPoint}{instance}
  \State $\bar y \gets \mathbf 1$ %
  \Statex \quad\textit{// Stage 1: trivial closed-form candidates}
  \ForAll{$x \in \{\text{shortest-path},\ \text{uniform-split path }\}$}
     \If{$(\max_{e\in \c E} \mu_e(x)/c_e) < 1$}
        \Return $(x,\ \bar y)$ 
     \EndIf
  \EndFor
  \Statex \quad\textit{// Stage 2: solve Slater feasibility problem; adapt margin}
  \State $\delta \gets 0.5$ ;\quad $\beta \gets 2\nu_B^2$ \hfill\emph{(smoothness of $\Phi_\delta$, cf. Eq.~\ref{eq:smoothness})}
  \Repeat
     \State $\phi^\delta_e(\mu) \gets \big([\,\mu-(1-\delta)c_e\,]_+\big)^2,\ \forall e\in \c E$ %
     \State $\bar x \gets \Call{AccelExpWeights}{\{\phi^\delta_e\},\, \beta,\, T_{\max},\, \mathrm{stop},\, T_{\mathrm{chk}}}$ %
     \Statex \hfill with $\mathrm{stop}(x)\!\doteq\! \big[\max_e \mu_e(x)/c_e < 1\big]$
     \If{$\max_e \mu_e(\bar x)/c_e \ge 1$}
        \State $\delta \gets \delta/2$ \hfill\emph{(margin too ambitious: $\delta > 1-\rho^\star$)}
     \EndIf
  \Until{$\max_e \mu_e(\bar x)/c_e < 1$}
  \State \Return $(\bar x,\ \bar y)$
\EndFunction
}}
\end{algorithmic}
\caption{Slater-point Routine}
\label{alg:slater}
\end{algorithm}

Both functions share the following. They first obtain a Slater vector $(\bar x, \bar y)$ by calling $\Call{FindSlaterPoint}{\cdot}$. This is a different routine, see Alg. \ref{alg:slater}, and we return to it in the sequel. Then, Algorithm \ref{alg:init} calculates the edge loads at $\bar x$ (lines 3 and 14).
They then differ in how the dual domain bounds $(R_e)_e$ are set.
$\Call{Init}{\cdot}$ uses the value of Lemma~\ref{lem:bounded-dual-domain}. It forms the per-edge Slater margin $s_e$ (line~4) and a valid dual bound $q_0$ (line~5), and sets $R_e\!=\!\big(f(\bar x,\bar y)\!-\!q_0\big)/s_e$ (line~6). 
$\Call{InitWarm}{\cdot}$ instead uses the practical rule $\kappa_{\mathrm{floor}}\,\frac{b_e}{c_e}, e\!\in\!\c E$ (line~16), which is subsequently adapted at run time (Appendix~\ref{appendix:implementation-details}). Though this rule needs no dual bound, we still compute $q_0$ (line~15) as it seeds the running dual lower bound.

Computing $q_0$ amounts to solving $q(0)\!=\!\min_{x, y} f(x,y)$
\begin{align*}
=\min_{x\in\c X}\Big\{\sum_{e \in \c E} a_e \mu_e(x)\ \text{or}\ \sum_{e \in \c E} a_e\mu_e(  x)^2\Big\} + \min_{  y\in \c Y}\sum_{e\in \c E} b_e y_e
\end{align*}
which is optimized for $y\!=\!0$ and hence matches $\mathbb{P}_2$ with linear or quadratic objectives. Therefore, we can compute $q(0)$ using Algorithm~\ref{alg:amd}. For the quadratic objective, we take a lower bound as described in Appendix A3, which may be looser but simpler to obtain. And both variants compute the step sizes (lines~7 and~17) by calling $\Call{ComputeMixedSetup}{\cdot}$, which is detailed in Algorithm \ref{alg:mixed}. This routine simply returns the various parameters involved in the calculation of the steps, based on the problem's data.

Finally, we elaborate on the Slater calculation (lines 2, 13), which is described in Algorithm \ref{alg:slater}. Since increasing $y$ loosens the capacity constraints, we fix $\bar{y}\!=\!1$. Then, we find a $x$ with $\mu_e(x)\!<\!c_e, \forall e\!\in\! \c E$ as follows. First, in \emph{Stage 1} (lines 3-6) we assess trivial candidates such as the shortest-path routing and the uniform-split routing. If either satisfies the condition $(\max_{e\in \c E} \mu_e(x)/c_e)<1 $, we accept it and terminate. 

Otherwise, we proceed to \emph{Stage 2}. We define a margin $\delta>0$, and solve the problem:
\begin{align}
    \mathbb{SL}:\ \ \min_{x\in\c X} \Phi_\delta(x)\doteq\sum_{e\in\mathcal E}\bigl[\,\mu_e(  x)-(1-\delta)c_e\,\bigr]_+^2.
\end{align}
It is easy to see that $\mathbb{SL}$ has the structure of $\mathbb{P}_2$, thus can be solved by the Support Solver, Alg.~\ref{alg:amd}, with gradient:
\[
\begin{aligned}
\bigl(\nabla\Phi_\delta\bigr)_p 
&= 2\,o_{k(p)}\sum_{e\in p}\bigl[\mu_e(  x)-(1-\delta)c_e\bigr]_+
\end{aligned}
\]
\noindent Stage 2 implements an adaptive resizing. We initialize $\delta\!=\!0.5$ and run the accelerated MD on ($\mathbb{SL}$). Defining:
\[
\rho^\star \doteq \min_{  x\in\mathcal X}\max_{e\in \c E} \mu_e(  x)/c_e,
\]
the Slater condition is equivalent to $\rho^\star<1$ and the deepest achievable relative slack is $1-\rho^\star$. We proceed as follows:
\begin{itemize}
    \item Every $T_{\mathrm{check}}$ iterations (e.g., $0.1k$), evaluate $\max_e\mu_e(  x_T)/c_e$ on $\bar{x}_T$. Stop when $\max_e\mu_e/c_e<1$, regardless of the $\Phi_\delta$ value, and return that point as $\bar{x}$.
    \item If after $T_{\max}$ iterations (e.g., $2k$) or at convergence it remains $\Phi_\delta>0$ and $\max_e\mu_e/c_e\ge1$, the margin seems too ambitious ($\delta>1-\rho^\star$). Halve $\delta$ and warm-start.
\end{itemize}

Once $\delta\le 1-\rho^\star$, it is $\min_{x}\Phi_\delta\!=\!0$, and the support solver  returns a point with margin $\delta$ given enough inner iterations (i.e. $T_{\max}$ large enough to attain $\max_e\mu_e/c_e<1$). As the Slater condition guarantees $1\!-\rho^\star>0$, the halving reaches $\delta\le 1\!-\!\rho^\star$ in at most $\lceil\log_2(\delta_0/(1\!-\rho^\star))\rceil$ rounds, so the procedure terminates in finite iterations.

\subsection{A3: Termination and Solution Selection Routines} 

The two final routines used in GPU-MP are related to checking the iterations' convergence and returning the best available solution. We start however by explaining the metric of KKT residuals, which is used in both of these.

\begin{algorithm}[t]
\begin{algorithmic}[1]
{\small{
\Function{ComputeKKT}{$z=(x,y,\lambda)$, dual bound $q^\star$}
  \State $v_e \gets \sum_{p\ni e} o_k x_p - c_e y_e,\ \forall e$ \hfill\emph{(capacity violation)}
  \State $r_p \gets \big\|[v]_+\big\|_2 \big/ \big(1+\sqrt{\sum_e c_e^2}\big)$ \hfill\emph{(rel. primal residual)}
  \State $r_g \!\gets\! \big(f(x,y) \!-\! q^\star\big) \big/ \big(1+|f(x,y)|\!+\!|q^\star|\big)$ \hfill\emph{(rel. dual. gap)}
  \State \Return $(r_p,\,  r_g)$ 
\EndFunction
\State
\Function{SatisfiesCertificate}{$r_p,\, r_g,\, \epsilon_p,\, \epsilon_g$}
  \State \Return $(r_p \le \epsilon_p)\ \wedge\ (r_g \ge 0)\ \wedge\ (r_g \le \epsilon_g)$ \hfill\emph{(feasible $\wedge$ valid, small gap)}
\EndFunction
\State
\Function{ConvergenceCheck}{$\bar z,\, z_{\mathrm{last}},\, q^\star,\, \epsilon_p,\, \epsilon_g$}
  \ForAll{$z \in \{\bar z,\, z_{\mathrm{last}}\}$}
     \State $(r_p,\, r_g)(z) \gets \Call{ComputeKKT}{z,\, q^\star}$
  \EndFor
  \State \Return $\exists z\! \in\! \{\bar z, z_{\mathrm{last}}\}: \Call{SatisfiesCertificate}{r_p(z), r_g(z), \epsilon_p, \epsilon_g}$
\EndFunction
}}
\end{algorithmic}
\caption{Convergence check}
\label{alg:kkt}
\end{algorithm}

\begin{algorithm}[t]
\begin{algorithmic}[1]
{\small{
\Function{SelectBest}{$z_A,\, z_B$;\ $\epsilon_p$} %
  \State $\mathrm{feas}_A \gets \big[\,r_p(z_A)\le\epsilon_p\,\big]$;\quad $\mathrm{feas}_B \gets \big[\,r_p(z_B)\le\epsilon_p\,\big]$
  \If{$\mathrm{feas}_A \wedge \mathrm{feas}_B$} \Comment{both feasible $\to$ smaller objective}
     \State \Return $\arg\min_{z\in\{z_A,\,z_B\}} f(z)$ 
  \ElsIf{$\mathrm{feas}_A$} \Comment{only $z_A$ feasible}
     \State \Return $z_A$ 
  \ElsIf{$\mathrm{feas}_B$}  \Comment{only $z_B$ feasible}
     \State \Return $z_B$
  \Else \Comment{both infeasible $\to$ smaller violation}
     \State \Return $\arg\min_{z\in\{z_A,\,z_B\}} r_p(z)$ 
  \EndIf
\EndFunction
}}
\end{algorithmic}
\caption{Solution selection Routine}
\label{alg:select}
\end{algorithm}

In detail, we employ the relative KKT residuals as the termination criteria for Alg.~\ref{alg:mirror-prox-mcnd}, similarly to  cuPDLPx, but we adjust them to our problem. The standard relative primal residual is defined in general as:
\begin{align*}
&r_{\mathrm{primal}} = \frac{\big\|\,[\,v(z)\,]_+\,\big\|_2}{1+\|RHS\|_2},  \ \ \text{where}\\
    &[v_e]_+ = \max\left\{0,\sum_{p \ni e} o_kx_p - c_e y_e\right\}.
\end{align*}
In our case, the right-hand side (RHS) of the capacity constraint is zero; and to address this, we use a more appropriate normalization based on the edge capacities. We compute the relative primal residual as: 
\[
r_{\mathrm{primal}} = \frac{\sqrt{\sum_e [\max\{0,\ \sum_{p \ni e} o_kx_p - c_e y_e\}]^2}}{1+\sqrt{\sum_e c_e^2}}.
\]
The relative duality gap, on the other hand, is:
\[
r_{\mathrm{gap}} = \frac{f(x,y)-q(\lambda)}{1+|f(x,y)|+|q(\lambda)|}.
\]
Where, for linear function we get:
\[
\begin{aligned}
q(\lambda^t) &= \min_{x\in \c X,y\in\c Y} \mathcal{L}(x,y,\lambda^t) = \sum_{k \in \c K} \min_{p \in \c P_k} o_k \bigg(a_p + \sum_{e \in p}\lambda^t_e \bigg) \\
&\quad + \sum_{e\in \c E} \min\{0, b_e-c_e\lambda^t_e\},
\end{aligned}
\]
with $a_p = \sum_{e \in p} a_e$,
and for quadratic objective $q(\lambda^t) = \min_{x,y} \mathcal{L}(x,y,\lambda^t) =$
\[
\begin{aligned}
 \min_{x \in \mathcal{X}} \sum_{e \in \c E} (a_e\mu_e^2+ \lambda^t_e \mu_e) + \sum_{e \in \c E} \min\{0, b_e-c_e\lambda^t_e\}.
\end{aligned}
\]

\begin{algorithm}
{\small
\begin{algorithmic}[1]
\State {\bfseries Input:} $A$, check $T_c$, tol. $\epsilon_p,\epsilon_g$, $T_{\max}$, $T_{\mathrm{step}},T_{\mathrm{adapt}},T_{\mathrm{restart}}$, warmup $T_{\mathrm{warm}}$, restart decay $\beta_{\mathrm{rs}}$
\State {\bfseries Shared state} (updated in place by subroutines): $S,W$; checkpoint $\hat z$; step floor $\eta_{\mathrm{floor}}$; counters $n_{\mathrm{stable}},\mathrm{frozen}$; $\epsilon_{\mathrm{ref}},t_{\mathrm{seg}}$
\State {\bfseries Initialize:} $\mathrm{stop}, \mathrm{frozen}\!\gets\!\mathrm{false}$, $t, t_{\mathrm{seg}},S, W\!\gets\!0$; $\{z_1,(R_e)_e,q^\star,\eta_x,\eta_y,\eta_\lambda,\eta\}\!\gets\!\Call{InitWarm}{f,\text{instance}}$;
       $\eta_{\mathrm{floor}}\!\gets\!\eta$;  $\hat z\!\gets\! z_1$;
       $n_{\mathrm{stable}}\!\gets\!0$, $\epsilon_{\mathrm{ref}}\!\gets\!\rho(z_1)$
\Repeat
  \State $t\gets t+1$;\quad $t_{\mathrm{seg}}\gets t_{\mathrm{seg}}+1$
  \State $A_t\gets A(z_t)$ \hfill\emph{(operator evaluation)}
  \State $z_{t'}\gets\operatorname{Prox}_{z_t}(\eta A_t)$ \hfill\emph{(predictor step)}
  \State $A_{t'}\gets A(z_{t'})$ \hfill\emph{(predictor evaluation)}
  \State $z_{t+1}\gets\operatorname{Prox}_{z_t}(\eta A_{t'})$ \hfill\emph{(corrector step)}
  \State $S\gets S+\eta\,z_{t'}$;\quad $W\gets W+\eta$ \hfill\emph{(ergodic accumulation)}
  \If{$t\bmod T_{\mathrm{step}}=0$} \hfill\emph{(enlarge/shrink step)}
     \State $\eta,z_{t+1}\gets\Call{AdaptStep}{\eta,z_t,z_{t'},z_{t+1},A_t,A_{t'}}$
  \EndIf
  \If{$t\bmod T_c=0$}
     \State $\bar z_t\gets S/W$; \,  $q^\star\!\gets\!\max\{q^\star,q(\lambda_{\bar z_t}),q(\lambda_{z_{t+1}})\}$ %
     \State $\mathrm{stop} \gets \Call{ConvergenceCheck}{\bar z_t,\,z_{t+1},\,q^\star,\,\epsilon_p,\,\epsilon_g}$ \hfill\emph{(compute $\rho_{\bar z},\rho_z$ Eq.\ref{eq:rho-kkt} inside)}
     \State \textbf{If} $\mathrm{stop}$ \textbf{then break}
     \State $z_{t+1}\gets\Call{RestartCheck}{\bar z_t,z_{t+1},\rho_{\bar z},\rho_z,\beta_{\mathrm{rs}}}$
  \EndIf
  \If{$\neg\mathrm{frozen}\ \wedge\ t>T_{\mathrm{warm}}\ \wedge\ t\bmod T_{\mathrm{adapt}}=0$}
     \State $(R_e)_e,\eta_i,\eta\gets\Call{AdaptDualBox}{f,\text{ins.},(R_e)_e,z_{t+1}}$
  \EndIf
\Until{$\mathrm{stop}\ \vee\ t\ge T_{\max}$} %
\State $\bar z\gets S/W$ \hfill\emph{(refresh average)}
\State \Return $\Call{SelectBest}{\bar z,z_{t+1};\epsilon_p}$
\end{algorithmic}
}
\caption{GPU-MP-Full}
\label{alg:mirror-prox-mcnd-full}
\end{algorithm}

\begin{algorithm}[t]
{\small
\begin{algorithmic}[1]
\Function{AdaptStep}{$\eta,z_t,z_{t'},z_{t+1},A_t,A_{t'}$}
  \If{$\eta\,\|A_{t'}-A_t\|_\ast\le\|z_{t'}-z_t\|$} %
     \State $\eta\gets\max\!\Big(\min\big(M_{\mathrm{grow}}\eta,\ M_{\mathrm{safe}}\tfrac{\|z_{t'}-z_t\|}{\|A_{t'}-A_t\|_\ast}\big),\ \eta_{\mathrm{floor}}\Big)$
     \State $\hat z\gets z_{t+1}, \, S_\mathrm{chk} \gets S, W_\mathrm{chk} \gets W$ \hfill\emph{(new checkpoint)}
  \Else 
     \State $\eta\gets\max(M_{\mathrm{shrink}}\eta,\ \eta_{\mathrm{floor}})$
     \State $z_{t+1}\gets\hat z$ \hfill \emph{(restore checkpoint)}
     \State $S \gets S_\mathrm{chk}, \, W \gets W_\mathrm{chk}$ \hfill \emph{(restore $S,\, W$ at the checkpoint)}
  \EndIf
  \State \Return $\eta,\ z_{t+1}$
\EndFunction
\State
\Function{AdaptDualBox}{$f,\text{ins.},(R_e)_e,z_{t+1}$}
  \State $v_e\gets\sum_{p\ni e}o_{k(p)}x^{t+1}_p-c_e y^{t+1}_e,\ \forall e$ %
  \State $(R^{+}_e)_e\gets\text{Eq.}~\ref{eq:update-dual-box}$ \hfill \emph{(candidate box uses $v_e,\lambda^{t+1}_e$)}
  \State $(R_e)_e\gets(R^{+}_e)_e$;\quad $\lambda^{t+1}_e\gets\Pi_{[0,R_e]}(\lambda^{t+1}_e)\ \forall e$
     \State %
     $\eta_i,\eta\gets\Call{ComputeMixedSetup}{f,\text{ins.},(R_e)_e}$
     \State $\eta_{\mathrm{floor}}\gets\eta$, $t_{\mathrm{seg}}\gets0$
     \State $S\gets0$;\ \ $W\gets0$;\ \ $\hat z\gets z_{t+1}$ %
  \If{$\varepsilon^t\ge\tau_{\mathrm{geom}}$} %
     \State $n_{\mathrm{stable}}\gets0$
  \Else
     \State $n_{\mathrm{stable}}\gets n_{\mathrm{stable}}+1$
     \If{$n_{\mathrm{stable}}\ge S_{\mathrm{freeze}}$} $\mathrm{frozen}\gets\mathrm{true}$ \EndIf
  \EndIf
  \State \Return $(R_e)_e,\ \eta_x,\eta_y,\eta_\lambda,\eta$
\EndFunction
\State
\Function{RestartCheck}{$\bar z_t,z_{t+1},\rho_{\bar z},\rho_z,\beta_{\mathrm{rs}}$}
  \If{$t_{\mathrm{seg}}\ge T_{\mathrm{restart}}$ \textbf{and} $\min(\rho_{\bar z},\rho_z)\le\beta_{\mathrm{rs}}\,\epsilon_{\mathrm{ref}}$}
     \State $z^{+}\gets\arg\min_{z\in\{\bar z_t,z_{t+1}\}}\rho(z)$
     \State $S\gets0$;\ \ $W\gets0$;\ \ $\hat z\gets z^{+}$ \hfill \emph{(checkpoints)}
     \State $\epsilon_{\mathrm{ref}}\gets\rho(z^{+})$;\quad $t_{\mathrm{seg}}\gets0$;\quad $\eta\gets1.5\,\eta$ %
     \State \Return $z^{+}$
  \EndIf
  \State \Return $z_{t+1}$
\EndFunction
\end{algorithmic}
}
\caption{Subroutines for the enhancements. %
}
\label{alg:enh-subroutines}
\end{algorithm}

The problem $\min_{x \in \c X} \sum_{e} (a_e\mu_e^2+ \lambda_e \mu_e)$ can be solved by using the accelerated mirror descent algorithm for the quadratic problem, which is mentioned in Appendix~\ref{appendix:additional-subroutines}. However, it is expensive to call this algorithm periodically just for the convergence check. Moreover, if we terminate the solver before it converges to the optimal solution, we obtain an upper bound instead of a valid lower bound for $q(\lambda^t)$.

We note the following function is convex:
\[
h(x) \doteq \sum_{e \in \c E} (a_e\mu_e^2+ \lambda^t_e \mu_e).\]
Hence, \(h(u) \geq h(\bar{x})+ \langle \nabla h(\bar{x}),u-\bar{x}\rangle, \, \forall u\) and we utilize this property to find a valid lower bound for $q(\lambda^t)$:
\[
\begin{aligned}
\min_{u \in \mathcal{X}} h(u) &\geq \min_{u \in \mathcal{X}} \left[ h(\bar{x})+ \langle \nabla h(\bar{x}),u-\bar{x} \rangle \right] \\
&= h(\bar{x}) - \langle \nabla h(\bar{x}),\bar{x} \rangle + \min_{u \in \mathcal{X}} \langle \nabla h(\bar{x}),u \rangle
\end{aligned}
\]
The term $h(\bar{x}) - \langle \nabla h(\bar{x}),\bar{x} \rangle$ is a constant while the other term can be computed as follows:
\[
\min_{u \in \c X} \langle \nabla h(\bar{x}),u \rangle = \sum_k \min_{p \in \c P_k} [\nabla h(\bar{x})]_p
\]
This way, we obtain a valid bound for the convergence check. 
We also can apply this approach to calculate $q(0)$ in Algorithm~\ref{alg:init} for the problem with quadratic cost function.

Finally, in pseudo-codes, we denote $q^\star$ as the largest valid dual lower bound found so far.

We note that besides these two KKT residuals, cuPDLPx also monitors the relative dual residual. However, in our method, this quantity is always zero by construction, thus we do not monitor it.

\textbf{Convergence check.} Periodically, \textsc{ConvergenceCheck} in Alg.~\ref{alg:kkt} evaluates the ergodic average $\bar z_t$ and the last iterate $z_{t+1}$. For each of them, \textsc{ComputeKKT} returns the relative primal residual and the relative duality gap (defined above). The gap is measured against the running lower bound $q^\star$, which is the maximum of $q(\lambda)$ over all dual iterates inspected so far (Alg.~\ref{alg:mirror-prox-mcnd}, line~12). \textsc{SatisfiesCertificate} marks a candidate is convergent only when it is primal-feasible $r_p \leq \epsilon_p$ and its gap is valid and small $0 \leq r_g \leq \epsilon_g$. 
We stop as soon as either candidate passes, or when the budget of maximum iterations $T_{\max}$ is reached. The check runs once every $T_c$ iterations so that the loop stays reduction-free (Appendix~\ref{appendix:implementation-details}).

\textbf{Solution selection.} When GPU-MP terminates, \textsc{SelectBest} evaluates the two candidates so that a feasible iterate $r_p \!\leq\! \epsilon_p$ is never discarded in favor of a less feasible one, so as to select the better objective $f$ among feasible iterates. The respective pseudocode is summarized in Alg. \ref{alg:select}.

\subsection{The full algorithm with practical enhancements}

\begin{figure*}[t]
\centering
\begin{forest}
for tree={
    font=\scriptsize,
    align=center,
    inner xsep=2pt,
    inner ysep=2pt,
    edge={->},
    l sep=2mm,
    s sep=1.5mm
}
[\textsc{GPU-MP-Full}
    [\textsc{InitWarm}
        [\textsc{FindSlaterPoint}
            [\textsc{AccelExpWeights}]
        ]
        [\textsc{ComputeMixedSetup}]
    ]
    [\textsc{AdaptStep}\\{\scriptsize every $T_{\mathrm{step}}$}]
    [\textsc{ConvergenceCheck}\\{\scriptsize every $T_c$}
        [\textsc{ComputeKKT}]
        [\textsc{SatisfiesCertificate}]
    ]
    [\textsc{RestartCheck}\\{\scriptsize every $T_c$, reuses $\rho$}]
    [\textsc{AdaptDualBox}\\{\scriptsize every $T_{\mathrm{adapt}}$; reuses $v_e$}
        [\textsc{ComputeMixedSetup}]
    ]
    [\textsc{SelectBest}  \\{\scriptsize reuses KKT residuals}  ]
]
\end{forest}
\caption{Nested function calls for GPU-MP-Full.}
\label{fig:gpu_mp_full_tree}
\end{figure*}
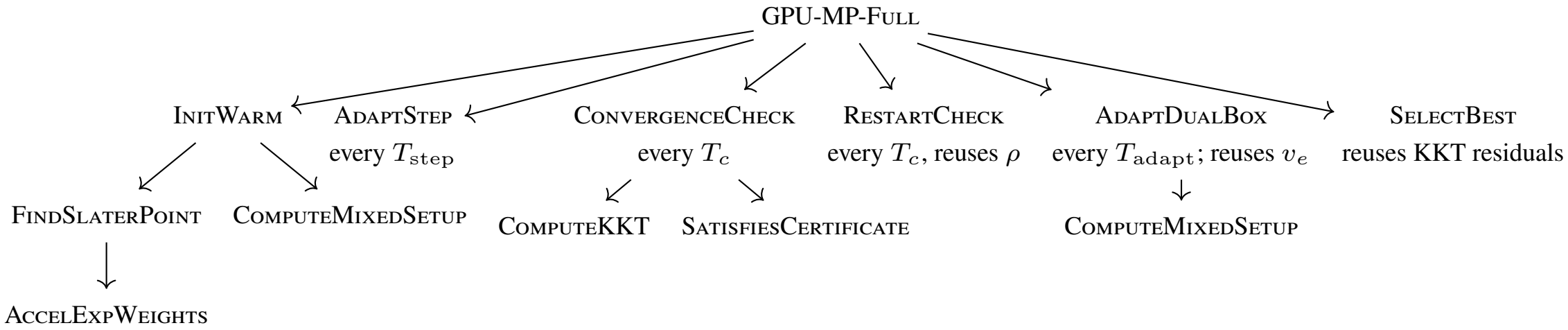

We conclude this subsection by summarizing the pseudocode of GPU-MP that includes the proposed practical enhancements. This is Algorithm \ref{alg:mirror-prox-mcnd-full}, which is the version we have implemented in the evaluation section of the main paper. 

Finally, in order to shed light on the end-to-end algorithm execution, we clarify below the nested \emph{function calls} in Figure~\ref{fig:gpu_mp_full_tree}:

\vspace{5mm}
\section{Theoretical Proofs and Analysis} \label{appendix:proofs}

\subsection{B1: Proof of Lemma \ref{lem:closed-form-mirror-prox-updates}}

The main iteration of the algorithm is the step:
\begin{align}
	\text{Prox}_{z^\prime}(\eta A) = \argmin_{z \in \c Z}\bigg\{ \langle \eta A,z\rangle + D_\omega(z,z^\prime)\bigg\} \label{eq:proximal-operator}
\end{align}
with center $z'=(x',y',\lambda')$, $A\!=\!(\nabla_x \mathcal{L},\nabla_y \mathcal{L},-\nabla_\lambda \mathcal{L})$ and
\[
D_{\omega}({z}, {z}') = \omega({z}) - \omega({z}') - \langle \nabla \omega({z}'), {z} - {z}' \rangle
\]  
where we used:
\begin{align}
&\omega(z)=\gamma_x\sum_{k\in\mathcal K}\!\sum_{p\in\mathcal P_k}\!\! x_p \log x_p+\gamma_y\frac{\|y\|_2^2}{2}+\gamma_\lambda\frac{\|\lambda\|_2^2}{2}. \notag
\end{align}
Under the proposed decomposition, this operation is splittable per block of variables. For the routing variables it is:
\begin{align*}
\tilde x &=\arg\min_{x\in \c X} \Big\{ \eta\langle \nabla_x \mathcal{L}, x  \rangle +\gamma_x D_{\omega_x}({x}, {x}')\Big\}, \\
&=\arg\min_{x\in \c X}  \Big\{ \langle \nabla_x \mathcal{L}, x  \rangle + \frac{\gamma_x}{\eta} D_{\omega_x}({x}, {x}')\Big\}, \\
&=\arg\min_{x\in \c X} \Big\{ \langle \nabla_x \mathcal{L}, x  \rangle + \frac{1}{\eta_x} D_{\omega_x}({x}, {x}')\Big\},
\end{align*}

which is known to have a convenient closed-form update -- e.g., see \cite{beck-md} -- as follows:
\begin{equation}
\ \tilde x_p\!=\!\frac{x'_p\exp(\!-\!\eta_x (\nabla_x \mathcal{L})_p)}
{\sum_{q\in\mathcal P_k}x'_q\exp(\!-\!\eta_x (\nabla_x \mathcal{L})_q)},\ \ k\!\in\!\mathcal K, p\!\in\!\mathcal P_k.\
\label{eq:xupdate}
\end{equation}

Regarding the $y$-variable, recall that its update is:
\begin{align}
\tilde y=\arg\min_{y\in \c Y}
\Big\{\eta\langle \nabla_y \mathcal{L},y\rangle+\frac{\gamma_y}{2}\|y-y'\|_2^2\Big\}.
\label{eq:ysub}
\end{align}
Problem \eqref{eq:ysub} is separable per edge since we have relaxed the capacity constraints. The unconstrained minimizer of each component, $\eta (\nabla_y \mathcal{L})_ey_e + \frac{\gamma_y}{2} (y_e-y^\prime_e)^2$, is $y^\prime_e-\eta_y (\nabla_y \mathcal{L})_e$, and projecting onto $[0,1]$ gives for each $e\in\c E$:
\begin{align}
\ \tilde y_e&=\Pi_{[0,1]}\!\Big(y'_e\!-\!\eta_y g_{y,e}\Big)
\!=\!\max\Big\{0,\min\big\{1, y'_e\!-\!\eta_y g_{y,e}\big\}\!\Big\}.
\notag %
\end{align}
where we denoted $g_{y,e}=(\nabla_y \mathcal{L})_e$.
Similarly, the update of $\lambda$ is separable per edge:
\begin{equation}
\tilde\lambda_e=\Pi_{[0,R_e]}\!\big(\lambda'_e-\eta_\lambda g_{\lambda,e}\big),\quad e\in\mathcal E.\ 
\label{eq:lupdate}
\end{equation}
and using the KKT conditions we get:
\[
\tilde\lambda_e= \max\Big\{0,\min \big\{ R_e,\lambda_e - \eta_\lambda g_{\lambda,e}\big\} \Big\}, \quad \forall e\in\c E \qed
\]

We note that the above derivation holds independently of whether the constraint function is linear (on $x$ or $y$) or not. Changing the gradient of the constraint function and assuming it satisfies (similarly to the cost functions) the conditions in Assumption \ref{ass:strict-feasibility}, one can readily repeat the proof as the update rules remain the same.

\subsection{B2: Dual Domain Restriction}
\label{appendix:bounded-dual-domain}

The natural Lagrange-multiplier domain is the unbounded cone
$\mathbb{R}_+^E$. Under Slater's condition, however, the set of
optimal multipliers is nonempty and bounded, a fact used as early
as \cite{Uzawa1958IterativeMethods} and later quantified through
bounds on dual superlevel sets\footnote{See A. Nedic and A. Ozdaglar, Approximate Primal Solutions and Rate Analysis for Dual Subgradient Methods, \emph{SIAM Journal on Optimization}, 19(4), 2009.}
We stress that accordingly and, throughout the main paper, the term \emph{bounded dual domain} refers to a compact, lossless restriction containing the optimal multipliers, rather than to the natural domain
$\mathbb{R}_+^E$ itself.

For the Slater point $(\bar x,\bar y)$ of
Assumption~\ref{ass:strict-feasibility}, define the per-edge margin\footnote{For non-linear constraints, we need to redefine the Slater margin and the radius components accordingly and per constraint.}
\[
s_e
\doteq
c_e\bar y_e
-
\sum_{k\in\mathcal K}
\sum_{\substack{p\in\mathcal P_k\\ e\in p}}
o_k\bar x_p
>0,
\quad e\in\c E,
\]
and the capacity residual
\[
g_e(x,y)
\doteq
\sum_{k\in\mathcal K}
\sum_{\substack{p\in\mathcal P_k\\ e\in p}}
o_kx_p-c_ey_e,
\quad e\in\c E.
\]
Thus, $g_e(\bar x,\bar y)=-s_e$. The dual function is
\[
q(\lambda)
\doteq
\min_{x\in\c X,\,y\in\c Y}\c L(x,y,\lambda).
\]

\begin{lemma}[Bounded dual domain]
\label{lem:bounded-dual-domain}
Suppose Assumption~\ref{ass:strict-feasibility} holds, and let
\[
\Lambda^\star
\doteq
\arg\max_{\lambda\in\mathbb R_+^E}q(\lambda).
\]
For any $\tilde\lambda\in\mathbb R_+^E$ and any lower
bound \(\underline q(\tilde\lambda)\le q(\tilde\lambda)\),
define
\[
R_e(\tilde\lambda)
\doteq
\frac{f(\bar x,\bar y)-\underline q(\tilde\lambda)}{s_e},
\qquad e\in\c E.
\]
Then $\Lambda^\star$ is nonempty and
\[
\Lambda^\star
\subseteq
\Lambda_R
\doteq
\prod_{e\in\c E}[0,R_e(\tilde\lambda)].
\]
Restricting the dual domain to $\Lambda_R$ preserves the
optimal saddle value of $\mathbb P_1$.
\end{lemma}

\begin{proof}
Compactness of $\c X\times\c Y$, continuity and convexity of $f$,
and Slater's condition imply strong duality and dual attainment;
hence, $\Lambda^\star\neq\varnothing$. Let us fix $\lambda^\star\in\Lambda^\star$. By dual optimality and
evaluation of the dual function at the Slater point, we can write:
\begin{align*}
\underline q(\tilde\lambda)
&\le q(\tilde\lambda)
\le q(\lambda^\star) \le
\c L(\bar x,\bar y,\lambda^\star)
=
f(\bar x,\bar y)
-
\sum_{e\in\c E}\lambda^\star_es_e.
\end{align*}
And therefore it is:
\[
\sum_{e\in\c E}\lambda^\star_es_e
\le
f(\bar x,\bar y)-\underline q(\tilde\lambda).
\]
Since every term on the LHS is non-negative,
\[
0\le\lambda^\star_e
\le
\frac{f(\bar x,\bar y)-\underline q(\tilde\lambda)}{s_e}
=
R_e(\tilde\lambda),
\qquad e\in\c E.
\]
Thus, we verify that $\Lambda^\star\subseteq\Lambda_R$.

Now, as $\Lambda_R$ contains an optimal multiplier, it is:
\[
\max_{\lambda\in\Lambda_R}q(\lambda)=f^\star.
\]
For any primal optimum $(x^\star,y^\star)$, feasibility gives
$g(x^\star,y^\star)\le0$; since $0\in\Lambda_R$,
\[
\max_{\lambda\in\Lambda_R}
\c L(x^\star,y^\star,\lambda)
=
f(x^\star,y^\star)
=
f^\star.
\]
Together with the minimax inequality, this yields
\[
\min_{x\in\c X,\,y\in\c Y}
\max_{\lambda\in\Lambda_R}\c L(x,y,\lambda)
=
\max_{\lambda\in\Lambda_R}
\min_{x\in\c X,\,y\in\c Y}\c L(x,y,\lambda)
=
f^\star.
\]
\end{proof}

\begin{remark}[Computable radius]
\label{rem:computable-dual-radius}
Taking $\tilde\lambda=0$, any lower bound
$\underline q_0\le q(0)\doteq 
\min_{x\in\c X,\,y\in\c Y}f(x,y)$ gives:
\[
R_{0,e}
\doteq
\frac{f(\bar x,\bar y)-\underline q_0}{s_e},
\qquad
\Lambda_R
=
\prod_{e\in\c E}[0,R_{0,e}].
\]
If $q(0)$ is computed exactly we can set
$\underline q_0\!=\!q(0)$. For an approximate primal solution, its
value is generally an upper bound on $q(0)$ and cannot
be used directly; a certified lower bound is needed. A larger
lower bound yields a smaller box.
\end{remark}

\begin{remark}[Certified and adaptive boxes]
\label{rem:certified-adaptive-box}
Lemma~\ref{lem:bounded-dual-domain} and the 
theoretical guarantees concern the fixed certified box
$\Lambda_R$. The adaptive box of
Appendix~\ref{appendix:implementation-details} is a practical 
restriction that may be initially smaller. It is lossless whenever
it contains an optimal multiplier; otherwise, the
saturation-and-violation rule is used to expand the
coordinates.
\end{remark}

The Slater point and the auxiliary quantities used to initialize
the dual bound are computed with Alg.~\ref{alg:amd}; see
Appendix~\ref{appendix:additional-subroutines}.

\subsection{B3: Proof of Theorem \ref{thm:convergence-cont-mirror-prox}} 

The outline of the proof is as follows:
\begin{enumerate}
    \item We prove that $\mathbb P_1$ satisfies the conditions of Mirror-Prox.
    \item We describe the geometry of the distance function, filling essentially the details that were omitted in Sec. \ref{sec:continuous}.
    \item We calculate the various Lipschitz constants, both for the linear objective and the quadratic objective function.
    \item We calculate the step sizes (per block of variables) and other constants, and prove the convergence rates.
\end{enumerate}

{We note that the analysis below is derived for $\mathbb P_1$ that has linear constraints; yet, it can be readily extended to non-linear convex constraints as long as they satisfy the conditions of the Mirror-Prox framework.}

\subsubsection{1. Satisfying Assumptions of Mirror-Prox}
The requirements of the MP framework are described in \citep{mirror-prox-nemirovski-2004}. MP is applied to the variational inequality associated with a set $\c Z\subset E$ (with $E$ denoting here the Euclidean space) and an operator $A:\c Z\to E$. This is the problem that finds $z^\star\in\c Z$ such that $\langle A(z),z^\star-z\rangle\le 0$ for all $z\in\c Z$.
The efficiency estimate of \citep[Theorem~3.2]{mirror-prox-nemirovski-2004}, combined with the mixed-setup in \citep[\S5]{mirror-prox-nemirovski-2004}, is valid under the next conditions:
\begin{description}
    \item[(C1) \textnormal{Domain:}] $\c Z$ is a convex \emph{compact} subset of $E$.
    \item[(C2) \textnormal{Monotonicity:}] $\langle A(z)-A(z'),z-z'\rangle\ge 0$, $\forall z,z'\in\c Z$.
    \item[(C3) \textnormal{Smoothness:}] $\|A(z)\!-\!A(z')\|_*\!\le \! L\,\|z\!-z'\|$, $\forall z,z'\in\c Z$.
    \item [(C4) \textnormal{Prox-setup:}] $\omega$ is differentiable and $\tilde\alpha$-strongly convex on $\c Z$, map $\operatorname{Prox}_z(\xi)\!=\!\arg\min_{w\in\c Z}\{\omega(w)\!+\!\langle\xi\!-\!\omega'(z),w\rangle\}$ is cheaply computable, and the method is started at the $\omega$-center so that $\Theta(z_1)\doteq\max_{z\in\c Z}D_\omega(z,z_1)$ is finite and bounded \citep[Remark~2.3]{mirror-prox-nemirovski-2004}.
    \item[(C5) \textnormal{Saddle structure:}] $\c Z\!=\!\c Z_{p}\!\times\!\c Z_{d}$, the function $\c L$ is $C^{1,1}$, convex in $z_p$, concave in $z_d$, and $A=(\nabla_{z_p}\c L,-\nabla_{z_d}\c L)$. Only under (C5), the variational inequality residual in Theorem~3.2 can be replaced by the saddle point gap: 
    \[
     \varepsilon_{\mathrm{sad}}(\bar z)=\max_{z_d\in\c Z_{d}}\c L(\bar z_p,z_d) -\min_{z_p\in\c Z_{p}}\c L(z_p,\bar z_d).
     \]
    \item[(C6) \textnormal{Mixed setup:}] $\c Z\!=\!\prod_i\c Z_i$, each component has its own setup $(\|\cdot\|_i,\omega_i,\alpha_i,\Theta_i)$, and $[L_{ij}]$ is a symmetric matrix containing the partial Lipschitz constants of $A$.
\end{description}
We explain next how $\mathbb P_1$ satisfies these conditions.

\underline{(C1) Primal--dual domain of $\mathbb P_1$ is convex and compact.}
$\c X$ is a product of unit-simplices and $\c Y=[0,1]^{E}$ is a box; both are convex and compact.  The multiplier set is not compact if we left it as $\mathbb R_+^{E}$. However, by Lemma~\ref{lem:bounded-dual-domain} the optimal dual set satisfies $\Lambda^\star\subseteq\Lambda=\prod_{e\in\c E}[0,R_e]$, which is convex and compact, so restricting the multipliers to $\Lambda$ is lossless. Hence, $\c Z$ is convex compact and $\c L$ is convex--concave and continuous (see below), so a saddle point of $\c L$ on $\c Z=\c X\times\c Y\times\Lambda$ exists.

\underline{(C2), (C5) Convex--concave structure and monotonicity.}
We have $\c L(x,y,\lambda)\!=\!f(x,y)\!+\langle\lambda,g(x,y)\rangle$ with the capacity residual having the form $g(x,y)\!=\!Bx\!-\!Cy$. The map $g$ is affine, hence $\c L$ is convex in $(x,y)$ for every $\lambda$, and affine (so, concave) in $\lambda$. Also, $f$ is affine in the linear cost case and a convex quadratic in the quadratic case, so $\c L$ is $C^{1,1}$ on $\c Z$ and (C5) holds with $z_p=(x, y)$, $z_d\!=\!\lambda$ and $A\!=\!(\nabla_x\c L,\nabla_y\c L,\!-\!\nabla_\lambda\c L)$. The operator of a convex--concave $C^{1,1}$ function is monotone. Thus, (C2) holds.

\underline{(C3) Lipschitz continuity of operator.}
$A$ is affine, hence globally Lipschitz on $\c Z$ w.r.t. any pair of norms. The relevant constant is the operator norm of the Jacobian matrix $J$ induced by the mixed setup norm. Its exact value is obtained block-wise in the next sections and is $ L=\sum_{i,j}M_{ij}$.

\underline{(C4) Prox-setup on each block.} 
Each block of variables is equipped with the setup listed below, namely the product of simplices for $x$ and the Euclidean boxes for $y$ and $\lambda$. All these Bregman functions are strongly convex with $\alpha_x=\alpha_y=\alpha_\lambda=1$, and continuously differentiable. As it is known, the entropy is continuously differentiable only on the relative interior of $\c X$, but this does not raise technical issues here. The method is initialized at an interior point and, by Lemma~\ref{lem:closed-form-mirror-prox-updates}, the $x$-update is a commodity-wise softmax, which is strictly positive whenever its prox-center is. Hence, all iterates remain in $\mathrm{ri}(\c X)$, $\omega'$ is well-defined along the iterations, and the arguments of \citep[Lemma~2.1, Lemma~3.1, Theorem~3.2]{mirror-prox-nemirovski-2004} apply verbatim. In addition, the prox-mapping has a variable-separable closed-form (Lemma~\ref{lem:closed-form-mirror-prox-updates}): %
Finally, we set $z_1=(x_1,y_1,\lambda_1)$ so that $x_1$ is the $\omega$-center of the product of simplices, $x_1\!=\!\big(\tfrac{1}{P_k}\mathbf 1_{P_k}, k\in\c K\big)$, $y_1\!=\!0$, $\lambda_1\!=\!0$. Then:
\begin{align*}
    \Theta(z_1)\!=\!\max_{z\in\c Z}D_\omega(z,z_1)
    &\le\gamma_x\!\sum_{k\in\c K}\log P_k\!+\!\gamma_y\tfrac{E}{2}\!+\!\gamma_\lambda\tfrac12\|R\|_2^2 \\
&=\gamma_x\Theta_x+\gamma_y\Theta_y+\gamma_\lambda\Theta_\lambda,
\end{align*}
which aligns with \citep[Rem~2.3, Eq.~(5.10)]{mirror-prox-nemirovski-2004}. 

\underline{(C6) Symmetry of matrix of partial Lipschitz constants.} This follows directly in the saddle point case \citep[footnote~4]{mirror-prox-nemirovski-2004}, and thus we compute only $L_{x\lambda}$, $L_{y\lambda}$, $L_{xy}$, $L_{xx}$, $L_{yy}$, $L_{\lambda\lambda}$.

\emph{Concluding}, (C1)-(C6) hold for $\mathbb P_1$, thus \citep[Th.~3.2]{mirror-prox-nemirovski-2004} applies with $\tilde\alpha\!=\!\tilde\Theta\!=\!1$ and $ L\!=\!\sum_{i,j}M_{ij}$, and yields $\varepsilon_{\mathrm{sad}}(\bar z_T)\le\sqrt2\, L/T$ for the step size $\eta=1/(\sqrt2 L)$. The remainder of the proof computes the problem-specific quantities $\alpha_i,\Theta_i$ and $L_{ij}$, $i,j \in \{x,y,\lambda\}$.

\subsubsection{2. Geometry of Distance Functions \& Prox-setups} 
To apply the MP algorithm efficiently, we choose the entropic map for the routing simplices and the Euclidean map for the capacity and dual boxes. For each block of variables $i \in \{x,y,\lambda\}$, we have: a distance-generating function $\omega_i(\cdot)$; a norm $\Vert \cdot \Vert_i$; a dual norm $\Vert \cdot \Vert_{i,*}$; a strong-convexity modulus $\alpha_i$ of $\omega_i$ w.r.t. $\|\cdot\|_i$; and the quantity $\Theta_i\!=\! \max_{z_i \in \c Z_i}\omega_i(z_i)\! - \!\min_{z_i \in \c Z_i}\omega_i(z_i)$. In detail: 
\begin{itemize}
    \item Block $x$ (entropy, product of simplices $\mathcal{X}$): 
    \[
    \begin{aligned}
    \omega_x(x) &=\! \sum_{k}\sum_{p\in \c P_k} x_p\log x_p, \ \ 
    \|x\|_x \!=\! \sqrt{\sum_{k\in\c K} \|x_k\|_1^2}, \\
    \|\xi\|_{x,*} &=\! \sqrt{\sum_{k\in\c K} \|\xi_k\|_\infty^2}, \ \
    \alpha_x \!=\! 1, \  \Theta_x \!=\! \sum_{k\in\c K} \log P_k
    \end{aligned}
    \]

    \item Block $y$ (Euclidean box $y\in \mathcal{Y} =[0,1]^{E}$):
    \[
    \begin{aligned}
    \omega_y(y) &= \tfrac12\|y\|_2^2, \quad \|\cdot\|_y = \|\cdot\|_2, 
    \ \alpha_y = 1, \ \Theta_y = \tfrac{E}{2}
    \end{aligned}
    \]

    \item Block $\lambda$ (Euclidean box $\lambda\in\Lambda=\prod_{e}[0,R_e]$):
    \[
    \begin{aligned}
    \omega_\lambda(\lambda)& = \tfrac12\|\lambda\|_2^2, \quad \|\cdot\|_\lambda = \|\cdot\|_2, \\
    \alpha_\lambda &= 1, \quad \Theta_\lambda = \tfrac12\sum_e R_e^2 = \tfrac12\|R\|_2^2
    \end{aligned}
    \]
\end{itemize}
Given the mixed nature of the domains (simplex and Euclidean), we adopt a separable mirror map on $\mathcal{Z}=\mathcal{X}\times\mathcal{Y}\times\Lambda$.

\subsubsection{3. Partial Lipschitz Constants} 
To assemble elements in three blocks $x, y, \lambda$ in a mixed setup on domain $\c Z$, we first compute the partial Lipschitz constants from the definition:
\[
L_{ij} \!\doteq\! \sup_{\substack{z,z'\in\c Z:\ z_l=z'_l\,(l\ne j),\ z_j\ne z'_j}}
\frac{\|A_i(z)-A_i(z')\|_{*,j}}{\|z_j-z'_j\|_j}
\]
For the sequel, we define $B$ as the flow-weighted incidence matrix $B_{e,p}\!\doteq\!o_{k(p)}\,\mathbf{1}\{p\ni e\}$, so the edge load is $(B x)_e=\sum_{p\ni e} o_{k(p)} x_p$.
Let $C$ be the diagonal matrix of capacities $C\!\doteq\!\operatorname{diag}(c_e)$, $b\!\doteq\!(b_e)$, $c\!\doteq\!\max_{e \in \c E} c_e$.

\paragraph{Linear objective function.}
The Jacobian matrix $J$ is: 
\[
J =
\begin{pmatrix}
0 & 0 &  B^{\top} \\
0 & 0 & -C \\
- B & C & 0
\end{pmatrix}
\]
Throughout, let $ m_k\!\doteq\!\max_{p\in \c P_k}|p|$ denote the longest path length of commodity $k$, and let $B_k$ be the columns of $B$ corresponding to the paths of commodity $k$. Since each column $p\in \c P_k$ of $B$ has exactly $|p|$
nonzero entries, all equal to $o_k$,
\[
\begin{aligned}
\|\mathrm{col}_p\|_2 &= \sqrt{|p|\,o_k^2} = o_k\sqrt{|p|}, \\
\nu_k &\!\doteq\! \max_{p\in \c P_k}\|\mathrm{col}_p\|_2 = o_k\sqrt{ m_k}.
\end{aligned}
\]

\underline{Partial constant $L_{x\lambda}$ (map $\ell_2\to\ell_\infty$).}
Changes in only $\lambda$ gives $\Delta(\nabla_x\c L)=B^\top\Delta\lambda$, measured in the dual block norm $\|\cdot\|_{x,*}$.
Considering block by block and applying the Cauchy--Schwarz inequality we have:
\[
\begin{aligned}
\|B_k^\top\Delta\lambda\|_\infty
&= \max_{p\in \c P_k}|\langle\mathrm{col}_p,\Delta\lambda\rangle| \\
&\le \Big(\max_{p\in \c P_k}\|\mathrm{col}_p\|_2\Big)\|\Delta\lambda\|_2 
= \nu_k\,\|\Delta\lambda\|_2,
\end{aligned}
\]
\[
\begin{aligned}
\text{so that } \ \ \|B^\top\Delta\lambda\|_{x,*}^2
&= \sum_k\|B_k^\top\Delta\lambda\|_\infty^2 \\
&\le \Big(\textstyle\sum_k\nu_k^2\Big)\|\Delta\lambda\|_2^2 
= \nu_B^2\,\|\Delta\lambda\|_2^2.
\end{aligned}
\]
Therefore,
\[
\,L_{x\lambda}=L_{\lambda x}=\nu_B\!\doteq\!\Big(\textstyle\sum_{k\in\c K} o_k^2 m_k\Big)^{1/2}.
\]

\underline{Partial constants $L_{y\lambda}$ (map $\ell_2\to\ell_2$).}
Perturbing only $\lambda$ gives $\Delta(\nabla_y\c L)=-C\,\Delta\lambda$, and
\[
\|C\,\Delta\lambda\|_2^2=\sum_e c_e^2\,\Delta\lambda_e^2
\le c^2\sum_e \Delta\lambda_e^2=c^2\,\|\Delta\lambda\|_2^2
\]
Therefore, \(\,L_{y\lambda}=L_{\lambda y}=c=\max_e c_e\).

\underline{Remaining constants.}
Since $\nabla_x\c L$ depends only on $\lambda$, $\nabla_y\c L$ only on $\lambda$, and there is no self-coupling in $\lambda$, the diagonal and $x-y$ blocks of $J$ vanish:
\[
L_{xx}=L_{yy}=L_{\lambda\lambda}=L_{xy}=0.
\]

\underline{Summary.} The partial Lipschitz constants are:
\[
\begin{aligned}
\relax
[L_{ij}] &=
\begin{array}{c|ccc}
 & x & y & \lambda\\ \hline
x & 0 & 0 & \nu_B\\
y & 0 & 0 & c\\
\lambda & \nu_B & c & 0
\end{array}, \\
\text{where recall } \ \ \nu_B &= \sqrt{\sum_{k\in\c K} o_k^2\, m_k}, \quad  m_k=\max_{p\in \c P_k}|p|.
\end{aligned}
\]

\paragraph{Quadratic objective function. } 
The Jacobian is
\[
J=
\begin{pmatrix}
2B^\top W B & 0 & B^{\top}\\
0 & 0 & -C\\
-B & C & 0
\end{pmatrix},
\]
with $W \!\doteq\! \operatorname{diag}(a_e)$.
Compared to the problem with the linear objective function, the only new block is the diagonal $J_{xx}=2B^\top W B$, while the other blocks are unchanged, so
\[
\begin{aligned}
L_{x\lambda} &= L_{\lambda x} = \nu_B, \quad L_{y\lambda} = L_{\lambda y} = c, \\
L_{xy} &= L_{yy} = L_{\lambda\lambda} = 0.
\end{aligned}
\]

\underline{Partial constant $L_{xx}$ (map $\ell_1\!\to\!\ell_\infty$).}
Changes $\Delta x$ only on $x$, give $\Delta(\nabla_x\c L)=2B^\top W B\,\Delta x$. 
Let $u=B\,\Delta x$.
For a path $p\in \c P_k$, the $p$-th column of $B$ has entries $o_k$ on the $|p|$ edges of $p$ and zero elsewhere, hence
\[
\begin{aligned}
(B^\top WB\,\Delta x)_p &= \langle\mathrm{col}_p,Wu\rangle = o_k\sum_{e\in p}a_eu_e \\
&\Rightarrow \quad (2B^\top W B\,\Delta x)_p = 2o_k\sum_{e\in p}a_e u_e.
\end{aligned}
\]
By the Cauchy-Schwarz inequality over the $|p|$ edges of the path, and $|p|\le m_k$,
\[
\begin{aligned}
&\big|(2B^\top W B\,\Delta x)_p\big| 
\le 2o_k\Big(\sum_{e\in p}a_e^2\Big)^{1/2}\,\|u\|_2 \\
&\le 2o_k\Big(\max_{p'\in\c P_k}\sum_{e\in p'}a_e^2\Big)^{1/2}\,\|u\|_2 = 2\nu_k^W\,\|u\|_2 ,
\end{aligned}
\]
where we used price-weighted per-commodity constants: 
\[
\nu^W_k \!\doteq\! o_k\Big(\max_{p\in\c P_k}\sum_{e\in p}a_e^2\Big)^{1/2},
\qquad
\nu_W \!\doteq\! \Big(\textstyle\sum_{k}(\nu^W_k)^2\Big)^{1/2}.
\]

Taking the block $\ell_\infty$-norm over commodities,
\[
\begin{aligned}
\|2B^\top W B\,\Delta x\|_{x,*}^2 
&= \sum_k\big\|(2B^\top W B\,\Delta x)^{(k)}\big\|_\infty^2 \\
&\le \sum_k 4(\nu_k^W)^2\,\|u\|_2^2 = 4\nu_W^2\,\|u\|_2^2 .
\end{aligned}
\]
Besides, we have $L_{\lambda x} = \nu_B$, so $\|u\|_2=\|B\,\Delta x\|_2\le\nu_B\|\Delta x\|_x$. Therefore,
\[
\|2B^\top W B\,\Delta x\|_{x,*}\le 2\nu_W\,\|u\|_2\le 2\nu_W\nu_B\,\|\Delta x\|_x,
\]
and hence:
\[
L_{xx}=2\nu_W\nu_B, \quad \nu_W=\Big(\textstyle\sum_k o_k^2\max_{p\in\c P_k}\sum_{e\in p}a_e^2\Big)^{1/2}.
\]

\underline{Summary.} The partial Lipschitz constants of $\mathbb P_1$ are:
\[
[L_{ij}]=
\begin{array}{c|ccc}
 & x & y & \lambda\\ \hline
x & 2\nu_W\nu_B & 0 & \nu_B\\
y & 0 & 0 & c\\
\lambda & \nu_B & c & 0
\end{array},
\]
\[
\nu_B=\sqrt{\textstyle\sum_k o_k^2\, m_k},
\ \ 
\nu_W=\sqrt{\textstyle\sum_k o_k^2\max_{p\in\c P_k}\sum_{e\in p}a_e^2}.
\]

\subsubsection{4. Convergence Rates}
With weights $\gamma_i>0,\ \mu_i>0,\ i \in \{x,y,\lambda \}$ (see below), we construct the mixed Bregman:
\[
\omega(z)=\gamma_x\,\omega_x(x)+\gamma_y\,\omega_y(y)+\gamma_\lambda\,\omega_\lambda(\lambda),
\]
and the primal and dual mixed norms:
\[
\begin{aligned}
\|z\|^2 &= \mu_x^2\|x\|_x^2+\mu_y^2\|y\|_2^2+\mu_\lambda^2\|\lambda\|_2^2, \\
\|\xi\|_*^2 &= \mu_x^{-2}\|\xi_x\|_{x,*}^2+\mu_y^{-2}\|\xi_y\|_2^2+\mu_\lambda^{-2}\|\xi_\lambda\|_2^2.
\end{aligned}
\]

By Nemirovski's assembling \citep{mirror-prox-nemirovski-2004}, $\mu_i=\sqrt{\gamma_i\alpha_i}=\sqrt{\gamma_i}$ in our case, and
\[
\begin{aligned}
M_{ij} &= L_{ij}\sqrt{\tfrac{\Theta_i\Theta_j}{\alpha_i\alpha_j}} = L_{ij}\sqrt{\Theta_i\Theta_j}, \\
\sigma_i &= \frac{\sum_j M_{ij}}{M_{tot}}, \quad \gamma_i = \frac{\sigma_i}{\Theta_i}, \quad \text{with } M_{tot} \doteq \sum_{i,j}M_{ij}
\end{aligned}
\]
the global Lipschitz constant being $ L=\sum_{i,j}M_{ij}$, with $\tilde\alpha=\tilde\Theta=1$.
In the following parts, we calculate the parameters of the construction $\gamma_i,\ \mu_i,\ i \in \{x,y,\lambda \}$ and related quantities.

\paragraph{Linear objective function.} 

For this case, we have:
\[
\begin{aligned}
M_{\lambda x} &= M_{x\lambda} = \Big(\textstyle\sum_k o_k^2\, m_k\Big)^{1/2}\sqrt{\Theta_x\Theta_\lambda}, \\
M_{\lambda y} &= M_{y\lambda} = c\sqrt{\Theta_y\Theta_\lambda}.
\end{aligned}
\]
Further, we denote:
\[
H_\mathrm{lin} \!\doteq\! \sqrt{\Theta_\lambda}\Big(\Big(\textstyle\sum_k o_k^2\, m_k\Big)^{1/2}\sqrt{\Theta_x}+c\sqrt{\Theta_y}\Big),
\]
so we have the global Lipschitz constant $ L=2H_\mathrm{lin}$.

To compute the $\sigma_i$, we first compute the numerators: 
\[
\begin{aligned}
n_x &= \Big(\textstyle\sum_k o_k^2\, m_k\Big)^{1/2}\sqrt{\Theta_x\Theta_\lambda}, \\
n_y &= c\sqrt{\Theta_y\Theta_\lambda}, \quad n_\lambda = H_\mathrm{lin}.
\end{aligned}
\]
Hence
\[
\begin{aligned}
\sigma_x &= \frac{\Big(\textstyle\sum_k o_k^2\, m_k\Big)^{1/2}\sqrt{\Theta_x\Theta_\lambda}}{2H_\mathrm{lin}}, \\
\sigma_y &= \frac{c\sqrt{\Theta_y\Theta_\lambda}}{2H_\mathrm{lin}}, \quad \sigma_\lambda = \tfrac12.
\end{aligned}
\]
We now just calculate $\gamma_i,\ \mu_i,\ i \in \{x,y,\lambda \}$ using 
\[
\gamma_i=\frac{\sigma_i}{\Theta_i},\quad \mu_i=\sqrt{\gamma_i}.
\]

\underline{Step sizes.}
Although Mirror-prox applies the same step $\eta$ for all three blocks of variables, the \emph{efficient} step size for each block is different due to parameter $\gamma_i$. If we choose the global step $\eta\!=\!\tfrac{1}{2\sqrt2\,H_\mathrm{lin}}$, the per-block step is $\eta_i\!=\!\eta/\gamma_i$, i.e.,
\[
\begin{aligned}
\eta_x &= \frac{1}{\sqrt2\,\Big(\textstyle\sum_k o_k^2\, m_k\Big)^{1/2}}\sqrt{\frac{\Theta_x}{\Theta_\lambda}}, \\
\eta_y &= \frac{1}{\sqrt2\,c}\sqrt{\frac{\Theta_y}{\Theta_\lambda}}, \\
\eta_\lambda &= \frac{\sqrt{\Theta_\lambda}}{\sqrt2\Big(\Big(\textstyle\sum_k o_k^2\, m_k\Big)^{1/2}\sqrt{\Theta_x}+c\sqrt{\Theta_y}\Big)}.
\end{aligned}
\]

\underline{Convergence rate.}
With $\sqrt{\Theta_\lambda}=\|R\|_2/\sqrt2$,
\[
\begin{aligned}
\varepsilon_{lin}(\bar z_T) &\le \frac{\sqrt2\, L}{T} \\
&= \frac{2\|R\|_2}{T}\,\Big(\sqrt{\textstyle\sum_k o_k^2  m_k}\sqrt{\textstyle\sum_k\log P_k} + c\sqrt{\tfrac{E}{2}}\Big).
\end{aligned}
\]

\paragraph{Quadratic objective function. }

Recall from above that:
\[
\nu_B=\sqrt{\textstyle\sum_k o_k^2\, m_k},
\quad
\nu_W=\sqrt{\textstyle\sum_k o_k^2\max_{p\in\c P_k}\textstyle\sum_{e\in p}a_e^2}.
\] Then,
\[
\begin{aligned}
&M_{xx} = 2\nu_W\nu_B\,\Theta_x, \ \ \ M_{\lambda x} = M_{x\lambda} = \nu_B\sqrt{\Theta_x\Theta_\lambda}, \\
&M_{\lambda y} = M_{y\lambda} = c\sqrt{\Theta_y\Theta_\lambda}.
\end{aligned}
\]
We define: 
\[
\begin{aligned}
H_\mathrm{quad} &\doteq \nu_W\nu_B\,\Theta_x + \nu_B\sqrt{\Theta_x\Theta_\lambda}
+ c\sqrt{\Theta_y\Theta_\lambda},
\end{aligned}
\]
so we have the global Lipschitz $ L=\sum_{i,j}M_{ij}=2H_\mathrm{quad}$.

To compute $\sigma_i$, we first compute the numerators: 
\[
\begin{aligned}
n_x &= 2\nu_W\nu_B\,\Theta_x + \nu_B\sqrt{\Theta_x\Theta_\lambda}, \ \ \ n_y= c\sqrt{\Theta_y\Theta_\lambda}, \\
n_\lambda &= \nu_B\sqrt{\Theta_x\Theta_\lambda} + c\sqrt{\Theta_y\Theta_\lambda}.
\end{aligned}
\]
With $\gamma_i,\ \mu_k,\ k \in \{x,y,\lambda \}$, we have:
\[
\sigma_i = \frac{n_i}{2H_\mathrm{quad}}, \quad \gamma_i = \frac{\sigma_i}{\Theta_i}, \quad \mu_i = \sqrt{\gamma_i}.
\]

\underline{Step sizes}
Setting $\eta=\tfrac{1}{2\sqrt2\,H_\mathrm{quad}}$, the per-block step size is $\eta_i=\eta/\gamma_i = \Theta_i/(\sqrt2 n_i)$, namely:
\[
\begin{aligned}
\eta_x &= \frac{\sqrt{\Theta_x}}
{\sqrt2\,\nu_B\Big(2\nu_W\sqrt{\Theta_x} + \sqrt{\Theta_\lambda}\Big)}, \\
\eta_y &= \frac{1}{\sqrt2\,c}\sqrt{\frac{\Theta_y}{\Theta_\lambda}}, \\
\eta_\lambda &= \frac{\sqrt{\Theta_\lambda}}
{\sqrt2\Big(\nu_B\sqrt{\Theta_x}+c\sqrt{\Theta_y}\Big)}.
\end{aligned}
\]
We observe that $\eta_y,\eta_\lambda$ are the same as the problem with linear objective; only $\eta_x$ changes as $L_{xx}$ affects only row $x$.

\underline{Convergence rate.}
\[
\begin{aligned}
\varepsilon_{\mathrm{quad}}(\bar z_T) &\le \frac{2}{T}\Bigg( \sqrt2\,\nu_W\nu_B \Big(\textstyle\sum_k\log P_k\Big) \\
&\quad + \|R\|_2\Big(\nu_B\sqrt{\textstyle\sum_k\log P_k} + c\sqrt{\tfrac{E}{2}}\Big) \Bigg).
\end{aligned}
\]
This concludes the proof of Theorem \ref{thm:convergence-cont-mirror-prox}.

\subsection{B4: Iteration Complexity of MP and PDHG}
\label{appendix:pdhg-mirror-prox-workload-comparison}

We compare the workload of one Mirror-Prox
iteration with one vanilla Euclidean PDHG iteration. The comparison uses a unit-cost model in which each scalar matrix contribution, coordinate update and projection is counted once. Therefore, it captures the arithmetic work, not wall-clock time.

Recall the notation $P_k=|\mathcal P_k|$, $P=\sum_{k\in\mathcal K}P_k$, and $k(p)=k$ for every path $p\in\mathcal P_k$. For the linear-cost problem, we also define \(\alpha_p \doteq o_{k(p)}\sum_{e\in p}a_e\) and introduce the matrices $D\in\mathbb R^{K\times P}$, $B\in\mathbb R^{E\times P}$, with elements:
\begin{align*}
&D_{kp}
=
\mathbf{1}\{p\in\mathcal P_k\},
\quad 
B_{ep}
=
o_{k(p)}\mathbf 1\{e\in p\}, \\
&\text{and also} \quad C=\operatorname{diag}(c_e:e\in\mathcal E) \in\mathbb R^{E\times E}.
\end{align*}
The path-based LP can be compactly expressed:
\begin{align}
\min_{x,y}\quad
&\alpha^\top x+b^\top y
\nonumber\\
\text{s.t.}\quad
&Dx=\mathbf 1_K,
\qquad
Bx-Cy\leq 0,
\nonumber\\
&0\leq x\leq 1,
\qquad
0\leq y\leq 1.
\label{eq:expanded-path-lp}
\end{align}
Let \( u=(x,y)\), \(w=(\pi,\lambda)\),  where $\pi\in\mathbb R^K$ are the dual variables of the simplex constraints, and $\lambda\in\mathbb R_+^E$ the capacity multipliers. We also define:
\[
A_{\mathrm{LP}}
=
\begin{bmatrix}
D & 0\\
B & -C
\end{bmatrix},
\qquad
h_{\mathrm{LP}}
=
\begin{bmatrix}
\mathbf 1_K\\
0_E
\end{bmatrix},
\]
\(\mathcal U_{\mathrm{pr}}\!=\![0,1]^{P+E}\), \(\mathcal U_{\mathrm{du}}\!=\!\mathbb R^K\times\mathbb R_+^E\), and the saddle function:
\[
\mathcal L_{\mathrm{LP}}(u,w)
=
\alpha^\top x+b^\top y
+
\left\langle
w,A_{\mathrm{LP}}u-h_{\mathrm{LP}}
\right\rangle.
\]

Now, the number of stored path--edge incidences is:
\[
S
\doteq
\sum_{k\in\mathcal K}
\sum_{p\in\mathcal P_k}|p|,
\]
and recall
\( m_k \doteq \max_{p\in\mathcal P_k}|p|\), \(m_{\max}
\doteq \max_{k\in\mathcal K}m_k \). Hence, it holds
\( P\leq S\leq Pm_{\max}\).

\paragraph{PDHG.}
An Euclidean PDHG iteration for
\eqref{eq:expanded-path-lp} is:
\begin{align}
u^{t+1}
&=
\Pi_{\mathcal U_{\mathrm{pr}}}
\left(
u^t-\tau
\left[
\begin{pmatrix}
\alpha\\ b
\end{pmatrix}
+
A_{\mathrm{LP}}^\top w^t
\right]
\right),
\label{eq:appendix-pdhg-primal}\\
\widehat u^{t+1}
&=
2u^{t+1}-u^t,
\label{eq:appendix-pdhg-extrapolation}\\
w^{t+1}
&=
\Pi_{\mathcal U_{\mathrm{du}}}
\left(
w^t+\sigma
\left[
A_{\mathrm{LP}}\widehat u^{t+1}
-h_{\mathrm{LP}}
\right]
\right),
\label{eq:appendix-pdhg-dual}
\end{align}
And its workload can be decomposed as follows:
\begin{enumerate}
    \item $A_{\mathrm{LP}}^\top w^t$ requires
    $S+P+E$ scalar contributions;
    \item the primal update and box projection require
    $P+E$ coordinate updates;
    \item the extrapolation requires $P+E$ coordinate updates;
    \item $A_{\mathrm{LP}}\widehat u^{t+1}$ requires
    $S+P+E$ scalar contributions;
    \item the dual update and projection require
    $K+E$ coordinate updates.
\end{enumerate}
Putting all these together, we obtain:
\begin{align}
\mathcal W_{\mathrm{PDHG}}
&=
(S+P+E)
+(P+E)
+(P+E)
\nonumber\\
&\quad
+(S+P+E)
+(K+E)
\nonumber\\
&=
2S+4P+5E+K
\nonumber\\
&\leq
2Pm_{\max}+4P+5E+K.
\label{eq:pdhg-detailed-workload}
\end{align}
The $4P$ term consists of the path-coordinate contributions
from applying $D$ and $D^\top$, the primal path update and
the extrapolation operation.

\paragraph{Mirror-Prox.}
The simplices remain in $\c X$ and we dualize the capacity constraints. For linear costs, the operator is:
\[
A(x,y,\lambda)
=
\begin{bmatrix}
\alpha+B^\top\lambda\\
b-C\lambda\\
Cy-Bx
\end{bmatrix},
\]
and one Mirror-Prox iteration consists of: 
\begin{align}
A_t
&=
A(z_t),\\
z_t'
&=
\operatorname{Prox}_{z_t}\!\left(\eta A_t\right),\\
A_t'
&=
A(z_t'),\\
z_{t+1}
&=
\operatorname{Prox}_{z_t}\!\left(\eta A_t'\right).
\end{align}

One operator evaluation processes $S$ incidences for
$B^\top\lambda$, $S$ incidences for $Bx$, $P$ path
coordinates for the $x$ and $2E$ edge coordinates
for the $y$- and $\lambda$-components. Hence, the two operator evaluations require \(2\mathcal W_A=4S+2P+4E\). For one entropic $x$-prox, forming the path values processes $P$ coordinates. The normalization sums require:
\[
\sum_{k\in\mathcal K}(P_k-1)=P-K
\]
additions, and normalizing and writing the path values processes
another $P$ coordinates. The $y$- and $\lambda$-block
projections process $2E$ coordinates. Thus, the two prox steps
require
\[
4P+2(P-K)+4E
\]
work units. Combining the operator and prox costs gives
\begin{align}
\mathcal W_{\mathrm{MP}}
&=
4S+2P+4E
+
4P+2(P-K)+4E
\nonumber\\
&=
4S+6P+2(P-K)+8E
\nonumber\\
&\leq
4Pm_{\max}+6P+2(P-K)+8E.
\label{eq:mp-detailed-workload}
\end{align}

\paragraph{Comparison.}
Equations~\eqref{eq:pdhg-detailed-workload} and
\eqref{eq:mp-detailed-workload} give
\[
\mathcal W_{\mathrm{PDHG}}
=
2S+4P+5E+K \qquad \text{and}
\]
\[
\mathcal W_{\mathrm{MP}}
=
4S+6P+2(P-K)+8E.
\]
PDHG incurs the additional application of $D$ and
$D^\top$, together with the updates of $K$ equality
multipliers. MP avoids these due to definition of
$X$, but evaluates the saddle operator twice and therefore processes the path--edge incidence representation 4 times per round, not 2 as PDHG. Table \ref{tab:iteration-comparison} presents a related numerical study.

\subsection{B5: Convergence Comparison with PDHG}
\label{app:pdhg-convergence}

We compare the guarantee of
Theorem~\ref{thm:convergence-cont-mirror-prox} with vanilla
averaged Euclidean PDHG applied to the expanded path-based LP
formulation introduced above.
This concerns the worst-case guarantees of the two base methods.
 
\paragraph{PDHG.} Let $\bar u_T$ and $\bar w_T$ denote
the averaged PDHG iterates, and let $(u^\star,w^\star)$ be a
comparison point. We define:
\[
\epsilon_T^{\mathrm{PDHG}}
\doteq
\mathcal L_{\mathrm{LP}}(\bar u_T,w^\star)
-
\mathcal L_{\mathrm{LP}}(u^\star,\bar w_T).
\]
For primal and dual step sizes $\tau,\sigma>0$ satisfying
\( \tau\sigma\|A_{\mathrm{LP}}\|_2^2\leq 1\), the averaged PDHG guarantee is:
\begin{equation}
\epsilon_T^{\mathrm{PDHG}}
\leq
\frac{1}{T}
\left(
\frac{D_{\mathrm{pr}}^2}{2\tau}
+
\frac{D_{\mathrm{du}}^2}{2\sigma}
\right),
\label{eq:pdhg-standard-bound}
\end{equation}
where
\(D_{\mathrm{pr}}=\|u_1-u^\star\|_2\), \(D_{\mathrm{du}} = \|w_1-w^\star\|_2\). Using:
\[
\tau
=
\frac{1}{\omega\|A_{\mathrm{LP}}\|_2},
\qquad
\sigma
=
\frac{\omega}{\|A_{\mathrm{LP}}\|_2},
\]
gives
\[
\epsilon_T^{\mathrm{PDHG}}
\leq
\frac{\|A_{\mathrm{LP}}\|_2}{2T}
\left(
\omega D_{\mathrm{pr}}^2
+
\frac{D_{\mathrm{du}}^2}{\omega}
\right).
\]
The minimizing choice
$\omega=D_{\mathrm{du}}/D_{\mathrm{pr}}$ therefore results to:
\begin{equation}
\epsilon_T^{\mathrm{PDHG}}
\leq
\frac{D_{\mathrm{pr}}D_{\mathrm{du}}}{T}
\|A_{\mathrm{LP}}\|_2.
\label{eq:pdhg-balanced-bound}
\end{equation}

Now, using the matrices defined in the previous subsection,
\[
A_{\mathrm{LP}}
=
\begin{bmatrix}
D & 0\\
B & -C
\end{bmatrix},
\]
its Frobenius norm satisfies
\begin{align}
\|A_{\mathrm{LP}}\|_2^2
&\leq
\|A_{\mathrm{LP}}\|_F^2=P+\sum_{k\in\mathcal K}
\sum_{p\in\mathcal P_k}
o_k^2|p|
+
\sum_{e\in\mathcal E}c_e^2
\nonumber\\
&\leq
P\bigl(1+o_{\max}^2m_{\max}\bigr)
+
Ec^2,
\label{eq:alp-upper-bound}
\end{align}
where
\(o_{\max} \doteq \max_{k\in\mathcal K}o_k\),
\(c \doteq \max_{e\in\mathcal E}c_e\).
Moreover,
\[
DD^\top
=
\operatorname{diag}(P_k:k\in\mathcal K),
\]
and hence
\[
\|A_{\mathrm{LP}}\|_2
\geq
\|D\|_2
=
\sqrt{P_{\max}},
\qquad
P_{\max}
\doteq
\max_{k\in\mathcal K}P_k.
\]
Since \(P_{\max}\geq {P}/{K}\), we obtain:
\begin{equation}
\sqrt{\frac{P}{K}}
\leq
\|A_{\mathrm{LP}}\|_2
\leq
\sqrt{
P\bigl(1+o_{\max}^2m_{\max}\bigr)
+
Ec^2
}.
\label{eq:alp-path-scaling}
\end{equation}
Thus, when $K,E,o_{\max},m_{\max}$, and $c$ are held
fixed, the Euclidean LP operator norm has
$\Theta(\sqrt P)$ path dependence.

Finally, recall that the primal variables belong to $[0,1]^{P+E}$. Hence, for \emph{any arbitrary} initialization in this set, their worst-case distance satisfies:
\[
D_{\mathrm{pr}}
=
\|u_1-u^\star\|_2
\leq
\sqrt{P+E}.
\]
Combining this with
\eqref{eq:pdhg-balanced-bound},
\eqref{eq:alp-upper-bound} yields: \(\epsilon_T^{\mathrm{PDHG}}=\mathcal O(P/T).\)

\paragraph{Comparison.} Theorem~\ref{thm:convergence-cont-mirror-prox} shows that MP exploits the geometry of the commodity simplices to achieve $\c O(\sqrt{\log P}/T)$ for linear cost (when $K$ and other parameters are fixed) and to $\c O(\log P/T)$ for quadratic cost functions. Therefore, the generic Euclidean PDHG bound can incur a linear worst-case dependence on the number of paths (under worst-case arbitrary initialization)\footnote{In case the initialization is selected more carefully, under some mild conditions, this dependency can be $\c O(\sqrt{P}/T)$; still clearly outperformed by MP.}, whereas the Mirror-Prox bound depends on that number only logarithmically. The reader can find a numerical comparison in Table \ref{tab:iteration-comparison} later. %

\subsection{B6: Convergence analysis for enhanced algorithm}
In this section, we discuss the convergence rate of Algorithm~\ref{alg:mirror-prox-mcnd-full}, which includes four enhancements.

\paragraph{Notation.} For a box $R > 0$, let
$\Lambda_R \doteq \prod_{e\in\mathcal{E}} [0, R_e]$ and
$\mathcal{Z}_R \doteq \mathcal{X}\times\mathcal{Y}\times\Lambda_R$.
Since
$\min_{x'\in\mathcal{X},\, y'\in\mathcal{Y}} \mathcal{L}(x', y', \lambda) = q(\lambda)$,
the saddle-point gap of (C5) on $\mathcal{Z}_R$ reads, for
$z = (x, y, \lambda) \in \mathcal{Z}_R$,
\[
  \varepsilon_{\mathrm{sad}}^{R}(z)
  \doteq \max_{\lambda' \in \Lambda_R} \mathcal{L}(x, y, \lambda') - q(\lambda).
\]
We denote by $(x^\star, y^\star)$ an optimal solution of $\mathbb{P}_1$ and
by $f^\star$ its value. By Lemma~\ref{lem:bounded-dual-domain}, the set $\Lambda^\star$ of optimal
multipliers is nonempty and compact, and $q(\lambda^\star) = f^\star$ for
every $\lambda^\star \in \Lambda^\star$.

We write $\Theta(z) \doteq \max_{u \in \mathcal{Z}_R} D_\omega(u, z)$, which extends $\Theta(z_1)$ of (C4) to any center $z$. 
One Mirror-Prox iteration with step
$\eta_t > 0$ reads
\begin{equation}\label{eq:B6-mp}
  z_{t'} = \mathrm{Prox}_{z_t}(\eta_t A_t), \qquad
  z_{t+1} = \mathrm{Prox}_{z_t}(\eta_t A_{t'}),
\end{equation}
with $A_t \doteq A(z_t)$, $A_{t'} \doteq A(z_{t'})$ and the prox-mapping taken over $\mathcal{Z}_R$. After $T$ iterations, we set
\[
  W_T \doteq \sum_{t=1}^{T} \eta_t, \qquad
  \bar z_T = (\bar x_T, \bar y_T, \bar\lambda_T)
  \doteq \frac{1}{W_T}\sum_{t=1}^{T} \eta_t z_{t'} .
\]
In Algorithm~\ref{alg:mirror-prox-mcnd-full}, $W_T$ and $W_T\,\bar z_T$ are the accumulators $W$ and $S$.

\paragraph{Gap bound.} We first propose a more generic inequality for the convergence rate  bound in which Theorem~\ref{thm:convergence-cont-mirror-prox} is a special instance. 
\begin{lemma}\label{lem:B6-prox}
Let $z \in \mathcal{Z}_R$, $\xi \in \mathbb{R}^{P+2E}$ and
$w = \mathrm{Prox}_z(\xi)$. Then, for all $u \in \mathcal{Z}_R$,
\begin{equation}\label{eq:B6-prox}
  \langle \xi, w - u\rangle \le
  D_\omega(u, z) - D_\omega(u, w) - D_\omega(w, z).
\end{equation}
\end{lemma}
\begin{proof}
The optimality condition of the prox-mapping gives
\[
\langle \xi + \nabla\omega(w) - \nabla\omega(z), u - w\rangle \ge 0 \quad
\forall u \in \mathcal{Z}_R.
\]
Hence
\[
\langle \xi, w - u\rangle \le
\langle \nabla\omega(w) - \nabla\omega(z), u - w\rangle.
\]
We conclude with the three-point identity, valid for any $u, w, z$ at which $\omega$ is differentiable,
\[
\langle \nabla\omega(w) - \nabla\omega(z), u - w\rangle
= D_\omega(u, z) - D_\omega(u, w) - D_\omega(w, z).
\]
\end{proof}

\begin{lemma}\label{lem:B6-step}
For every iteration \eqref{eq:B6-mp} and $u \in \mathcal{Z}_R$,
\begin{equation}\label{eq:B6-step}
  \eta_t\langle A_{t'}, z_{t'} - u\rangle \le
  D_\omega(u, z_t) - D_\omega(u, z_{t+1}) + b_t,
\end{equation}
where
\[
  b_t \doteq \eta_t\langle A_{t'} - A_t, z_{t'} - z_{t+1}\rangle
  - D_\omega(z_{t'}, z_t) - D_\omega(z_{t+1}, z_{t'}).
\]
Moreover, we have
\[
b_t \le \tfrac{1}{2}\big(\eta_t^2\|A_{t'} - A_t\|_*^2
  - \|z_{t'} - z_t\|^2\big).
\]
\end{lemma}
\begin{proof}
Lemma~\ref{lem:B6-prox} with
$(z, \xi, w, u) = (z_t, \eta_t A_{t'}, z_{t+1}, u)$ and with
$(z, \xi, w, u) = (z_t, \eta_t A_t, z_{t'}, z_{t+1})$ gives

\begin{align*}
  &\eta_t\langle A_{t'}, z_{t+1} - u\rangle \\
  &\quad \le D_\omega(u, z_t) - D_\omega(u, z_{t+1}) - D_\omega(z_{t+1}, z_t),\\
  &\eta_t\langle A_t, z_{t'} - z_{t+1}\rangle \\
  &\quad \le D_\omega(z_{t+1}, z_t) - D_\omega(z_{t+1}, z_{t'}) - D_\omega(z_{t'}, z_t).
\end{align*}

Adding the two inequalities and using
\begin{align*}
  \langle A_{t'}, z_{t'} - u\rangle
  &= \langle A_{t'}, z_{t+1} - u\rangle + \langle A_t, z_{t'} - z_{t+1}\rangle \\
  &\quad + \langle A_{t'} - A_t, z_{t'} - z_{t+1}\rangle
\end{align*}
gives \eqref{eq:B6-step}.

For the bound on $b_t$, the Cauchy--Schwarz and Young inequalities give
$\eta_t\langle A_{t'} - A_t, z_{t'} - z_{t+1}\rangle \le
\frac{\eta_t^2}{2}\|A_{t'} - A_t\|_*^2
+ \frac{1}{2}\|z_{t'} - z_{t+1}\|^2$.
Since $\omega$ is $1$-strongly convex, 
\[
D_\omega(z_{t'}, z_t) \ge \frac{1}{2}\|z_{t'} - z_t\|^2
\]
and
\[
D_\omega(z_{t+1}, z_{t'}) \ge \frac{1}{2}\|z_{t+1} - z_{t'}\|^2.
\]
From these three bounds, we obtain the claim.
\end{proof}

\begin{remark}[Adaptive step condition]\label{rem:B6-asc}
If iteration $t$ satisfies
\begin{equation}\label{eq:B6-asc}
  \eta_t\|A_{t'} - A_t\|_* \le \|z_{t'} - z_t\|,
  \tag{ASC}
\end{equation}
then $b_t \le 0$. This is the test of \textsc{AdaptStep} (Algorithm~\ref{alg:enh-subroutines}, line~2).
\end{remark}

\begin{remark}\label{rem:B6-1L}
If $\eta_t \le 1/L$, then (ASC) holds at iteration $t$ for every pair
$(z_t, z_{t'}) \in \mathcal{Z}_R^2$. Indeed, by (C3),
$\eta_t\|A_{t'} - A_t\|_* \le \eta_t L\|z_{t'} - z_t\|
\le \|z_{t'} - z_t\|$.
\end{remark}

\begin{customthm}{\ref{thm:enhanced}}[Gap bound]\label{thm:B6-gap}
Consider a run of \eqref{eq:B6-mp} on $\mathcal{Z}_R$ with any positive steps $\{\eta_t\}_{t=1}^T$, starting at $z_1 = (x_1, y_1, \lambda_1)$ with $x_1 \in \mathrm{ri}(\mathcal{X})$. Let $V_T \doteq \sum_{t=1}^T b_t$. Then
\begin{equation}\label{eq:B6-gap}
  \varepsilon_{\mathrm{sad}}^R(\bar z_T) \le
  \frac{\Theta(z_1) + V_T}{W_T}.
\end{equation}
\end{customthm}
\begin{proof}
Summing \eqref{eq:B6-step} over $t = 1, \dots, T$ and dividing by $W_T$ gives
\begin{equation}\label{eq:B6-sum}
  \sum_{t=1}^T \frac{\eta_t}{W_T}\langle A_{t'}, z_{t'} - u\rangle \le
  \frac{D_\omega(u, z_1) - D_\omega(u, z_{T+1}) + V_T}{W_T}.
\end{equation}
Write $z_{t'} = (x_{t'}, y_{t'}, \lambda_{t'})$. Convexity of
$\mathcal{L}(\cdot, \cdot, \lambda_{t'})$ gives
$\langle \nabla_{x,y}\mathcal{L}(z_{t'}), (x_{t'}, y_{t'}) - (x_u, y_u)
\rangle \ge \mathcal{L}(z_{t'}) - \mathcal{L}(x_u, y_u, \lambda_{t'})$,
and concavity of $\mathcal{L}(x_{t'}, y_{t'}, \cdot)$ gives
$\langle \nabla_\lambda\mathcal{L}(z_{t'}), \lambda_u - \lambda_{t'}
\rangle \ge \mathcal{L}(x_{t'}, y_{t'}, \lambda_u) - \mathcal{L}(z_{t'})$.
Adding these terms, we get
$\mathcal{L}(x_{t'}, y_{t'}, \lambda_u)
- \mathcal{L}(x_u, y_u, \lambda_{t'})
\le \langle A_{t'}, z_{t'} - u\rangle$.

The weights $\eta_t / W_T$ are
nonnegative and sum to one. Since $\mathcal{L}(\cdot, \cdot, \lambda_u)$
is convex and $\mathcal{L}(x_u, y_u, \cdot)$ is concave, we have
$\mathcal{L}(\bar x_T, \bar y_T, \lambda_u) \le \sum_t
\frac{\eta_t}{W_T}\mathcal{L}(x_{t'}, y_{t'}, \lambda_u)$ and
$\mathcal{L}(x_u, y_u, \bar\lambda_T) \ge \sum_t
\frac{\eta_t}{W_T}\mathcal{L}(x_u, y_u, \lambda_{t'})$.

Together with
\eqref{eq:B6-sum}, we obtain
\begin{equation}\label{eq:B6-free}
\begin{split}
  &\mathcal{L}(\bar x_T, \bar y_T, \lambda_u) - \mathcal{L}(x_u, y_u, \bar\lambda_T) \\
  &\quad \le \frac{D_\omega(u, z_1) - D_\omega(u, z_{T+1}) + V_T}{W_T}.
\end{split}
\end{equation}
By definition of $q$, we have
$\varepsilon_{\mathrm{sad}}^R(\bar z_T) = \max_{u\in\mathcal{Z}_R}
\big[\mathcal{L}(\bar x_T, \bar y_T, \lambda_u)
- \mathcal{L}(x_u, y_u, \bar\lambda_T)\big]$.

We maximize \eqref{eq:B6-free} over $u \in \mathcal{Z}_R$ and use
$D_\omega(u, z_1) \le \Theta(z_1)$ and $D_\omega(u, z_{T+1}) \ge 0$.
\end{proof}

\begin{corollary}[Theorem~\ref{thm:convergence-cont-mirror-prox}]\label{cor:B6-vanilla}
For Algorithm~\ref{alg:mirror-prox-mcnd}, started at the $\omega$-centre $(x_{\mathrm{uniform}}, 0, 0)$ with the constant step $\eta_{\mathrm{theory}} \doteq 1/(\sqrt{2}L)$,
Remarks~\ref{rem:B6-asc} and~\ref{rem:B6-1L} give $V_T \le 0$. At the $\omega$-centre, the maximum of each block of $D_\omega(\cdot, z_1)$ over $\mathcal{Z}_R$ is $\gamma_i\Theta_i$, so $\Theta(z_1) = \sum_i \gamma_i\Theta_i = \sum_i \sigma_i = 1$. The gap bound \eqref{eq:B6-gap} becomes $\varepsilon_{\mathrm{sad}}^R(\bar z_T) \le \sqrt{2}L/T$.
\end{corollary}

\paragraph{Warm start.} Algorithm~\ref{alg:mirror-prox-mcnd-full} starts at $z_1^{\mathrm{w}} \doteq (\bar x, \mu(\bar x)/c, b/c)$ instead of the $\omega$-centre $(x_{\mathrm{uniform}}, 0, 0)$. The warm start acts on the gap bound \eqref{eq:B6-gap} only through $\Theta(z_1)$.

\begin{remark}[Closed form of $\Theta$]\label{rem:B6-theta}
For $z = (x, y, \lambda) \in \mathcal{Z}_R$ with
$x \in \mathrm{ri}(\mathcal{X})$,
\begin{equation}\label{eq:B6-theta}
  \Theta(z) = \gamma_x\hat\Theta_x(x) + \gamma_y\hat\Theta_y(y)
  + \gamma_\lambda\hat\Theta_\lambda(\lambda),
\end{equation}
where
\begin{align*}
  \hat\Theta_x(x) &\doteq \sum_{k\in\mathcal{K}}
  \log\frac{1}{\min_{p\in\mathcal{P}_k} x_p}, \\
  \hat\Theta_y(y) &\doteq \frac{1}{2}\sum_{e}
  \max\{y_e^2, (1 - y_e)^2\},\\
  \hat\Theta_\lambda(\lambda) &\doteq \frac{1}{2}\sum_{e}
  \max\{\lambda_e^2, (R_e - \lambda_e)^2\}.
\end{align*}
For every $z \in \mathcal{Z}_R$, we have $\hat\Theta_y(y) \le \Theta_y$
and $\hat\Theta_\lambda(\lambda) \le \Theta_\lambda$, while
$\hat\Theta_x(x) \ge \Theta_x$, with equality only at
$x_{\mathrm{uniform}}$.
\end{remark}

From Remark~\ref{rem:B6-theta}, the capacity and dual parts of $\Theta(z_1)$ decrease. Both these parts are largest at the corner $0$ of their boxes, where the cold start located, and the warm start moves $y_1$ and $\lambda_1$ away from this corner. On the other hand, the routing part does not decrease. The net change has no sign a priori.

\paragraph{Adaptive dual box.} The box affects the bound via the Lipschitz constant $L$, thus the $W_T$ in \eqref{eq:B6-gap}. From Sec.~B3, we have $L = M_{xx} + \sqrt{2}(\nu_B\sqrt{\Theta_x} + c\sqrt{\Theta_y})\|R\|_2$. A smaller box gives a smaller $L$, a larger step $\eta_{\mathrm{theory}}$, and hence a larger $W_T$. 
However, a box that misses $\Lambda^\star$ changes the problem, and every saddle point of the restricted problem is infeasible for $\mathbb{P}_1$.

\begin{proposition}\label{prop:B6-box}
For $(x, y) \in \mathcal{X}\times\mathcal{Y}$,
\[
  \max_{\lambda\in\Lambda_R}\mathcal{L}(x, y, \lambda)
  = f(x, y) + \sum_{e} R_e [g_e(x, y)]_+ \doteq P_R(x, y).
\]
If $\Lambda_R \cap \Lambda^\star = \emptyset$, no minimizer of $P_R$ is feasible for $\mathbb{P}_1$.
\end{proposition}
\begin{proof}
Let $(x_R, y_R)$ minimize $P_R$ and let $\lambda_R$ maximize $q$ over $\Lambda_R$. 
Since $\mathcal{L}$ is convex in $(x, y)$, affine in $\lambda$, and $\mathcal{Z}_R$ is compact, the minimax theorem makes $(x_R, y_R, \lambda_R)$ a saddle point of $\mathcal{L}$ on $\mathcal{Z}_R$. 

Suppose that $(x_R, y_R)$ is feasible. Since $\lambda_R$ maximizes $\langle \lambda, g(x_R, y_R)\rangle$ over $\Lambda_R$ and $g(x_R, y_R) \le 0$, we get $\langle \lambda_R, g(x_R, y_R)\rangle = 0$. 

Therefore $q(\lambda_R) = \mathcal{L}(x_R, y_R, \lambda_R) = f(x_R, y_R) \ge f^\star$. 

However, weak duality gives $q(\lambda_R) \le f^\star$, so $q(\lambda_R) = f^\star$ and $\lambda_R \in \Lambda^\star \cap \Lambda_R$, which is a contradiction.
\end{proof}

This is the reason why Algorithm~\ref{alg:mirror-prox-mcnd-full} detects the signature of too small box on the iterates and enlarges the box where needed. The rule remains a heuristic, since it acts on the iterates rather than on a saddle point.

\paragraph{Adaptive step size.} This enhancement affects the bound \eqref{eq:B6-gap} via $W_T$ and $V_T$.
Every $T_{\mathrm{step}}$ iterations, Algorithm~\ref{alg:mirror-prox-mcnd-full} tests (ASC) at the current iteration.
With $T_{\mathrm{step}} = 1$, (ASC) holds at every passed iteration, so $V_T \le 0$ and $\varepsilon_{\mathrm{sad}}^R(\bar z_T) \le \Theta(z_1)/W_T \le \Theta(z_1)/(\eta_{\mathrm{theory}}T)$. This is never worse than the constant step $\eta_{\mathrm{theory}}$.
With $T_{\mathrm{step}} > 1$, we gain from $W_T$ while the unchecked iterations contribute to $V_T$.
When $V_T \le 0$, larger steps divide the bound by $\kappa_\eta \doteq W_T/(T\eta_{\mathrm{theory}}) \ge 1$.
When $V_T > 0$, the bound $(\Theta(z_1) + V_T)/(\kappa_\eta\eta_{\mathrm{theory}}T)$ is smaller than the bound $\Theta(z_1)/(\eta_{\mathrm{theory}}T)$ of the constant step with the same number of iterations if and only if $V_T < (\kappa_\eta - 1)\Theta(z_1)$. 

In our implementation, we use $T_{\mathrm{step}}>1$ to obtain a reduction-free MP loop. By accepting only the epochs whose endpoint satisfies (ASC), we expect that almost all iterates of these epochs also satisfy (ASC), which gives a small $V_T$, but there is no guarantee for this.

\paragraph{Restart.} A restart does not change the Mirror-Prox iteration. It only replaces the starting point and resets the average. Hence, the guarantee of Algorithm~\ref{alg:mirror-prox-mcnd-full} is the gap bound of the last segment after the last restart. This bound only counts the iterations of this segment and it replaces $\Theta(z_1)$ by $\Theta(z_\tau)$, where $z_\tau$ is the restart point. 

\paragraph{Summary. } For the last segment, let $z_\tau$ be its starting point, $R_\tau$ its box, $L_\tau$ the Lipschitz constant with $R_\tau$, and $\eta_{\mathrm{theory}} = 1/(\sqrt{2}L_\tau)$. Let $T_\tau$ be its number of accepted iterations (those not discarded by a rollback of step size check) $W_\tau$ and $V_\tau$ the sums of $\eta_t$ and $b_t$ over these iterations, and $\kappa_\eta \doteq W_\tau/(T_\tau\eta_{\mathrm{theory}})$.

\begin{theorem}[Guarantee for Algorithm~\ref{alg:mirror-prox-mcnd-full}]\label{thm:B6-alg8}
The ergodic average of the last segment satisfies
\begin{equation}\label{eq:B6-alg8}
  \varepsilon_{\mathrm{sad}}^{R_\tau}(\bar z^{T_\tau}) \le
  \frac{\Theta(z_\tau) + V_\tau}{W_\tau} =
  \frac{\Theta(z_\tau) + V_\tau}{\kappa_\eta}\cdot
  \frac{\sqrt{2}L_\tau}{T_\tau},
\end{equation}
where $\Theta(z_\tau)$ is given by \eqref{eq:B6-theta} with the box $R_\tau$ and the weights of the last segment.
\end{theorem}

In comparison with Theorem~\ref{alg:mirror-prox-mcnd}, \eqref{eq:B6-alg8} multiplies the bound $\sqrt{2}L/T$ by
\[
  \underbrace{\Theta(z_\tau) + V_\tau}_{\text{start, step residual}}
  \cdot \underbrace{\frac{1}{\kappa_\eta}}_{\text{adaptive step}}
  \cdot \underbrace{\frac{L_\tau}{L}}_{\text{dual box}}
  \cdot \underbrace{\frac{T}{T_\tau}}_{\text{restart}} .
\]
\begin{itemize}
    \item Starting point: $\Theta(z_\tau)$ replaces $\Theta = 1$, and only the routing part can exceed its cold-start value.
    \item Adaptive step: every used step is at least $\eta_{\mathrm{theory}}$, so $\kappa_\eta \ge 1$, and $1/\kappa_\eta$ is the gain of larger steps. Their price is the residual $V_\tau$.
    \item Dual box: we gain $L_\tau/L$. The price is that the box must contain an optimal multiplier, otherwise every saddle point of the restricted problem is infeasible.
    \item Restart: $T/T_\tau \ge 1$ is the price of restarts and box updates, because the bound only counts the iterations of the last segment. Their motivation is practical: after a restart, the average no longer carries the slow early iterates.
\end{itemize}

\vspace{2mm}
\section{Implementation Details} \label{appendix:implementation-details}
\subsection{C1: GPU - Algorithm Co-Design}

\begin{figure}[t]
 	\centering
     \begin{subfigure}{0.4\textwidth}
 		\centering
 		\includegraphics[width=\textwidth]{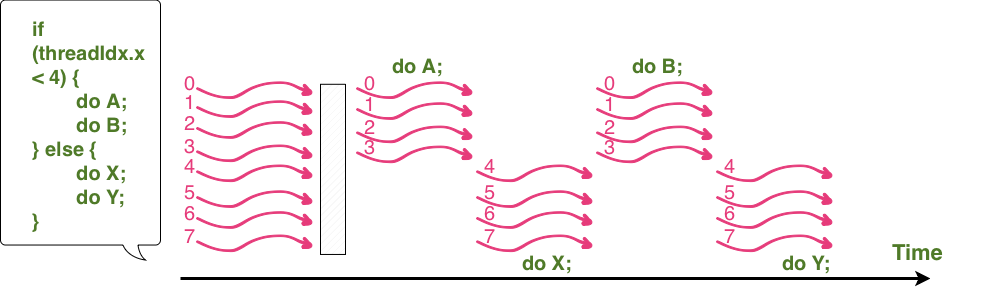}
 	\caption{Warp divergence due to different thread execution.}
 	\label{fig:warp-divergence}
 	\end{subfigure}
 	\begin{subfigure}{0.4\textwidth}
 		\centering
 		\includegraphics[width=\textwidth]{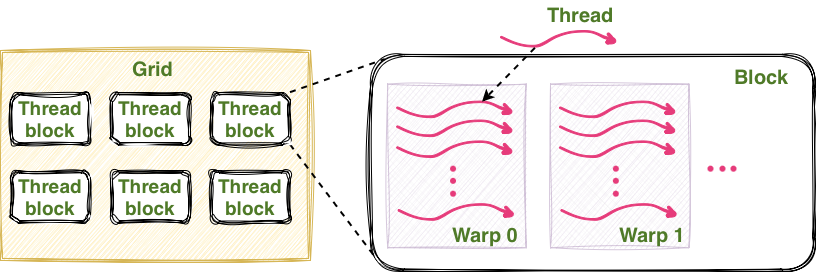}
 		\caption{GPU logical organization: threads, blocks and grid}
 		\label{fig:threads-blocks-grid}
 	\end{subfigure}
 	\vfill
    \vspace{4mm}
 	\begin{subfigure}{0.4\textwidth}
 		\centering
 		\includegraphics[width=\textwidth]{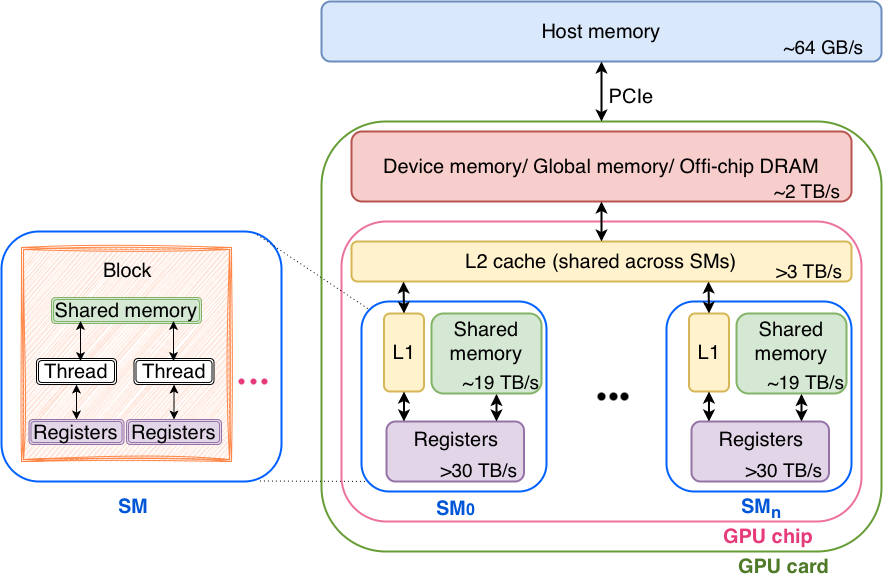}
 		\caption{GPU memory organization (ref. NVIDIA A100).}
 		\label{fig:gpu-memory}
 	\end{subfigure}
 	\caption{GPU main elements.}
 	\label{fig:gpu-elements}
 \end{figure}

\textbf{GPU Elements}.
A GPU contains thousands of lightweight cores organized into streaming multiprocessors (SMs), that perform arithmetic operations on vast data arrays. GPUs schedule groups of threads that execute the {same} instruction stream; on NVIDIA GPUs, they are called warps and are organized in groups of 32 threads.  If the threads within a warp diverge during runtime (e.g., at an \texttt{if}-\texttt{else}), the GPU executes the paths sequentially, not concurrently, Fig. \ref{fig:warp-divergence}. Thus, it is crucial to have uniform flow within each warp.

In terms of logical structure, the threads are organized into blocks, and the blocks form a grid, Fig. \ref{fig:threads-blocks-grid}. The blocks are scheduled independently on SMs, and there is no ''cheap'' mechanism for synchronizing the blocks. Indeed, the GPU memory is hierarchical: it consists of per-thread registers, per-block on-chip shared memory, an L2 cache and global memory, Fig. \ref{fig:gpu-memory}. When the threads read adjacent memory addresses, their requests are served as a single transaction (\emph{coalesced}) with low latency. Finally, it is worth noting that launches of kernels (micro-programs executed by threads) and host-GPU transfers over PCIe induce fixed overheads.

\underline{Take-aways:} An algorithm implemented on a GPU should have the following properties: \emph{(i)} the control flow is uniform within each warp; \emph{(ii)} memory accesses are coalesced; and \emph{(iii)} the iteration loop should execute entirely on GPU.
 
\begin{figure}[t]
 	\centering
 	\begin{subfigure}{0.4\textwidth}
 		\centering
 		\includegraphics[width=\textwidth]{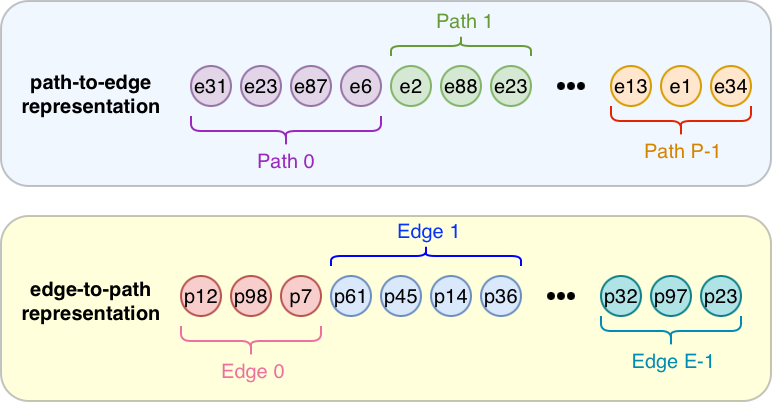}
 	\caption{Flat representations of the path--edge incidence.}
 	\label{fig:path-edge-flat-representations}
 	\end{subfigure}
 	\vfill
    \vspace{4mm}
 	\begin{subfigure}{0.45\textwidth}
 		\centering
 		\includegraphics[width=\textwidth]{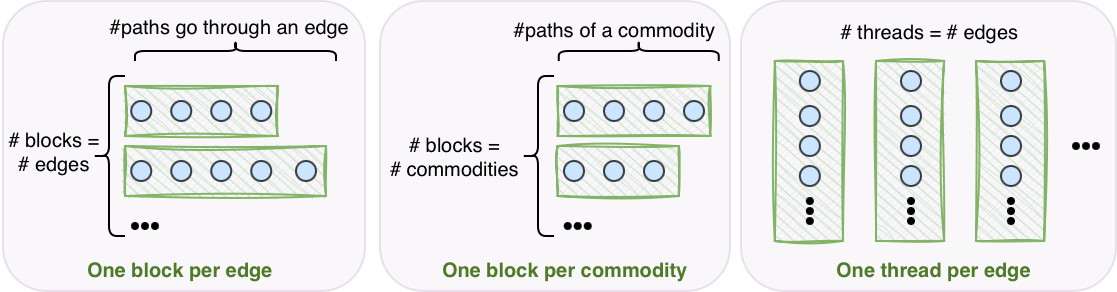}
 	\caption{Launch Configuration and Thread Mapping. }
 	\label{fig:launch-config}
 	\end{subfigure}
 	\caption{Algorithm implementation aspects.}
 	\label{fig:gpu-elements-implementation}
 \end{figure}

\textbf{Algorithm Implementation.}
We start with the \underline{Data Structures}. Vector $z\!=\!(x, y, \lambda)$ has dimension $N\!=P+2E$ and is stored contiguously, with the $x$ block ordered by commodity, and we use an array to mark the starting position of the paths for each commodity. During execution, the path--edge incidence is read in both directions, hence we maintain two flat compressed representations (see Fig. \ref{fig:path-edge-flat-representations}):
 \begin{itemize}
 	\item The edge-to-path representation, \texttt{(edge\_off}, \texttt{edge\_path\_idx)}, listing for each edge the global indices of the paths traversing it; and
 	\item The path--to--edge representation, \texttt{(path\_edge\_off, path\_edges\_flat)}, with the edges for each path. 
 \end{itemize}

The path costs, edge capacities, installation costs and per-commodity demands, are stored in separate flat arrays.
 
\underline{Kernels}. As shown in Fig. \ref{fig:mirror-prox-steps}, each MP iteration has four stages which are mapped to one or more kernel groups:
\begin{itemize}
    \item Edge loads: the reduction $\mu_e=\sum_{p\ni e} o_k x_p$ over the paths traversing $e$, is computed once and reused by the gradient and the objective.
    \item Gradient evaluation: a path-wise gradient kernel for $x$, a single fused edge-wise gradient kernel for $y-\lambda$. 
 	\item Entropic prox for $x$: a softmax (normalization) over the paths for each commodity $k\!\in\! \mathcal K$ with in-block shared-memory reduction.
 	\item Euclidean prox for $y$, $\lambda$:  a gradient update and projection to $[0,1]$ for each $y_e$, and to $[0,R_e]$ for each dual $\lambda_e$.
    \item Ergodic average: an element-wise update
  $s +=\!\eta_t z_{t}^\prime$, accumulating the weighted sum over iterations. 
\end{itemize}
Since MP takes an extrapolation and a correction step per iteration, the same two groups (gradient, prox) are launched twice. Also, the same gradient kernels serve the problem, independently of whether it has linear or quadratic objective. Two further groups of kernels run only at the sparse logging points (e.g., every $10^3$ iterations):
\begin{itemize}
    \item Objective evaluation: combines the routing and installation inner products.
 	\item Convergence check: adds a per-commodity minimum of the $x$-gradient and element-wise reductions over edges.
\end{itemize}

\underline{Launch Config. \& Thread Mapping}. The block and thread layout of each kernel follows the structure of the quantity it computes, Fig. \ref{fig:launch-config}. The $x$-update and gradient use one block per commodity, as each variable interacts only with variables of that commodity. The $y$- and $\lambda$-updates employ one thread per edge, as they are element-wise. The edge-load reduction uses one block per edge since it gathers the information from paths traversing that edge. We use 256 threads per block. The number of blocks per grid is the corresponding ceiling division for the element-wise kernels and the number of commodities or edges for the block-per-group kernels.

\underline{Reductions}. Every reduction, i.e., the softmax denominator, the max-shift that stabilises it, or the edge loads, are performed within a block and proceed in two levels: register-level and shared-memory-level. In particular, each thread first accumulates a portion of the data into a register. After that, within a warp, the 32 per-thread partials are combined entirely in registers through warp-shuffle instructions (\texttt{\_\_shfl\_down\_sync}), without touching memory. Each warp then writes one value to shared memory. These values are then read back and reduced by the first warp (warp 0) to a single element, which is finally broadcast back to all threads within the block. Our implementation does not use atomic operations; an advantage of the adopted map geometry.

\underline{Memory}. The state is allocated once, never leaves the GPU, and the host-GPU transfers of the $\c O(N)$ vectors occur only at initialization and termination. 
The same approach applies to the control logic.
The adaptive step routine saves its checkpoint in GPU memory and rolls back with a GPU-to-GPU copy. Similarly, a restart  clears the accumulator. While both are scalar control-flow operations and hence suited for a CPU, we keep them on GPU to avoid PCIe transfers. PCIe is used to transfer up to $\c O(1)$ data, and only at sparse checkpoints, e.g., when recalculating the KKT residuals, etc.

\begin{figure}[t]
 	\centering
 	\begin{subfigure}{0.46\textwidth}
 		\centering
 		\includegraphics[width=\textwidth]{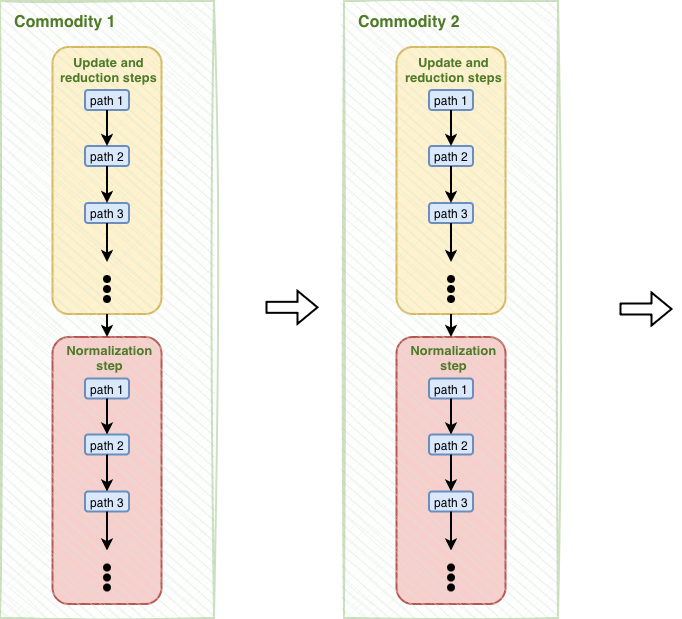} 
 		\caption{CPU executes the exponential, reduction and normalization steps sequentially over commodities and paths.}
 	\end{subfigure}
 	\vfill
 	\vspace{4mm}
 	\begin{subfigure}{0.48\textwidth}
 		\centering
 		\includegraphics[width=\textwidth]{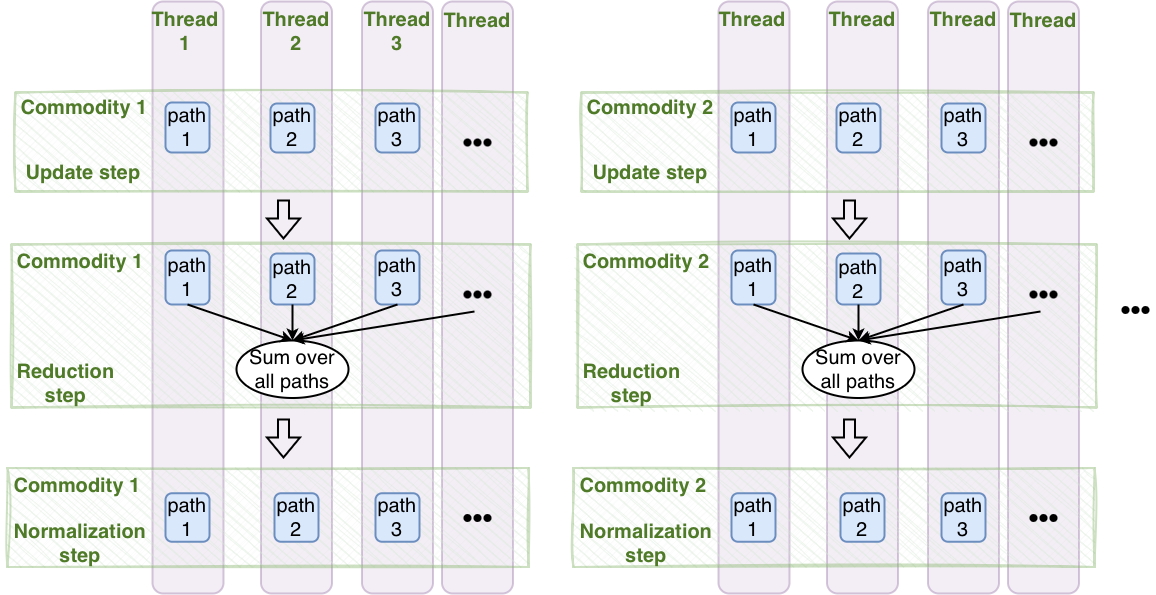} 
 		\caption{GPU performs these steps in parallel.}%
 	\end{subfigure}
 	\caption{Walk-through Example: $x$-update on CPU vs GPU.}
 	\label{fig:CPU-GPU-Zt}
 \end{figure}

\underline{Walk-through Example.} Let us clarify the above by describing the entropic update of the block of $x$ variables. At each iteration, the update of each $x_p$, $p\in \c P_k$, requires \emph{(i)} computing the exponential term and \emph{(ii)} normalizing it by the sum of exponentials over all paths of commodity $k$. This computation consists of three smaller steps:
 \begin{itemize}
 	\item Per-path exponential: compute the term $\exp(\cdot)$ for each path. This step is fully parallelizable across paths.
 	\item Per-commodity reduction: for each commodity $k$, compute $\sum_{q\in\c{P}_k}\exp(\cdot)$. This is a reduction over the paths of that commodity.
 	\item Per-path normalization: Compute the normalized value (divide each path's term by the commodity sum), which also runs independently per path.
 \end{itemize}
These computations are independent among the commodities, and within each commodity all operations are element-wise. While a CPU implementation would iterate sequentially over commodities and paths, here we parallelize these operations by launching concurrent threads, where \emph{(i)} each block corresponds to a commodity; and \emph{(ii)} each thread within a block corresponds to a path of that commodity. The reduction operation, i.e., compute the normalizing sum, uses warp reductions and shared memory within each block to avoid global memory accesses and synchronization delay.\footnote{When a commodity has more paths than the block's threads, each thread processes several paths in a \emph{strided loop}.} Fig.~\ref{fig:CPU-GPU-Zt} contrasts the CPU and GPU schedules.
 
 \begin{table*}[]
    \centering
    \caption{GPU Design Comparison} \label{tab:GPU-design-compare}
    \vspace{3pt}
    \footnotesize
    \setlength{\tabcolsep}{3pt}
    \renewcommand{\arraystretch}{1.08}

    \begin{tabular}{@{}
        >{\raggedright\arraybackslash}p{0.3\linewidth}
        >{\raggedright\arraybackslash}p{0.08\linewidth}
        >{\raggedright\arraybackslash}p{0.08\linewidth}
        >{\raggedright\arraybackslash}p{0.08\linewidth}
        >{\raggedright\arraybackslash}p{0.08\linewidth}
        >{\raggedright\arraybackslash}p{0.08\linewidth}
        >{\raggedright\arraybackslash}p{0.08\linewidth}
        >{\raggedright\arraybackslash}p{0.08\linewidth}
        @{}}
        \toprule
        \textbf{}
        & \textbf{GPU-MP}
        & \textbf{cuPDLPx}
        & \textbf{LAMP}
        & \textbf{cuRegOT}
        & \textbf{PDMCF}
        & \textbf{GATE}
        & \textbf{FastDOG}
        \\
        \midrule

        Coalesced memory layout
        & \cmk & \cmk & \cmk & \cmk & -- & -- & \cmk \\

        Fused warp/shared-memory reductions
        & \cmk & \xmk & \cmk & \cmk & \xmk & -- & \xmk \\

        Custom fused kernels (no SpMV library)
        & \cmk & \xmk & \cmk & $\ddagger$ & \xmk & \cmk & \cmk \\

        No per-iteration global reduction
        & \cmk & \cmk & \cmk & \xmk & \cmk & \xmk & \xmk \\

        Atomic-free operator
        & \cmk & \cmk & \cmk & \xmk & \xmk & -- & \xmk \\

        Fully on-device (no CPU serial phase)
        & \cmk & \cmk & \cmk & \xmk & \cmk & \cmk & \cmk \\

        \midrule

        No sort-based projection
        & \cmk & $\dagger$ & -- & -- & \xmk & \cmk & -- \\

        Mixed prox geometry
        & \cmk & \xmk & -- & -- & \xmk & \xmk & -- \\

        Atomic-free edge-load aggregation
        & \cmk & -- & -- & -- & \xmk & -- & -- \\

        Numerically stable reduction (max-shift)
        & \cmk & -- & \cmk & -- & -- & -- & -- \\

        \bottomrule
    \end{tabular}

    \vspace{3pt}

    \begin{minipage}{0.96\textwidth}
        \footnotesize
        \cmk\ present; \xmk\ absent by construction or in the
        reference implementation; -- not reported or not applicable
        to the solver's problem class.
        $\dagger$ cuPDLPx encodes the simplex constraints in the
        constraint matrix.
        $\ddagger$ cuRegOT uses a custom fused gradient kernel and
        the cuDSS library for its Newton step.
    \end{minipage}
\end{table*}

\textbf{Co-Design Principles.}
GPU-MP is designed around the above GPU properties and execution features. Further, we implemented the mathematical operations as custom kernels, instead of using general-purpose libraries. In the following, we elaborate on these two aspects and discuss alternatives.

\textbf{(i) Algorithm--Level Co-Design.} We discuss first how our mathematical choices are aligned for execution in GPUs.

\underline{The saddle-point formulation}.
The capacity constraints, $\sum_{p \ni e} o_k x_p \le c_e y_e$, $e\in \c E$, couple the paths across commodities due to the shared edges. One solution would have been to keep them as hard constraints and projected gradient to $(x,y)$; this would require, at each iteration, a projection onto the intersection of the simplex and capacity polytope, which does not admit a closed-form solution and is not separable across commodities. 
Even projecting onto a single simplex requires a sort/search procedure with data-dependent control flow, which causes warp divergence or load imbalance \citep{Duchi-simplex-projection, Condat-simplex-projection}.
Instead, we dualize these constraints with multipliers $\lambda$ and optimize the convex--concave function \( \mathcal{L}({x,y,\lambda})\). This way, there is only indirect coupling across commodities through $\lambda$, and we can apply a cheap element-wise projection.

\underline{Single-loop gradient-only method}. Our method updates $(x,y)$ and $\lambda$ in a single loop; we do not solve inner problems.  In contrast, a dual-ascent, dual-decomposition, or augmented-Lagrangian method \citep{boyd2011distributed} would involve an inner problem over $(x,y)$ for each fixed $\lambda$; therefore it would need synchronization between multiplier updates and a second GPU-friendly solver with kernels and convergence reductions at every inner iteration.
Secondly, our method needs first-order evaluations only, the objective $f$ never enters a proximal subproblem. Consequently, the same framework, kernels, etc., are applied independently of the objective function (linear, quadratic, or other convex).

\underline{Mixed geometry with a closed-form prox}.
A prox update that couples distinct variable blocks, or depends on grid-wide information, incurs a synchronization cost at every iteration. Moreover, threads within a warp share a single instruction stream, so an operator whose per-element work is data-dependent (e.g., an inner loop whose length varies across elements) risks divergence and load imbalance. Hence, we employed a prox mapping that  does not require global computation, and relies only on closed-form updates.

We choose the entropic (negative-entropy) mirror map for the $x$ block and the Euclidean one for the $y$ and $\lambda$ blocks.  Regarding the $x$ block, each commodity's update becomes a closed-form softmax and consists of a fixed sequence of elementwise operations and a single reduction:
\[ 
 \widetilde{x}_p = \frac{x_p \exp(-\eta_x g_{x,p})}{\sum_{q\in\mathcal P_k} x_q \exp(-\eta_x g_{x,q})}, \qquad p\in\mathcal P_k.
 \]
The associated Bregman divergence is separable, so each commodity's update depends only on its own paths. This geometry allows to assign one commodity to each block, use in-block reduction via shared memory, and to write results without cross-block synchronization or atomics. The Euclidean prox on $y$ and $\lambda$ allow element-wise projections:
\begin{align*}
 &\widetilde{y}_e = \max \{ 0, \min \{ 1, y_e - \eta_y g_{y,e} \}\} \\
&\widetilde{\lambda}_e = \max\{0,\min \{ R_e,\lambda_e - \eta_\lambda g_{\lambda,e}\} \}. 
\end{align*}
An alternative would have been the Euclidean geometry for $x$ as well. This would have made the prox an Euclidean projection onto the simplex that requires a sorting operation or a threshold-based search over each commodity's paths, which may have data-dependent costs and thus lead to divergence.

\underline{No Global Reduction per-iteration}. 
Another key choice for our algorithm is the periodically-updated step. A rule that reads a global norm forces a GPU-wide reduction, which cannot be merged into the gradient kernels and costs additional reduction passes. A per-iteration adaptive rule would therefore inject such a grid-wide barrier into every iteration. For instance, we would need to compute at each $t$:
 \begin{align*}
 	\delta_t \!=\! \|{A}_t^\prime \!-\! {A}_t\|_{\ast} \,
    &\!= \!\Bigg[ \mu_x^{-2}\sum_{k = 1}^K\left( \max_{p\in \mathcal{P}_k} | (g_x)_{t,p}^{\prime} - (g_x)_{t,p} | \right)^2 \\ 
 		&\!+\! \, \mu_y^{-2}\sum_{e} \left( (g_y)_{t,e}^{\prime} \!-\! (g_y)_{t,e} \right)^2 \\
        &\!+\! \, \mu_\lambda^{-2} \sum_{e} \!\left( (g_\lambda)_{t,e}^{\prime} \!-\! (g_\lambda)_{t,e} \right)^2\! \Bigg]^{1/2}.
 \end{align*}
There are two facts that allow us to keep adaptivity while paying this cost only rarely. First, such rules are designed for variational inequalities whose operator may be singular or the Lipschitz constant is unknown, or even grows near the boundary. The saddle-point operators in our setting are affine, the Jacobian is constant and hence the operator is globally Lipschitz with a constant $L$, that we obtain in closed-form from the problem data. This helps us calculate the step at initialization. Second, since $L$ is a worst-case quantity, the resulting step is usually smaller than some iteration trajectories could afford. We therefore treat this precomputed step as a floor (i.e., minimum value) and enlarge the step when possible\footnote{In our experiment, the periodic re-computation costs a reduction once every 200 iterations, i.e. $\sim 0.5\%$ of iterations}. This is what separates our scheme from a per-iteration updated step, e.g., \citep{linesearch-Malitsky, adaptEGMM}: the single-step reduction is amortized over $T_\mathrm{step}$ iterations, so on the remaining $T_\mathrm{step}\!-\!1$ iterations the loop is a pure sequence of kernel launches with no additional reductions, while we respect always the theoretical minimum step. The only remaining global reduction is the periodic convergence assessment.

\textbf{(ii) Implementation-Level Co-Design.} With the mathematical formulation and the algorithm design fixed, the kernels were implemented with attention to the hardware.

\underline{A data layout aligned with the operator.} On a GPU, the cost of a memory access depends on its pattern, and coalesced accesses are cheaper than scattered ones. Our data layout is designed to avoid such accesses. The path--edge incidence is a sparse matrix that operator $A$ traverses in two directions, by row and column. A single compressed format is contiguous in only one of them, hence would have been efficient for one traversal, but not the other. Therefore, we keep \emph{two flat representations} of the matrix, one per direction; this is a standard choice for coalesced sparse mat-vec in both directions, e.g., \citep{Bell-SpMV}. The edge-to-path representation supports the edge-load reduction: 
\[
 \mu_e = \sum_{p\ni e}o_kx_p,
\] 
and the path-to-edge representation supports the path-wise gradient, for example the linear objective case:
\[
\frac{\partial \c L}{\partial x_p} = o_k\sum_{e\in p}a_e + o_k\sum_{e\in p}\lambda_e.
\] 
This way, when the corresponding kernels run, the index array is read contiguously and coalesced.

\underline{Edge-load reduction: gather vs. scatter}. The edge-load is one of the most expensive operations in a Mirror-Prox iteration\footnote{In fact, it takes more than  $70\%$ of GPU time, as our own experiments show in Appendix~\ref{appendix:additional-results}}. There are two natural GPU designs here. 

(i) Block-per-edge gather (\emph{our choice}): We assign one CUDA block to each edge. The threads in the block process the paths that use that edge, as listed in the edge-to-path representation, and compute the edge load through warp-level reduction and shared memory. The flat edge-to-path vector allows contiguous reads of the path indices. Still, retrieving the $x_p$ values requires gather accesses, which generally are not coalesced. The number of paths can also vary among edges, inducing workload imbalance between blocks.

(ii) Thread-per-path scatter: We assign one thread to each path. The thread reads $x_p$ coalescently and adds its contribution to every edge traversed by the path using \texttt{atomicAdd}. This design balances the work across threads and provides coalesced reads of the path flows.

Although option (ii) appears preferable in principle, realistic networks exhibit skewed path--edge incidence. A typical edge may be traversed by thousands of paths, while central edges may be traversed by more than one hundred thousand.\footnote{For example, instance \texttt{120\_20\_240\_10k} contains 4490 edges and ${\sim}9.8$M paths, and the median (mean) numbers of paths per edge is 5617 (8537). Each edge in the top $1\%$ is traversed by more than 94652 paths, and the busiest edge by 135796 paths.} The scatter implementation, thus, creates severe contention at a small number of memory locations. In extreme cases, a single edge receives $>100k$ concurrent updates through \texttt{atomicAdd}, effectively serializing these operations and leaving much of the device underutilized. Option (i) also exhibits workload imbalance across blocks, but this is less restrictive. For the same instance \texttt{120\_20\_240\_10k}, the ratio between the workloads of the busiest and average blocks is $\sim 15.9\times$, and the GPU scheduler can distribute the $4490$ edge blocks to the available resources. We therefore use option (i), which assigns the accumulation for each edge to a single block and avoids atomic operations. Appendix~\ref{appendix:additional-results} compares numerically the two designs.

\underline{Kernel fusion and scheduling.} Each kernel launch carries a fixed overhead. In addition, splitting the workload across kernels also exchanges intermediate results through global memory, which is costly. We therefore keep the per-iteration work in as few launches as possible, and keep intermediate values on-chip. In particular, our gradient combines a  matrix--vector product term with further per-path and per-edge computations. A library-SpMV pipeline (as in cuPDLP) would compute only the matrix--vector term as a standalone product, writing its result to global memory for a second kernel to read back and finish the gradient. We therefore implement customized kernels ourselves. 
Two further choices follow the same principle. 
First, the $y$ and $\lambda$ updates are fused into a single kernel, and for the same reason we run the $x$-block update and the $y-\lambda$-block update sequentially on a single stream instead of using a two-stream configuration. Within an iteration the only work independent of the dominant edge-load computation and $x$-block is the $y$-$\lambda$ block. From Appendix \ref{appendix:additional-results}, this term accounts for $<\!0.3\%$ of GPU time. The maximum speedup from overlapping it on a second stream is therefore below $0.3\%$, whereas a two-stream configuration adds launch overhead and cross-stream synchronization. We confirm empirically in Appendix \ref{appendix:additional-results} that a two-stream variant yields no speed-up. Second, in the entropic $x$-update, we recompute the unnormalized weight after the block reduction instead of storing it and reading it back. Here, we trade a redundant exponential, which is cheap on the device for a global round-trip.

\underline{Precision matched to GPU.} All computations are performed in FP64 (Double Precision). The A100 sustains $9.7$\,TFLOPS in FP64 against $19.5$\,TFLOPS in FP32, a ratio of about $1{:}2$, much better than the $1$:$32$ to $1$:$64$ ratio typical of consumer GPUs (e.g., $1.3$\,TFLOPS FP64 against $82.6$\,TFLOPS FP32 on the RTX~4090). FP64 thus buys accuracy at modest cost on this hardware. We accept this cost in exchange for the accuracy required by the exponential and normalization steps and to match the optimality gaps reported by a commercial solver. 
Mixed-precision or iterative-refinement variants are promising future directions.

\textbf{Comparison with GPU solvers. } We conclude this subsection with Table~\ref{tab:GPU-design-compare} which compares the co-designs adopted by GPU-MP with those in the GPU-based methods:
\begin{itemize}
    \item cuPDLPx: reported in \citep{lu2025cupdlpx};
    \item LAMP: reported in \citep{burns2026logaveragedmirrorproxfast};
    \item cuRegOT: reported in \citep{qiu2026curegot}
    \item PDMCF, reported in \citep{boyd-gpus-networks};
    \item GATE, reported in \citep{gate2026wan}
    \item FastDOG, reported in \citep{Abbas_2022_CVPR}
\end{itemize}

There are two groups of design choices: the top group in Table~\ref{tab:GPU-design-compare} lists common practices in GPU implementations, while the bottom group includes choices tied to the structure of our problem. We note that GATE has no public implementation, so we mark its rows only where the paper is explicit and leave the rest as a dash. On the other hand, cuRegOT is a second-order method and FastDOG is a combinatorial message-passing method, thus several of their entries differ from ours by construction rather than by inefficiency.

LAMP's method is close to GPU-MP, as it uses log-averaged mirror-prox for entropic optimal transport -- which nevertheless is a substantially different problem from MCND. Indeed, LAMP's mirror step is aligned with our per-commodity flow block; so, whatever LAMP does well on a single simplex, we also implement it for the flow variables, while we also use other problem-specific components. cuPDLPx also matches GPU-MP on many properties. However, it builds its operator on cuSPARSE SpMV and its reductions on cuBLAS/CUB rather than on custom fused kernels; this is a reasonable choice for a general LP solver. The solvers using atomics in their routine include PDMCF (applies the incidence matrix with \texttt{scatter\_add}), FastDOG (takes an atomic minimum over BDD nodes), and cuRegOT (accumulates a column reduction). Three solvers compute a global quantity at every iteration. GATE recomputes an ADMM residual-balancing weight from the primal and dual residual norms. FastDOG evaluates a dual bound each iteration for its stopping test. cuRegOT runs a Wolfe line search and evaluates a candidate objective at each step, both belong to a quasi-Newton method. GPU-MP, cuPDLPx, LAMP and PDMCF, do such reductions periodically, hence the per-iteration update stays largely reduction-free. 

The bottom group in Table~\ref{tab:GPU-design-compare} collects the choices that come from the multicommodity structure. PDMCF keeps the capacity constraint in the primal and enforces it by projecting each edge's flow onto the capacity set. The projection sorts every iteration, and the edge loads are formed by atomic scatter. We instead dualize the capacity constraints, thus have an element-wise update without per-iteration sort, while the edge loads are computed with an atomic-free gather operator. We also use a mixed geometry, which aligns with all blocks of variable, whereas PDMCF, cuPDLPx, and GATE use a single Euclidean geometry.

\subsection{C2: Practical Enhancements} 

\subsubsection{Adaptive dual box}
The approach described in Appendix~\ref{appendix:proofs} provides a valid box $\Lambda_R = \{\lambda : 0 \le \lambda_e \le R_e,\ \forall e\}$ that always ensures contain the optimal $\bm \lambda^*$. However, in practice, the box is often too loose, resulting in inflated $\Theta_\lambda$, tiny $\eta$, and thus slower convergence speed.
A small box gives an excellent step size, but if some $R_e$ falls below the optimal multiplier $\lambda^\star_e$, the corresponding constraint is never enforced and the primal residual hits a floor that no additional iteration can remove.
We therefore propose another heuristic method to estimate a smaller box at the beginning and then adjust it if needed during the running of the algorithm. 

\textbf{Initialize the dual bound.}
We first estimate a principled, data-driven reference scale for $\lambda_e^\star$. We consider the saddle point problem. At a KKT point, the gradient corresponding to $y_e$ vanishes, and the multipliers of the box constraints must satisfy the complementary slackness and dual feasibility.
Let $(x^\star, y^\star, \lambda^\star)$ be a KKT point of the problem. Then, $\forall e \in \c E$,
\begin{equation}
  \lambda_e^\star
  \begin{cases}
    \le b_e/c_e, & \text{if } y_e^\star = 0,\\[2pt]
    = b_e/c_e,   & \text{if } y_e^\star \in (0,1),\\[2pt]
    \ge b_e/c_e, & \text{if } y_e^\star = 1.
  \end{cases}
  \label{eq:three-cases}
\end{equation}
It suggests $b_e/c_e$ as the correct order of magnitude for $\lambda_e^\star$ and, simultaneously, warns us the optimal multiplier can overshoot this value on hot edges.  Hence, we do not fix $R_e \!=\! b_e/c_e$, instead initialize with multiplicative safety margin,
\begin{equation}
  R_e^{(0)} = \kappa_{\mathrm{floor}}\,\frac{b_e}{c_e},
  \label{eq:R-init}
\end{equation}
which keeps $R_e$ on the right scale per edge while leaving room for the cases where $y_e^\star = 1$.

\textbf{Update rule.} Because \eqref{eq:R-init} is only a heuristic margin, a fixed bound may still be too tight on a small number of edges.  Therefore, we update this bound during the running of the algorithm. In particular, we enlarge $R_e$ only on the edges whose multiplier has saturated while the edge is still violated, and we keep the remaining dual bound small so that the geometry stays favourable.

Every $T_{\mathrm{adapt}}$ iterations (after a warm-up $T_{\mathrm{warm}}$), we measure per-edge constraint residual as:
\[
  v_e^t \;=\; \sum_{p \ni e} o_{k(p)} x_p^t \;-\; c_e\, y_e^t, \ \ \ \text{and then update}
\]
\begin{equation}
  R_e^{+} \;=\;
  \begin{cases}
    \kappa_{\uparrow}\, R_e,
      & \text{if } v_e^t > \tau_{\mathrm{feas}}
        \ \text{and}\ \lambda_e^t \ge \rho_b\, R_e
        ,\\[4pt]
    \max\!\big(\kappa_{\downarrow}\, R_e,\ \underline{R}_e\big),
      & \text{if } \lambda_e^t < \rho_s\, R_e,\\[4pt]
    R_e, & \text{otherwise},
  \end{cases} \label{eq:update-dual-box}
\end{equation}
with expansion factor $\kappa_{\uparrow}=2$, binding threshold $\rho_b=0.9$, contraction factor $\kappa_{\downarrow}=0.7$, slack threshold $\rho_s=0.05$, and per-edge floor $\underline{R}_e = \kappa_{\mathrm{floor}}\, b_e/c_e$ with $\kappa_{\mathrm{floor}}=5$. We note that after updating $\bm R$, the mixed setup is also updated and  we restart the algorithm accordingly.

Since the $R$ affects the geometry through the scalar $\|R\|_2^2$, we measure how much a new bound would move the geometry by the relative change \[
  \varepsilon^t \;=\;
    \frac{\big|\,\|R^{+}\|_2^2 - \|R\|_2^2\,\big|}
         {\max\big(\|R\|_2^2,\ \delta\big)} ,
\]
and call the step "geometrically significant" if 
\begin{equation}
    \varepsilon^t \ge \tau_{\mathrm{geom}}. \label{eq:geom-sig}
\end{equation}
Once the radii have stabilized, i.e.\ $\varepsilon^t < \tau_{\mathrm{geom}}$ for $S_\mathrm{freeze}$ consecutive evaluations, we freeze the adaptation. We use $\tau_{\mathrm{geom}}=0.01$ and $S_\mathrm{freeze}=5$.

This scheme provides a significant improvement in terms of $\Vert R \Vert_2$ and hence the step size. For example, the $\Vert R \Vert_2$ goes from 49522.4 to 125.661 on instance "60-10-120-5k", or from 360624 to 92.79 on instance "250-35-500-120k".

We note that, the routine as described above is a heuristic, and it does not guarantee $\bm\lambda^\star \in \Lambda_R$. In principle, it can happen some $R_e$ below $\lambda^\star_e$. 
Though in all our experiments, this case did not occur and the enhancement works well, one can do a simple extension to guarantee inclusion.
After freezing, the expansion test is still evaluated at a low frequency, for example every $10^4$ iterations, and also whenever the stopping criterion is met on the gap but not on feasibility. If some edge passes the test, the adaptation is active again, $R_e$ is enlarged and the algorithm restarts from the current iterate.
Since we have a valid upper bound of $R$, which is described in Remark~\ref{rem:computable-dual-radius}, after finitely many restarts, the box then either contains $\bm\lambda^\star$ or coincides with this valid box.
It is worth noting that the lower bound used in the gap is valid by weak duality, whether or not $\Lambda_R$ contains $\bm\lambda^\star$. Hence every solution returned by the solver is correctly certified by the stopping criterion, even when the box is too small.

\subsubsection{Infrequent step updates}
We introduce the following adaptive step scheme, which is motivated by the practical implementation from \citep{mirror-prox-nemirovski-2004}.
In particular, every $T_\mathrm{step}$ iterations, we test the per-step condition derived from the prox-method's descent inequality, in mixed-norm form 
\[
\eta\Vert A_{t}^\prime - A_t\Vert_{\ast}  \leq \Vert \bm z_{t}^\prime- \bm z_t\Vert
\]
where $\bm z_t$ and $\bm z_{t}^\prime$ are the current and extragradient iterates. When it holds we enlarge the step
\[
\eta = \max{(\min{(M_\text{grow}\eta,M_\text{safe}\frac{\Vert \bm z_{t}^\prime- \bm z_t\Vert}{\Vert A_{t}^\prime - A_t\Vert_{\ast}})},\eta_\text{floor})},
\]
when it fails we shrink the step
\(
\eta = \max{(M_\text{shrink}\eta,\eta_\mathrm{floor})}
\),
and restore the iterate to the last validated checkpoint.
We update the step once every $T_\mathrm{step}$ iterations and keep it fixed in-between, so the global reduction in the GPU implementation is incurred on one iteration out of $T_\mathrm{step}$. In our experiments, $M_\text{grow} = 1.5$, $M_\text{safe} = 0.8$, $M_\text{shrink} = 0.5$.

\subsubsection{Restart}
Mirror-Prox guarantees are stated for the ergodic average, which is accumulated over the entire history. The average retains a long memory of the transient phase, so progress may stall once the iterates reach a substantially better region. We counter this with an adaptive restart to reset the ergodic averaging of the Mirror-Prox iterates.
At each checkpoint we evaluate the scalar merit \[
\epsilon_t = \min \{ \rho(\bar{z}_t),\rho(z_t)\},
\]
\begin{equation}
\text{where } \quad    \rho(\cdot) = \max\{ r_\text{primal}, r_\text{gap}\} \label{eq:rho-kkt}
\end{equation}
are the relative KKT residuals, $\bar{z}_t$ and ${z}_t$ are the average and last iterates, respectively. Let $\epsilon_\text{ref}$ be the merit at the start of the current segment. Once the segment has run for at least $T_{\mathrm{restart}}$ iterations and $\epsilon_t \leq \beta_\mathrm{rs} \epsilon_\text{ref}$, we restart: the better of $\{\bar{z}_t,{z}_t\}$ becomes the new starting point (new "last iterate"), and the averaging accumulators are reset to zero so that the next segment averages only iterates generated from that point. We additionally reset the line-search checkpoint (in case we run this restart schedule together with the adaptive step size) and enlarge the step size by $\times1.5$, which the line search self-corrects if too aggressive.
This is a fixed-ratio ("sufficient-decay") restart in the spirit of \citep{applegate-NEURIPS2021} but lightweight.
In our experiment, $\beta_\mathrm{rs} = 0.7$, $T_{\mathrm{restart}}=1000$.

\vspace{4mm}
\section{Experiment Details \& Additional Results}
\label{appendix:additional-results}

\begin{table}[]
\centering
\scriptsize
\setlength{\tabcolsep}{4pt}
\begin{tabular}{ccc c r r c}
\toprule
$\mathrm{FC}$ & $\mathrm{SC}$ & $\mathrm{DS}$ & $K$ ($\times 10^3$) & $E$ & $P$ & $(F,\tau)$ \\
\midrule
10  & 3  & 16  & 0.1  & 124    & 1,527       & (0.3, 1.3) \\
10  & 3  & 16  & 0.15 & 124    & 2,290       & (4.0, 1.8) \\
25  & 6  & 40  & 0.5  & 468    & 618,029     & (1.0, 1.6) \\
25  & 6  & 40  & 0.8  & 468    & 988,829     & (4.0, 1.8) \\
40  & 5  & 90  & 3.5  & 823    & 1,137,645   & (1.0, 1.6) \\
35  & 8  & 50  & 0.8  & 853    & 7,040,056   & (1.0, 1.6) \\
80  & 15 & 180 & 8    & 3,064  & 8,774,424   & (4.0, 1.8) \\
120 & 20 & 240 & 10   & 4,490  & 9,798,176   & (1.0, 1.6) \\
60  & 10 & 120 & 3    & 1,522  & 10,548,050  & (0.3, 1.3) \\
60  & 10 & 120 & 5    & 1,522  & 17,580,092  & (1.0, 1.6) \\
120 & 20 & 240 & 25   & 4,490  & 24,496,319  & (4.0, 1.8) \\
60  & 10 & 120 & 7    & 1,522  & 24,612,109  & (4.0, 1.8) \\
70  & 15 & 100 & 2    & 2,309  & 25,746,013  & (1.0, 1.6) \\
50  & 10 & 140 & 8    & 1,863  & 32,816,153  & (1.0, 1.6) \\
250 & 35 & 500 & 60   & 12,744 & 58,710,578  & (1.0, 1.6) \\
60  & 10 & 120 & 3    & 1,522  & 64,980,050  & (0.3, 1.3) \\
80  & 16 & 200 & 7    & 3,318  & 80,009,895  & (4.0, 1.8) \\
220 & 30 & 600 & 60   & 12,528 & 83,857,080  & (1.0, 1.6) \\
60  & 10 & 120 & 5    & 1,522  & 108,300,092 & (1.0, 1.6) \\
120 & 20 & 240 & 10   & 4,490  & 111,050,356 & (1.0, 1.6) \\
250 & 35 & 500 & 120  & 12,744 & 117,464,511 & (4.0, 1.8) \\
350 & 45 & 700 & 130  & 21,302 & 126,547,765 & (4.0, 1.8) \\
70  & 10 & 100 & 5    & 1,806  & 144,400,185 & (1.0, 1.6) \\
60  & 10 & 120 & 7    & 1,522  & 151,620,109 & (4.0, 1.8) \\
90  & 18 & 180 & 16   & 3,562  & 209,218,446 & (4.0, 1.8) \\
120 & 20 & 240 & 25   & 4,490  & 277,634,128 & (4.0, 1.8) \\
\bottomrule
\end{tabular}%
\caption{Test instances (sorted by number of paths $P$). Columns give the network dimensions ($\mathrm{FC}, \mathrm{SC}, \mathrm{DS}$), the number of commodities $K$, edges $E$, and eligible paths $P$, and the demand--capacity regime $(F,\tau)$. }
	\label{tab:instances}
\end{table}

\subsection{D1: Dataset Description} 

Middle-mile network design determines how shipments are routed from
fulfillment locations (or, centers), possibly through intermediate
sortation and consolidation facilities, to last-mile delivery stations, while accounting for transportation costs, resource capacities, and delivery-time requirements
\cite{crainic2021network, middle-mile-lara2023scalable}. This is a representative MCND problem where scale is indeed an important concern \cite{middle-mile-sinha2026regionalize}.

For this problem, we created a parametric dataset generator to get a hub-structured topology with clustered facilities (FCs, SCs and DSs) and distance-based connectivity; it assigns per-edge costs based on truck economics and the distance between endpoints, and controls the instance difficulty through two ratios (inspired by \citep{CRAINIC200173}). Each instance includes nodes with two-dimensional coordinates, directed edges with per-unit routing cost $a_e$, per-truck capacity $c_e$, and per-truck installation cost $b_e$, 
and commodities with origin, destination, and flow.

\textbf{Model Parameters.}  We start with a square region of side $L_\mathrm{geo}$ (default $L_\mathrm{geo}\!=\!4000$). In this area, we use a mixture of Gaussians to generate nodes (FCs, SCs, and DSs), where $m$ metropolitan centers are located uniformly in the square, and each node is assigned to a uniformly-random center that is Gaussian-perturbed around it. The dispersion $\sigma$ differs by node class: FC uses $1.5\sigma$, SC uses $1.0\sigma$, and DS uses $0.6\sigma$, with $\sigma\!=\!0.06\,L_\mathrm{geo}$ by default. The networks are:
\begin{itemize}
	\item FC $\to$ SC: Each FC connects to $k_{FS}$ nearest SCs;
	\item SC $\leftrightarrow$ SC: Each SC connects to its $k_{SS}$ nearest SCs in both directions. To ensure connectivity of the SC backbone, we add bidirectional edges between consecutive SCs (sorted by the $x$-coordinate);
	\item SC $\to$ DS: Each DS receives flows from $k_{SD}$ nearest SCs;
	\item FC $\to$ DS: With probability $p_{FD}$, an FC connects directly to its $k_{FD}$ nearest DSs.
\end{itemize}

Per-edge parameters are generated from truck economics and the Euclidean distance $d_e$ between endpoints. Let $\mathrm{type}(e)$ be a linehaul edge (FC$\to$SC, SC$\leftrightarrow$SC, FC$\to$DS) or feeder edge (SC$\to$DS). The edge capacity is set based on its type ($c_e\approx\text{const}_{\mathrm{type}(e)}$), while the installation cost is proportional to the length of the edge plus a fixed installation cost (or, dispatch overhead), $b_e\propto d_e$. The routing cost depends on the amortized cost of moving one commodity unit on a full vehicle $b_e/c_e$ ($a_e\propto b_e/c_e$)
\begin{align}
	c_e &= C_{\mathrm{type}(e)} \cdot (1 + \varepsilon_c),
	& \varepsilon_c \sim \mathcal{N}(0, \sigma_c^2), \\
	b_e &= (\kappa_{\mathrm{type}(e)}\, d_e + \kappa_0) \cdot (1 + \varepsilon_b),
	& \varepsilon_b \sim \mathcal{N}(0, \sigma_b^2), \\
	a_e &= \rho_a \cdot b_e / c_e,
	& \rho_a \in (0, 1],
\end{align}
where $C_\mathrm{type}$, $\kappa_\mathrm{type}$ are the corresponding per-truck capacity and per-kilometer operating cost. 
Defaults are $C_{\mathrm{line}}=2000$, $C_{\mathrm{feed}}=500$ package-equivalents per truck; $\kappa_{\mathrm{line}}=1.4$, $\kappa_{\mathrm{feed}}=1.8$ in price units per kilometer; $\kappa_0=75$; $\rho_a=0.8$; $\sigma_c=0.15$; $\sigma_b=0.10$. These are chosen to match publicly reported orders of magnitude for parcel logistics.

\begin{table*}[t]
\centering
\begin{threeparttable}
\caption{Results for the linear objective, sorted by the number of paths. %
}
\label{tab:results-linear-full}

\scriptsize
\setlength{\tabcolsep}{3.1pt}
\renewcommand{\arraystretch}{1.03}

\begin{tabular}{@{}c r rr rrrrr r@{}}
\toprule
\multicolumn{2}{c}{Instance}
& \multicolumn{2}{c}{cuPDLPx}
& \multicolumn{5}{c}{GPU-MP}
& \multicolumn{1}{c}{Gurobi} \\
\cmidrule(lr){1-2}
\cmidrule(lr){3-4}
\cmidrule(lr){5-9}
\cmidrule(l){10-10}
FC--SC--DS
& \shortstack{Paths\\($P$)}
& \shortstack{Gap\\(\%)}
& \shortstack{Time\\(s)}
& \shortstack{Gap\\(\%)}
& \shortstack{Time\\(s)}
& \shortstack{\# viol.\\edges}
& Viol.
& \shortstack{Avg. viol.\\(\%)}
& \shortstack{Time\\(s)} \\
\midrule

10--3--16
& \num{1527}
& $<10^{-4}$ & \num{0.39}
& \num{6e-4} & \mpbetter{0.15}
& \num{24} & \num{9e-4} & \num{0.02}
& \best{0.01} \\

10--3--16
& \num{2290}
& $<10^{-4}$ & \num{1}
& \num{0.02} & \num{2}
& \num{8} & \num{5e-3} & \num{5e-5}
& \best{0.06} \\

40--5--90
& \num{1137645}
& $<10^{-4}$ & \num{8}
& \num{0.02} & \num{65}
& \num{49} & \num{46} & \num{0.02}
& \best{4} \\

35--8--50
& \num{7040056}
& $<10^{-4}$ & \num{40}
& \num{0.02} & \num{67}
& \num{101} & \num{0.01} & \num{1e-3}
& \best{31} \\

80--15--180
& \num{8774424}
& $<10^{-4}$ & \num{78}
& \num{0.02} & \num{123}
& \num{263} & \num{8} & \num{3e-4}
& \best{41} \\

120--20--240
& \num{9798176}
& $<10^{-4}$ & \num{55}
& \num{0.02} & \mpbetter{47}
& \num{576} & \num{0.06} & \num{5e-4}
& \best{46} \\

60--10--120
& \num{10548050}
& $<10^{-4}$ & \num{84}
& \num{0.03} & \num{98}
& \num{72} & \num{0.8} & \num{2e-4}
& \best{51} \\

60--10--120
& \num{17580092}
& $<10^{-4}$ & \num{182}
& \num{0.01} & \num{243}
& \num{165} & \num{181} & \num{0.02}
& \best{87} \\

120--20--240
& \num{24496319}
& $<10^{-4}$ & \num{292}
& \num{0.02} & \num{327}
& \num{906} & \num{18} & \num{1e-4}
& \best{125} \\

60--10--120
& \num{24612109}
& $<10^{-4}$ & \num{418}
& \num{0.02} & \num{632}
& \num{161} & \num{12} & \num{6e-4}
& \best{127} \\

70--15--100
& \num{25746013}
& $<10^{-4}$ & \num{325}
& \num{0.02} & \mpbetter{177}
& \num{238} & \num{2} & \num{1e-3}
& \best{127} \\

50--10--140
& \num{32816153}
& $<10^{-4}$ & \num{617}
& \num{0.02} & \mpbetter{359}
& \num{206} & \num{6} & \num{4e-4}
& \best{166} \\

250--35--500
& \num{58710578}
& $<10^{-4}$ & \num{367}
& \num{0.01} & \best{136}
& \num{2782} & \num{42} & \num{3e-4}
& \num{312} \\

60--10--120
& \num{64980050}
& $<10^{-4}$ & \num{1362}
& \num{1e-3} & \num{1442}
& \num{56} & \num{63} & \num{0.02}
& \best{361} \\

80--16--200
& \num{80009895}
& \num{2e-4} & \num{1609}
& \num{0.02} & \mpbetter{1587}
& \num{208} & \num{2e-3} & \num{2e-5}
& \best{436} \\

220--30--600
& \num{83857080}
& $<10^{-4}$ & \num{913}
& \num{0.02} & \best{439}
& \num{1823} & \num{0.68} & \num{7e-4}
& \num{494} \\

\addlinespace[2pt]

60--10--120
& \num{108300092}
& \num{3579778} & \num{6181}
& \num{3580821} & \best{2906}
& \num{127} & \num{144} & \num{0.01}
& OOM \\

120--20--240
& \num{111050356}
& \num{7500154} & \num{2144}
& \num{7501546} & \best{695}
& \num{621} & \num{0.96} & \num{2e-3}
& OOM \\

250--35--500
& \num{117464511}
& \num{78608835} & \num{2313}
& \num{78626756} & \best{676}
& \num{4073} & \num{2} & \num{5e-4}
& OOM \\

350--45--700
& \num{126547765}
& \num{81261973} & \num{2139}
& \num{81277868} & \best{1411}
& \num{3142} & \num{0.28} & \num{1e-4}
& OOM \\

\addlinespace[2pt]

70--10--100 %
& \num{144400185}
& -- & OOM
& \num{3942692} & \best{3444}
& \num{169} & \num{2} & \num{2e-4}
& OOM \\

\addlinespace[2pt]

60--10--120
& \num{151620109}
& -- & OOM
& \num{6907227} & \best{6862}
& \num{140} & \num{0.72} & \num{5e-5}
& OOM \\

\addlinespace[2pt]

90--18--180 %
& \num{209218446}
& -- & OOM
& \num{19820425} & \best{4283}
& \num{572} & \num{25} & \num{2e-4}
& OOM \\

\addlinespace[2pt]

120--20--240
& \num{277634128}
& -- & OOM
& -- & OOM
& -- & -- & --
& OOM \\

\bottomrule
\end{tabular}

\begin{tablenotes}[flushleft]
\item[]
Values greater than one are rounded to nearest
integer; sub-unit values are retained. Bold indicates the lowest
runtime in a row. An underlined GPU-MP runtime is lower than
cuPDLPx but not the lowest overall. 
\end{tablenotes}
\end{threeparttable}
\end{table*}

We generate the commodity-related parameters as follows. First, each FC $f$ is assigned a production weight $O_f$ and each DS $d$ an attraction weight $D_d$, drawn i.i.d. from a log-normal distribution. Commodity demand follows the gravity model with the weight of the interaction of an origin--destination (OD) pair $(f,d)$, which is:
\begin{equation}
	T_{fd}\;\propto\;O_f\,D_d\,c_{fd}^{-\theta},
\end{equation}
where $c_{fd}$ is the FC--DS distance and $\theta\in[1,2]$ is a distance-decay exponent. 
Each commodity corresponds to a distinct OD pair. We select $K$ distinct OD pairs by weighted sampling without replacement with weight $T_{fd}$ and assign each commodity a flow that is proportional to its gravity weight:
\begin{equation}
	o_k\;=\;\bar{T}\,\frac{T_{f_k d_k}}
	{\sum_{j\in\mathcal{S}}T_{f_j d_j}},
	\qquad \bar{T}=\bar{f}\,K,
\end{equation}
where $\mathcal{S}$ is the selected set and $\bar{f}$ a target mean flow that fixes the demand scale.

\textbf{Instance Difficulty.} Inspired by \citep{CRAINIC200173}, we use two dimensionless ratios to control the instance difficulty. We first route every commodity $k \in \c K$ along its cheapest path $\mathrm{CP}(k)$ that is calculated based on the routing costs $a_e$ (assuming that there are no capacity limitations) and calculate the edge loads $\mu_e=\sum_{k:\,e\in\mathrm{CP}(k)}o_k$.  Then we select the rest of parameters as explained in the sequel. Table~\ref{tab:instances} summarizes the metadata of our datasets.

\underline{Capacity tightness $\tau$.}
We scale all capacities uniformly so that the most heavily loaded edge has utilization exactly $\tau$:
\begin{equation}
	c_e\;\leftarrow\;c_e\cdot
	\frac{\max_{e'}(\mu_{e'}/c_{e'})}{\tau}.
\end{equation}
Since we consider edge variables $y\in[0,1]$, we use $\tau\in [1,2]$.  

\underline{Fixed-to-routing ratio $F$.} Let $C_\mathrm{route}=\sum_e a_e\mu_e$ and $C_\mathrm{install}=\sum_e b_e\lceil\mu_e/c_e\rceil$ be the routing and installation cost of the auxiliary assignment. We rescale installation costs by $F_{\mathrm{target}}\,C_\mathrm{route}/C_\mathrm{install}$ so that $C_\mathrm{install}/C_\mathrm{route}=F_{\mathrm{target}}$, controlling whether vehicle dispatch is cheap or costly.

\subsection{D2: Experiment Setting}
Recall that all experimental results were obtained using the enhanced version of our algorithm, detailed in Algorithm \ref{alg:mirror-prox-mcnd-full}. For convenience, we use the term 'GPU-MP' to refer to this implemented algorithm.
The software environment includes CUDA 12.5 and Gurobi 12.0.0. 
GPU experiments used one NVIDIA A100 80GB PCIe, together with 8 host cores providing 8000\,MB of RAM each; thus, a GPU run has $144$\,GB of memory across device and host. For the CPU experiments, each task was executed with 40 cores of Intel(R) Xeon(R) Gold 6226R CPU @ 2.90GHz with 4000\,MB per core, i.e., 160\,GB of RAM in total. The CPU memory configuration was chosen to be no less than the combined device and host memory of the GPU node; this ensured that Gurobi is not disadvantaged in terms of memory. 
Finally, we use cuPDLPx v0.1.5, commit {f4dd88d}, the last release implementing "as-is" the algorithm of \citep{lu2025cupdlpx}. Subsequent releases add implementation optimizations.

\begin{table}[]
	\centering
	\begin{threeparttable}
		\caption{Results for quadratic obj., linear constraints. %
        }
		\label{tab:results-quadratic}
		\footnotesize
		\setlength{\tabcolsep}{2.0pt}
		\renewcommand{\arraystretch}{1.08}
		
		\begin{tabular}{@{}c r r r c c@{}}
			
			\toprule[1.1pt]
			
			\multicolumn{2}{c}{\textbf{Instance}}
			& \multicolumn{3}{c}{\textbf{GPU-MP}}
			& \multicolumn{1}{c}{\textbf{Gurobi}} \\
			
			\cmidrule(lr){1-2}
			\cmidrule(lr){3-5}
			\cmidrule(l){6-6}
			
			FC--SC--DS
			& \shortstack{Paths\\($P$)}
			& \shortstack{Gap\\(\%)}
			& \shortstack{Time\\(s)}
			& \shortstack{\# viol. edges\\$/\;$ avg. (\%)}
			& \shortstack{Time \\(s)} \\
			
			\midrule[0.6pt]
			
				10--3--16
				& {1.5k}
				& \num{0.09}
				& \num{0.35}
				& $\num{14}/\num{3e-6}$
				& \yellowcell{0.31} \\
			
			10--3--16
			& {2.3k}
			& \num{0.06}
			& \yellowcell{0.16}
			& $\num{49}/\num{1e-5}$
			& $\num{0.38}$ \\
			
			25--6--40
			& {618k}
			& -- %
			& \num{3.6}
			& $\num{111}/\num{7e-6}$
			& OOM \\
			
			25--6--40
			&  {989k}
			& -- %
			& \num{6.8}
			& $\num{159}/\num{3e-6}$
			& OOM \\
			
			120--20--240
			&  {9.8M}
			& -- %
			& \num{42.8}
			& $\num{2093}/\num{0.07}$
			& OOM \\
			
				60--10--120
				&  {10.5M}
				& -- %
				& \num{74.5}
				& $\num{500}/\num{0.02}$
				& OOM \\
			
			60--10--120
			& {17.6M}
			& -- %
			& \num{150}
			& $\num{563}/\num{8e-7}$
			& OOM \\
			
			120--20--240
			& {24.5M}
			& -- %
			& \num{133}
			& $\num{2426}/\num{0.01}$
			& OOM \\
			
			60--10--120
			& {24.6M}
			& -- %
			& \num{215}
			& $\num{713}/\num{4e-6}$
			& OOM \\
			
			\bottomrule[1.1pt]
			
		\end{tabular}
		
		\begin{tablenotes}[flushleft]
			\item[]
		\end{tablenotes}
		
	\end{threeparttable}
\end{table}

\subsection{D3: Additional experiment results}
\subsubsection{Linear objective}
Table~\ref{tab:results-linear-full} extends Table~\ref{tab:results-linear} of the main paper to a broader set of instances.

\subsubsection{Quadratic objective}
\begin{figure}[t]
    \centering
    \begin{subfigure}[t]{\linewidth}
    \centering
        \includegraphics[width=0.75\linewidth]{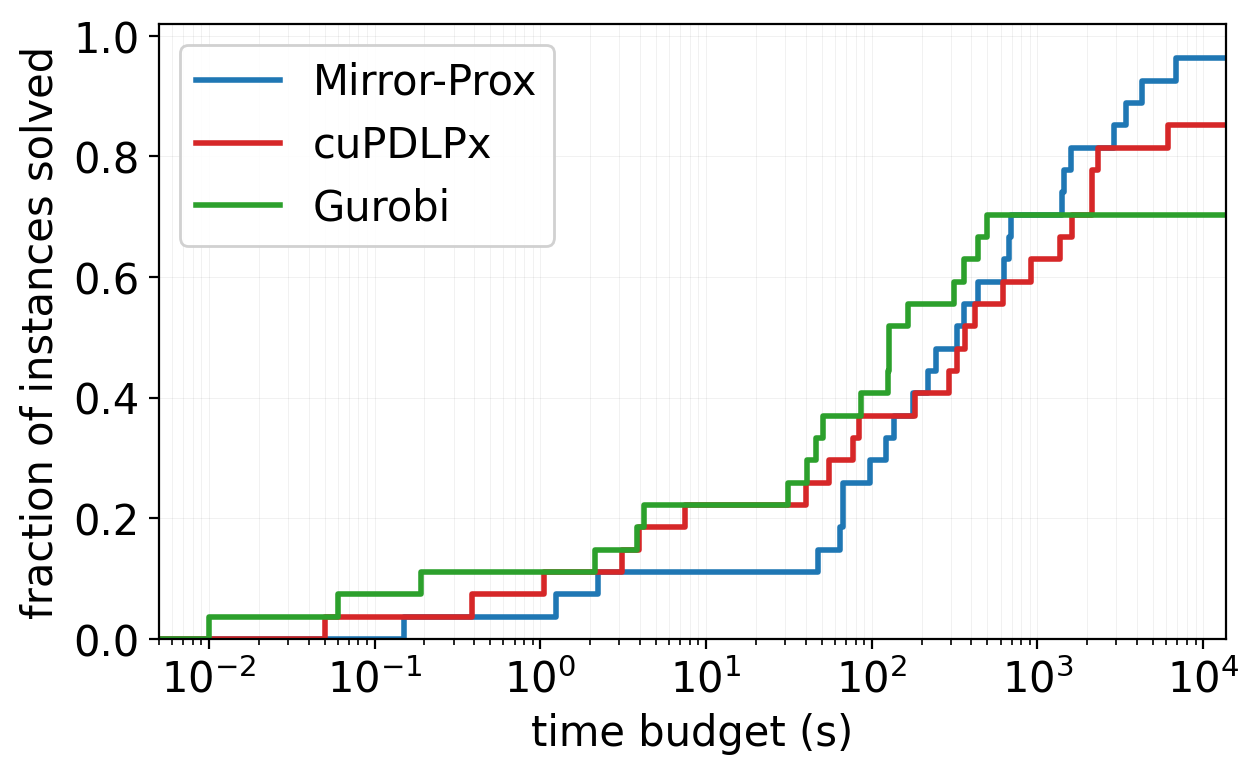}
        \caption{Linear Objective Problems.}\label{fig:kkt-mp-b}
    \end{subfigure}\hfill
    \begin{subfigure}[t]{\linewidth}
    \centering
        \includegraphics[width=0.75\linewidth]{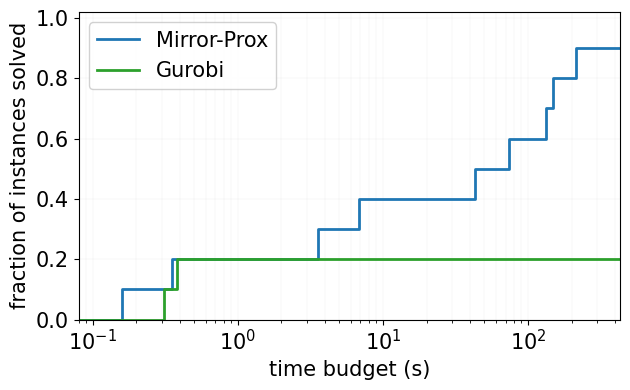}
        \caption{Quadratic Objective Problems.}\label{fig:kkt-cu-b}
    \end{subfigure}
	\caption{Fraction of the test-set instances solved to the target tolerance (see Tab.~\ref{tab:results-linear}) within a wall-clock budget.%
    }
	\label{fig:profile-time}
\end{figure}

As discussed in Appendix~\ref{appendix:additional-subroutines}, to maintain efficiency, the dual function is calculated in a manner that provides only a lower bound rather than exactly. Consequently, we adopt a larger stopping tolerance $5\times10^{-3}$ for our algorithm. 
Gurobi returns the optimum only on several smallest instances and runs OOM on all larger ones (from 618k paths onward), even when we enlarge its memory to 240 GB RAM, since the quadratic objective yields a dense Hessian with memory-intense barrier factorization. GPU-MP never forms a Hessian and evaluates only gradients, with the same kernels as the linear case, hence it can handle very large instances. Consequently, in Table~\ref{tab:results-quadratic}, the optimality gap is available only when Gurobi runs, and we see that GPU-MP stays below $0.1\%$. For the remaining instances we report the solution time and constraint violation. For all instances the average capacity violation is $\!<\!0.07\%$. For example, on the $24.6$M-path instance, GPU-MP achieves violation $10^{-4}\%$ in $215$\,s. The performance profile is shown in Fig.~\ref{fig:profile-time}(b).

\begin{table}
	\centering
	\begin{threeparttable}
           \caption{Results for linear obj., non-linear constr.}
		\label{tab:results-nonlinear-constr}
    \vspace{3pt}
		\footnotesize
		\setlength{\tabcolsep}{2.0pt}
		\renewcommand{\arraystretch}{1.08}
		\centering
		\begin{tabular}{@{}c r r r c c@{}}
			\toprule[1pt]		
			\multicolumn{2}{c}{\textbf{Instance}}
			& \multicolumn{3}{c}{\textbf{GPU-MP}}
			& \multicolumn{1}{c}{\textbf{Gurobi}} \\
			
			\cmidrule(lr){1-2}
			\cmidrule(lr){3-5}
			\cmidrule(l){6-6}
			
			FC--SC--DS
			& \shortstack{Paths\\($P$)}
			& \shortstack{Gap\\(\%)}
			& \shortstack{Time\\(s)}
			& \shortstack{\# viol. edges\\$/\;$ avg. (\%)}
			& \shortstack{Time \\(s)} \\
			
			\midrule[0.6pt]
			
				10--3--16 %
				& {1.5k}
				& \num{0.007}
				& \num{0.26}
				& $\num{22}/\num{4e-4}$
				& \num{0.27} \\

                10--3--16 %
				& {2.3k}
				& \num{0.005}
				& \num{0.49}
				& $\num{29}/\num{1e-4}$
				& \num{0.19} \\

                25--6--40 %
				& {618k}
				& -- %
				& \num{56.5}
				& $\num{22}/\num{1e-4}$
				& {OOM} \\

                120--20--240 %
				& {9.8M}
				& -- %
				& \num{64.7}
				& $\num{423}/\num{5e-3}$
				& {OOM} \\
			
			\bottomrule[1.1pt]
			
		\end{tabular}
		
		\begin{tablenotes}[flushleft]
			\item[]
		\end{tablenotes}
		
	\end{threeparttable}
\end{table}

\subsubsection{Convex nonlinear constraints}
GPU-MP can readily tackle problems with convex nonlinear constraints. Since we already presented examples with quadratic objective w.r.t path variables $x$, here we study a problem with non-linear constraint w.r.t capacity variables $y$. In particular, we define:
\begin{align}
	&\mathbb{P}_1^\mathrm{nl}\!: \
	\min_{x\in \c X, y\in \c Y}  f(x,y)
 \notag \\
	\ \ \text{s.t.}\ \  
	& \sum_{k\in\mathcal{K}} \sum_{p\in\mathcal{P}_k|p\ni e} \!\!o_k x_p \le \frac{2c_e y_e}{1+\sqrt{1+4\beta_c c_ey_e}}, 
	\  \forall e, \label{eq:nonlinear-cons}
\end{align}
where $\beta_c\!\geq \!0$ is a constant parameter. It is easy to see that \eqref{eq:nonlinear-cons} satisfies convexity (RHS is concave in $y_e$), and note also that it can be rewritten as $\mu_e(x)+\beta_c \mu_e(x)^2 \leq c_e y_e,\, \forall e$. %
There are two reasons we selected this constraint for our experiment. First, although it admits an equivalent quadratic form in $x$, we solve its nonlinear-in-$y$ form with GPU-MP to show it can handle smooth nonlinear terms with square roots and fractions, as long as the corresponding nonlinear version of Assumption~\ref{ass:strict-feasibility} holds. Second, we exploit this equivalence and solve the quadratic form on $x$ with Gurobi\footnote{Gurobi could model \eqref{eq:nonlinear-cons} as a general nonlinear constraint; but we use instead the equivalent convex quadratic form so that it can employ its efficient QCP machinery.} to verify the quality of the GPU-MP solution. Since the two solvers use different formulations and this might affect the wall-clock comparison, we focus primarily on GPU-MP.

To solve $\mathbb{P}_1^\mathrm{nl}$, we again dualize the constraints to obtain the saddle point formulation with: $\mathcal{L}(x,y,\lambda) = $
\begin{align*}
    f(x,y)+\sum_{e\in \c E}\lambda_e\Bigg(\!\sum_{k\in\mathcal{K}} \sum_{p\in\mathcal{P}_k|p\ni e}\!\!\!o_kx_p \!-\! \frac{2c_e y_e}{1+\sqrt{1+4\beta_c c_ey_e}}\Bigg)
\end{align*}
Compared to $\mathbb{P}_1$ that has linear constraints, the main changes are related to gradient computations, partial Lipschitz constants, residuals and dual domain calculations, while everything else remains practically the same.

\begin{table}[t]
\centering
\begin{threeparttable}
\caption{Initialization Time of GPU-MP ($\!<\!1.6\%$ of total) %
}
\label{tab:slater-init}
\scriptsize
\setlength{\tabcolsep}{9.1pt}
\renewcommand{\arraystretch}{1.03}
\begin{tabular}{@{}c r rrr r@{}}
\toprule
FC--SC--DS & \shortstack{Paths\\($P$)}
& \shortstack{Init\\(s)} & \shortstack{Solve\\(s)} & \shortstack{Total\\(s)} & \shortstack{Init\\(\%)}\\
\midrule
10--3--16     & \num{1527}      & \num{0.00} & \num{0.15} & \num{0.15} & 0.0  \\
10--3--16     & \num{2290}      & \num{0.02} & \num{2}    & \num{2}    & 1.0  \\
40--5--90     & \num{1137645}   & \num{0.29} & \num{65}   & \num{65}   & 0.44 \\
35--8--50     & \num{7040056}   & \num{0.00} & \num{67}   & \num{67}   & 0.0  \\
80--15--180   & \num{8774424}   & \num{0.00} & \num{123}  & \num{123}  & 0.0  \\
120--20--240  & \num{9798176}   & \num{0.00} & \num{47}   & \num{47}   & 0.0  \\
60--10--120   & \num{10548050}  & \num{0.00} & \num{98}   & \num{98}   & 0.0  \\
60--10--120   & \num{17580092}  & \num{3} & \num{240}  & \num{243}  & 1.1  \\
120--20--240  & \num{24496319}  & \num{4} & \num{323}  & \num{327}  & 1.2  \\
60--10--120   & \num{24612109}  & \num{4} & \num{628}  & \num{632}  & 0.64 \\
70--15--100   & \num{25746013}  & \num{0.00} & \num{177}  & \num{177}  & 0.0  \\
50--10--140   & \num{32816153}  & \num{5} & \num{354}  & \num{359}  & 1.5  \\
250--35--500  & \num{58710578}  & \num{0.00} & \num{136}  & \num{136}  & 0.0  \\
60--10--120   & \num{64980050}  & \num{13} & \num{1429} & \num{1442} & 0.88 \\
80--16--200   & \num{80009895}  & \num{0.00} & \num{1587} & \num{1587} & 0.0  \\
220--30--600  & \num{83857080}  & \num{0.00} & \num{439}  & \num{439}  & 0.0  \\
60--10--120   & \num{108300092} & \num{21} & \num{2885} & \num{2906} & 0.74 \\
120--20--240  & \num{111050356} & \num{0.00} & \num{695}  & \num{695}  & 0.0  \\
250--35--500  & \num{117464511} & \num{0.00} & \num{676}  & \num{676}  & 0.0  \\
350--45--700  & \num{126547765} & \num{22} & \num{1389} & \num{1411} & 1.5  \\
70--10--100  & \num{144400185} & \num{29} & \num{3415} & \num{3444} &  0.84\\
60--10--120   & \num{151620109} & \num{31} & \num{6831} & \num{6862} & 0.45 \\
90--18--180  & \num{209218446} & \num{44} & \num{4239} & \num{4283} & 1.03 \\
120--20--240  & \num{277634128} & \num{56.4} & OOM        & OOM        & --   \\
\bottomrule
\end{tabular}
\begin{tablenotes}[flushleft]
\item[] \emph{Init}: wall-clock to construct the Slater point. If a trivial candidate solution (e.g., shortest-path) is feasible (Stage 1), it is accepted with negligible cost (\emph{Init}$=\num{0.00}$, i.e.\ $\num{0.0}\%$); otherwise we solve $\mathbb P2$  (App.~\ref{appendix:additional-subroutines}).
\emph{Solve}: main GPU-MP iterations. \emph{Total}$=$\emph{Init}$+$\emph{Solve}.
Runtimes $\ge\!1$\,s rounded to integer. 
\end{tablenotes}
\end{threeparttable}
\end{table}

Table~\ref{tab:results-nonlinear-constr} shows that GPU-MP effectively handles the nonlinear constraints, provides high-quality solutions with small optimality gap compared to Gurobi (where applicable), and has tiny violations. The method scales to large instances with solve times within the same order of magnitude as the linear constraints case. In contrast, Gurobi runs OOM while using tractable formulations.

\subsubsection{Wall-clock time to construct the Slater points}
\label{sec:Slater_time}
GPU-MP uses a Slater point to calculate the initial iterate. We build them as described in Appendix~\ref{appendix:additional-subroutines}. Tab.~\ref{tab:slater-init} splits the reported runtime into this initialization and the main solve. 
The trivial candidates are satisfied on 11/24 instances, and even when $\mathbb P_2$ is needed, initialization is $\!<\!1.6\%$ of end-to-end time.

\subsection{D4: Transient Behaviour of GPU-MP \& cuPDLPx }
\paragraph{Metrics and setup.} For Mirror-Prox we record every $200$ iterations the ergodic average $\bar{z}_t$ and the last iterate $z_t$. The wall-clock axis is reconstructed from a separate un-logging run, so that the cost of measurement does not affect the reported times. Because cuPDLPx exposes only its final primal solution, we re-solve the same LP under an increasing sequence of wall-clock budgets. Its iteration is deterministic, hence the vector returned under time-budget $T$ is exactly the iterate the solver holds at $T$. In both cases, the returned vector is mapped back to $(x,y)$ and evaluated by the same functions. In the sequel we analyze in depth two instances, one where GPU-MP is faster than cuPDLPx, with dimension (FC-SC-DS-K) 120-20-240-10000 and $P = 10M$ paths; and one where MP is the slower method, with dimension 60-10-120-7000 and $P = 25M$ paths.

\begin{figure*}[t]
    \centering
    \begin{subfigure}[t]{0.315\linewidth}
        \includegraphics[width=\linewidth]{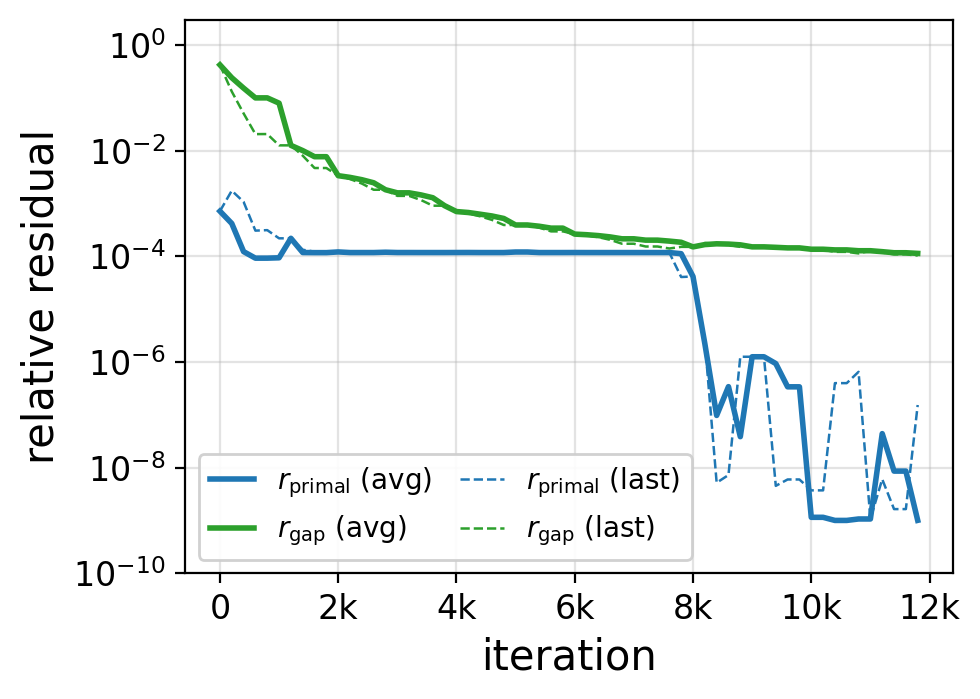}
        \caption{Relative KKT Residuals of GPU-MP.}\label{fig:kkt-mp-b}
    \end{subfigure}\hfill
    \begin{subfigure}[t]{0.315\linewidth}
        \includegraphics[width=\linewidth]{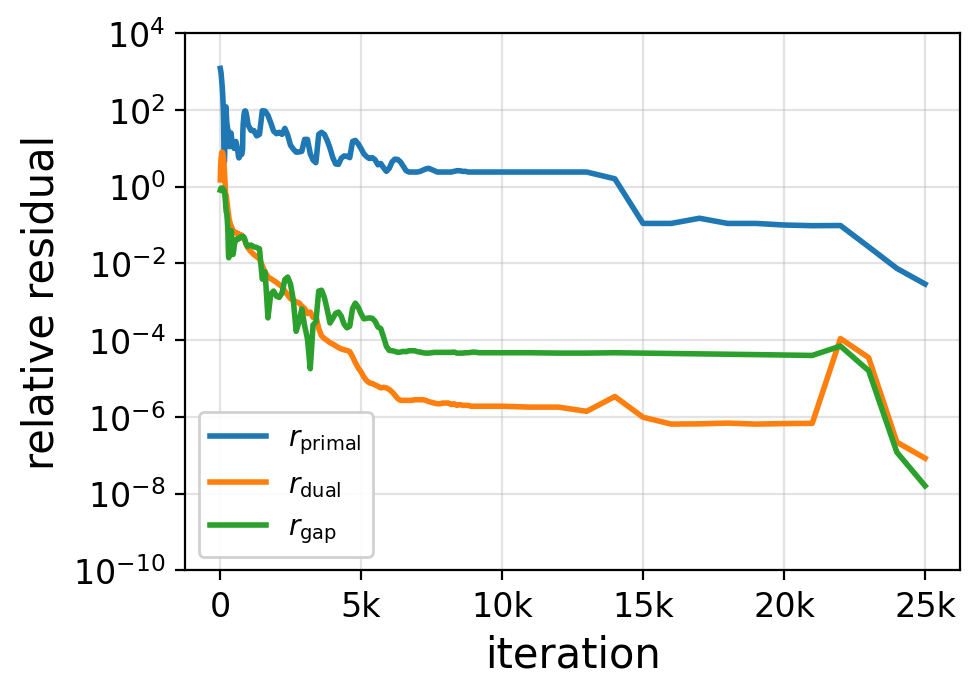}
        \caption{Relative KKT Residuals of cuPDLPx.}\label{fig:kkt-cu-b}
    \end{subfigure}
    \begin{subfigure}[t]{0.33\linewidth}
    \includegraphics[width=\linewidth]{figures/Results/Gap_and_infeasibility_120_20_240_10000.png}
    \caption{Objective gap against total infeasibility. %
    }
    \label{fig:gap_vs_infeasibility}
\end{subfigure}
\begin{subfigure}[tbp]{0.315\linewidth}
    \includegraphics[width=\linewidth]{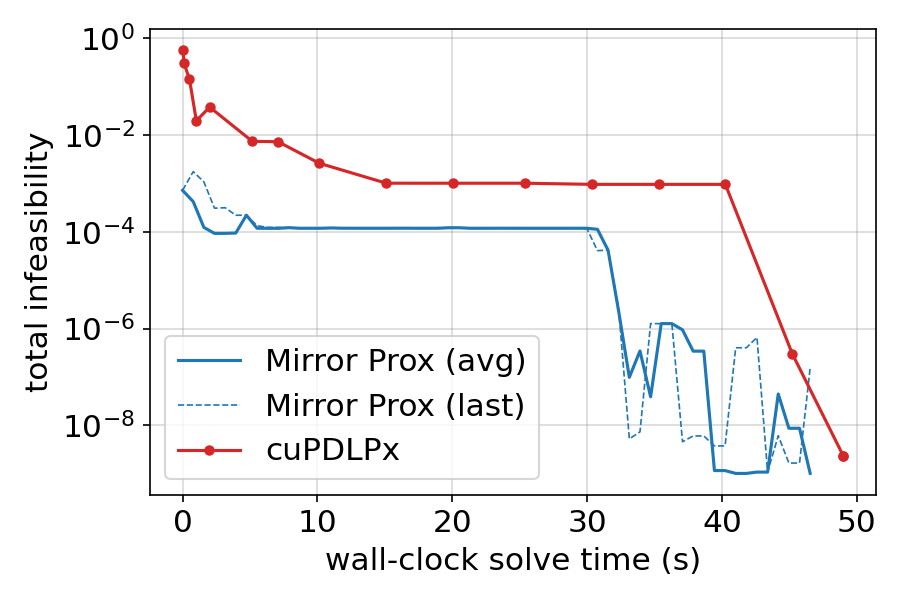}
    \caption{Total infeasibility vs time budget.%
    }
    \label{fig:infeas}
\end{subfigure}
\begin{subfigure}[tbp]{0.315\linewidth}
    \includegraphics[width=\linewidth]{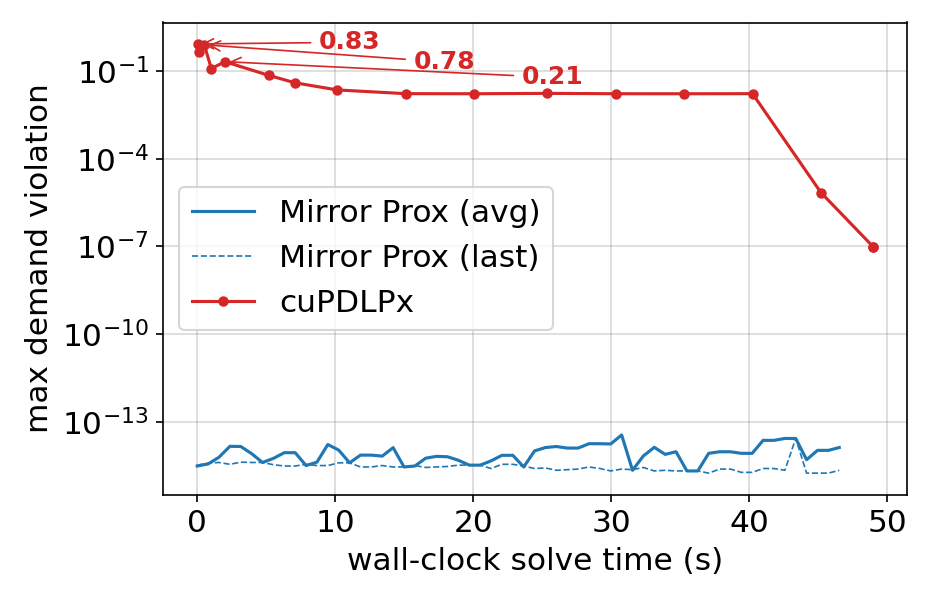}
    \caption{Simplex constraints violation vs time. } %
    \label{fig:demand}
\end{subfigure}
\begin{subfigure}[tbp]{0.33\linewidth}
    \includegraphics[width=\linewidth]{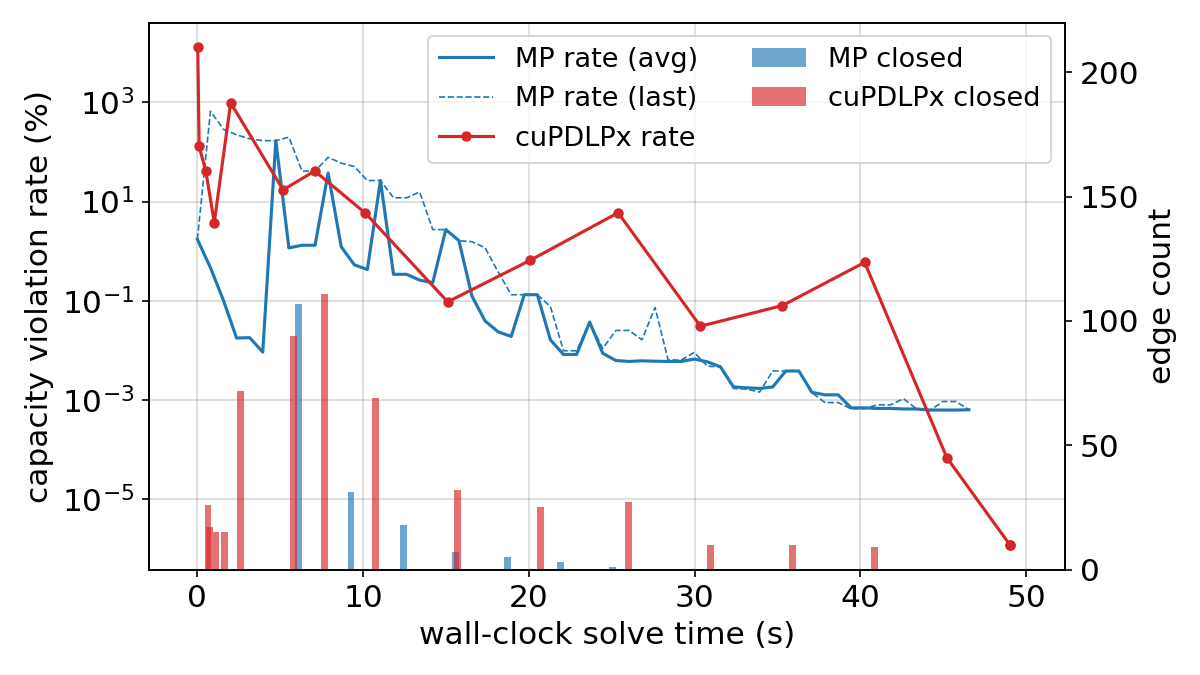}
    \caption{Constraint violation metrics vs time.%
    }
    \label{fig:rate}
\end{subfigure}
\caption{Qualitative Comparison of GPU-MP and cuPDLPx on instance $120$-$20$-$240$ ($P=10$M).%
}
\label{fig:qualitiative-comparison-1}
\end{figure*}

\subsubsection{1. Analysis on Instance FC-SC-DS-K: 120-20-240-10k}

\underline{Optimality-condition residuals.} Figures~\ref{fig:kkt-mp-b} and \ref{fig:kkt-cu-b} plot the three relative KKT residuals against the iteration count for both GPU-MP and cuPDLPx. The residuals differ between the two solvers (e.g., the primal residual of GPU-MP measures only the capacity constraints, since the entropic update satisfies the simplex constraints by construction, whereas the primal residual of cuPDLPx also includes the simplex constraints), so we compare the \emph{shape} of convergence, rather than the absolute residual values. 
We observe that the solvers spend their time budget differently. For Mirror-Prox, the primal (capacity) residual is already small from the early iterations, and fluctuates around $10^{-4}$ before dropping by five orders of magnitude when the ergodic average is restarted ($T\!=\!8000$). The duality gap decreases from order one. The pattern is inverted for cuPDLPx: the relative duality gap and dual residual fall below $10^{-4}$ within a few thousand iterations, whereas the relative primal residual remains high at $10^0-10^1$ before it is eventually reduced at $T=15k$. In other words, cuPDLPx closes the duality gap early and works to achieve primal feasibility. This observation is consistent in all our test instances.

\underline{Solution quality.} Fig.~\ref{fig:gap_vs_infeasibility} plots the objective gap (accuracy) against the total infeasibility of the solution provided by GPU-MP and cuPDLPx whenever they are stopped at the given time-budget (lower-left corner is ideal). We stress that the endpoints reflect the stopping criteria, not the accuracy limits. Across the whole range of gaps that its run spans, GPU-MP offers the more feasible iterate at matched accuracy. In particular, at a $1\%$ objective gap, its curve lies roughly two orders of magnitude below that of cuPDLPx, i.e., at comparable objective quality the MP iterate is substantially closer to being feasible.

\underline{Constraint violations.} We evaluate infeasibility for an iterate $(x,y)$ by reporting separately the two constraint families. The simplex residual $\max_{k \in \c K} |\sum_{p \in \c P_k}x_p -1|$ measures how much of each commodity's demand is actually routed. The capacity residual is defined as $v_e^+ = [\sum_{p \ni e}o_kx_p-c_ey_e]_+$. And we also report the overload rate relative to installed capacity $v_e^+/(c_e y_e)$, averaged over all violated edges with installed capacity; the number of overloaded edges; and the subset of these that are closed (flow is carried on an edge without capacity). A single normalized total infeasibility metric is calculated as:
\[
  \mathcal{I}(x,y)=\frac{\big\|\big(\textstyle\sum_{p\in\mathcal{P}_k}x_p-1\big)_{k}\big\|_2}{1+\sqrt{K}} +\frac{ \big\|(v_e^+)_{e}\big\|_2}{1+\|(c_e)_e\|_2},
\]

As shown in Fig.~\ref{fig:infeas}, the total infeasibility of MP is about $7\times\!10^{-4}$ after its very first ergodic average and decreases to $10^{-9}$. cuPDLPx instead starts at near $0.5$, and needs roughly $80\%$ of its runtime to reach a comparable level. In order to understand this finding, we turn our attention to Figures~\ref{fig:demand} and~\ref{fig:rate}. The demand residual of Mirror-Prox does not exceed $10^{-14}$. This is rather expected as the entropic map projects the routing decisions onto the product of simplices at every iteration, so each commodity is always fully routed. In contrast, cuPDLPx satisfies this constraint only approximately along its execution, with a residual of 0.83 at 0.2 sec; that is, some commodity receives barely 20\% of its demand. For roughly 80\% of the cuPDLPx's run, the max demand violation remains above $10^{-2}$. Regarding the capacity constraints, Figure~\ref{fig:rate}, both methods have a phase in which flow is carried on closed edges, but these stage differ in duration. While Mirror-Prox reaches early the stage where its violations are overloads of installed capacity, cuPDLPx carries flow on as many as $114$ closed edges at intermediate budgets and only opens every used edge in its late phase. In terms of overload rates, which are calculated only on opened edges, cuPDLPx yields more violations compared to MP.

\begin{figure*}[t]
    \centering
    \begin{subfigure}[t]{0.315\linewidth}
        \includegraphics[width=\linewidth]{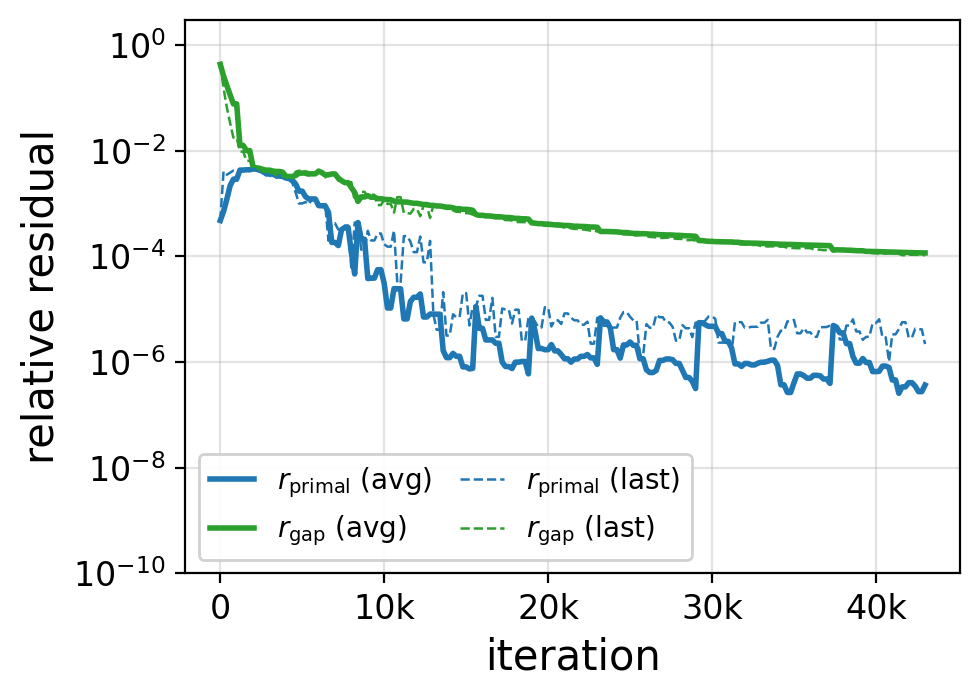}
        \caption{Relative KKT Residuals of GPU-MP.}\label{fig:kkt-mp-b-2}
    \end{subfigure}\hfill
    \begin{subfigure}[t]{0.315\linewidth}
        \includegraphics[width=\linewidth]{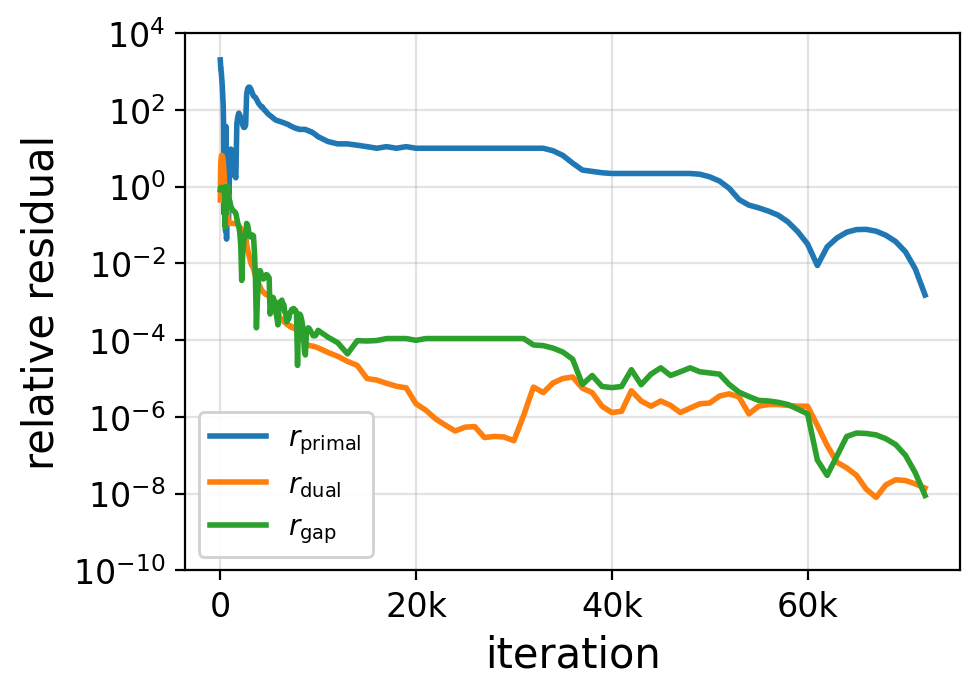}
        \caption{Relative KKT Residuals of cuPDLPx.}\label{fig:kkt-cu-b-2}
    \end{subfigure}
    \begin{subfigure}[t]{0.33\linewidth}
    \includegraphics[width=\linewidth]{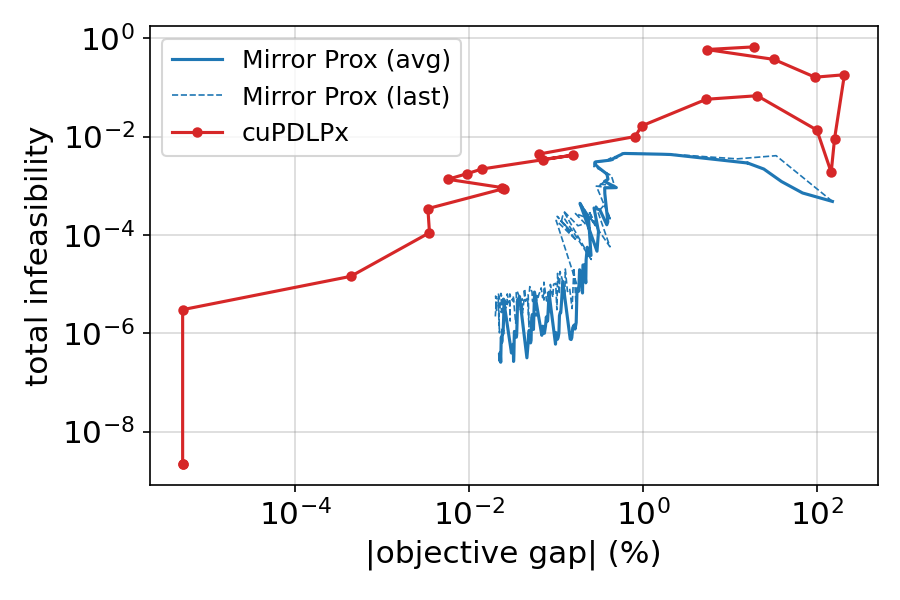}
    \caption{Objective gap against total infeasibility.}
    \label{fig:gap_vs_infeasibility-2}
\end{subfigure}
\begin{subfigure}[tbp]{0.315\linewidth}
    \includegraphics[width=\linewidth]{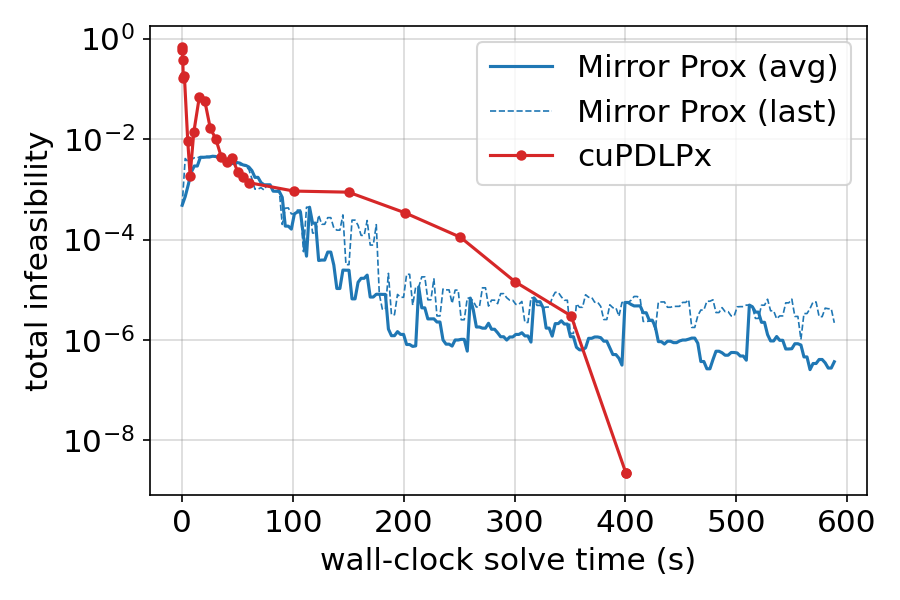}
    \caption{Total infeasibility vs time budget.}
    \label{fig:infeas-2}
\end{subfigure}
\begin{subfigure}[tbp]{0.315\linewidth}
    \includegraphics[width=\linewidth]{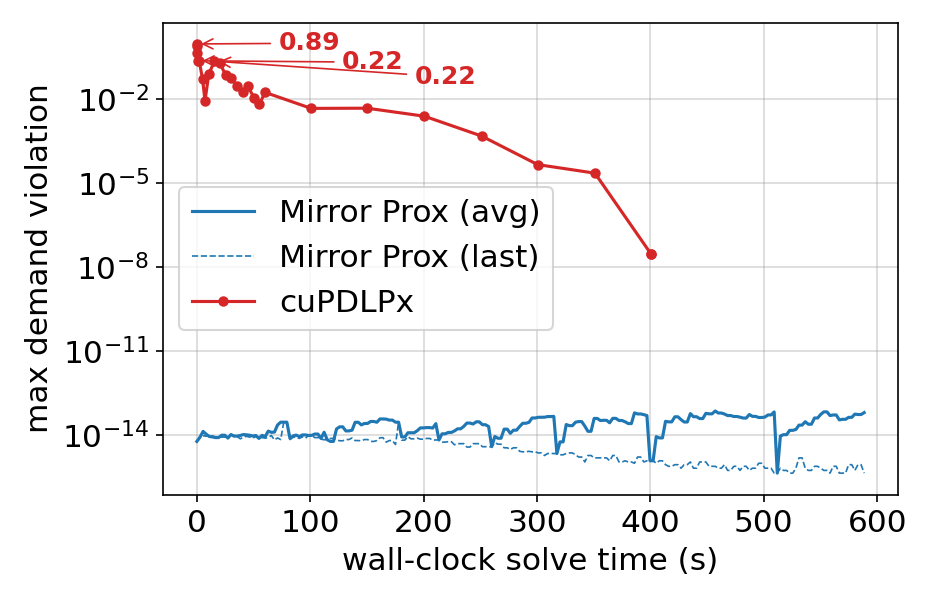}
    \caption{Simplex constraints violation vs time. } 
    \label{fig:demand-2}
\end{subfigure}
\begin{subfigure}[tbp]{0.33\linewidth}
    \includegraphics[width=\linewidth]{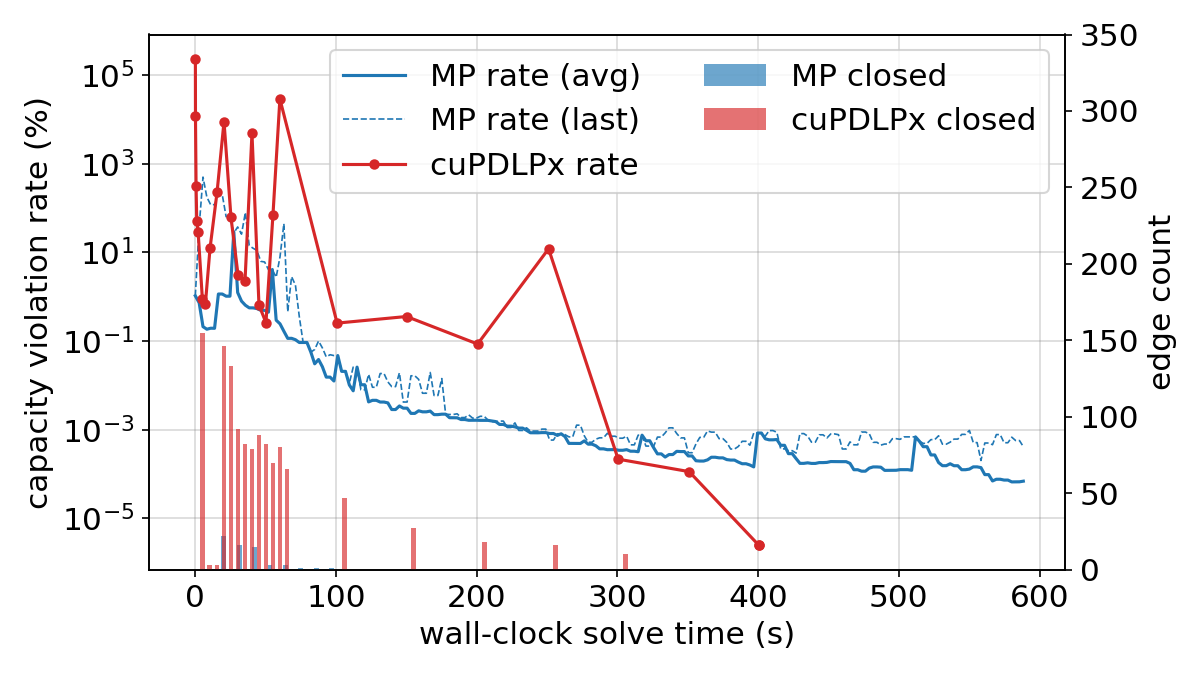}
    \caption{Constraint violation metrics vs time.}
    \label{fig:rate-2}
\end{subfigure}
\caption{Qualitative Comparison of GPU-MP and cuPDLPx on instance $60$-$10$-$120-7k$ ($P=25$M).%
}
\label{fig:qualitiative-comparison-2}
\end{figure*}

\subsubsection{2. Analysis on Instance FC-SC-DS-K: 60-10-120-7k}

For this instance, GPU-MP is about $1.5\times$ slower than cuPDLPx (Tab.~\ref{tab:results-linear-full}). Figure \ref{fig:qualitiative-comparison-2} paints the same qualitative picture as our previous experiment. Indeed, GPU-MP keeps the total infeasibility orders of magnitude below cuPDLPx at matched objective gap; whereas cuPDLPx under-routes demand for the majority of its execution, before becoming feasible at a late stage. Put differently, despite the fact that MP is not overall faster for this instance, the quality of an early-stopped runtime is likely to outperform that of cuPDLPx.

\subsubsection{Results at a common target}
The main comparison in Table~\ref{tab:results-linear} and Table~\ref{tab:results-linear-full} used the same stopping rule with the same tolerance target $10^{-4}$ for both GPU methods.
To compare the performance of these two methods in more detail, we evaluate the solution quality of both methods at common accuracy targets in Table~\ref{tab:common-accuracy}. 
The "Gap" column reports the relative objective gap with respect to the Gurobi optimum, while the "Viol." column is the normalized total infeasibility $I(x,y)$, and the "Time" is the runtime in seconds.
The left block gives the first time each method reaches a gap $\le g$, together with its violation at that point, while the right block is the first time each method reaches a violation $\le v$, together with its gap at that point. 
We note that these values are evaluated by the same routine on the solutions returned by each method, and they differ from the stopping residuals that each solver monitors during its run.
GPU-MP is sampled every 1\,000 iterations and cuPDLPx is sampled by a time-limit sweep. Because of this resolution, we mark a runtime in bold only when it is more than 10\% faster.

The left part shows that cuPDLPx reaches the gap target first in nine of the fifteen cases, but its violation at that point is 4 to 600 times larger than the violation of GPU-MP at the same gap.
In the remaining cases, GPU-MP reaches the gap first and also with a lower violation.
In contrast, the right part shows that while GPU-MP satisfies the constraint violation condition fast, the gap is larger than that of cuPDLPx by a few orders of magnitude.

Table~\ref{tab:common-accuracy-joint} reports the time each method needs to meet both targets violation $\le v$ and gap $\le g$ at once. For the gap targets $10^{-2}$ and $\!10^{-3}$, GPU-MP is faster in 28 of the 30 cases, with speed-ups between 1.1 and 12.1. This observation is consistent with Table~\ref{tab:common-accuracy} and Figure~\ref{fig:qualitiative-comparison-1}-\ref{fig:qualitiative-comparison-2} that the GPU-MP iterates stay close to feasibility throughout the run, whereas cuPDLPx  needs most of its runtime to reach a low violation.
At the tightest gap, $10^{-4}$, the outcome depends on the instance. For example, GPU-MP remains faster on 70--15--100--2k for every violation target, by a factor of up to 2.9, and 50--10--140--8k, whereas cuPDLPx is faster on 80--15--180--8k and 60--10--120--7k.

\begin{table*}[t]
\centering
\begin{threeparttable}
\caption{\textbf{GPU-MP vs.\ cuPDLPx at common accuracy targets.}
}
\label{tab:common-accuracy}
\footnotesize
\setlength{\tabcolsep}{3pt}
\begin{tabular}{@{}llrrrrlrrrr@{}}
\toprule
 & \multicolumn{5}{c}{Common gap} & \multicolumn{5}{c}{Common violation} \\
\cmidrule(lr){2-6}\cmidrule(l){7-11}
 & & \multicolumn{2}{c}{GPU-MP} & \multicolumn{2}{c}{cuPDLPx} & & \multicolumn{2}{c}{GPU-MP} & \multicolumn{2}{c}{cuPDLPx} \\
\cmidrule(lr){3-4}\cmidrule(lr){5-6}\cmidrule(lr){8-9}\cmidrule(l){10-11}
Instance & $g$ & Time & Viol. & Time & Viol. & $v$ & Time & Gap & Time & Gap \\
\midrule
80--15--180--8k & $10^{-2}$ & 16.8 & $8.0\!\times\!10^{-4}$ & \textbf{12.7} & $3.1\!\times\!10^{-3}$ & $10^{-3}$ & \textbf{0.1} & $2.5$ & 20.4 & $9.1\!\times\!10^{-5}$ \\
($P$ = 8.77M) & $10^{-3}$ & 56.8 & $4.4\!\times\!10^{-5}$ & \textbf{12.7} & $3.1\!\times\!10^{-3}$ & $10^{-4}$ & \textbf{26.8} & $4.6\!\times\!10^{-3}$ & 64.3 & $<\!10^{-5}$ \\
 & $10^{-4}$ & 164.6 & $<\!10^{-5}$ & \textbf{20.4} & $9.3\!\times\!10^{-4}$ & $10^{-5}$ & \textbf{36.8} & $3.4\!\times\!10^{-3}$ & 68.1 & $<\!10^{-5}$ \\
\addlinespace
120--20--240--10k & $10^{-2}$ & \textbf{8.0} & $1.2\!\times\!10^{-4}$ & 10.4 & $1.2\!\times\!10^{-2}$ & $10^{-3}$ & \textbf{0.1} & $1.5$ & 32.8 & $7.5\!\times\!10^{-5}$ \\
($P$ = 9.80M) & $10^{-3}$ & 19.8 & $1.2\!\times\!10^{-4}$ & \textbf{15.4} & $2.7\!\times\!10^{-3}$ & $10^{-4}$ & \textbf{4.0} & $1.7\!\times\!10^{-1}$ & 49.9 & $<\!10^{-5}$ \\
 & $10^{-4}$ & 51.3 & $5.3\!\times\!10^{-5}$ & \textbf{17.9} & $1.1\!\times\!10^{-3}$ & $10^{-5}$ & \textbf{35.5} & $3.0\!\times\!10^{-4}$ & 49.9 & $<\!10^{-5}$ \\
\addlinespace
60--10--120--7k & $10^{-2}$ & \textbf{31.6} & $4.5\!\times\!10^{-3}$ & 57.3 & $3.4\!\times\!10^{-3}$ & $10^{-3}$ & \textbf{4.1} & $1.5$ & 117.7 & $2.3\!\times\!10^{-4}$ \\
($P$ = 24.6M) & $10^{-3}$ & 223.8 & $1.4\!\times\!10^{-5}$ & \textbf{57.3} & $3.4\!\times\!10^{-3}$ & $10^{-4}$ & \textbf{141.5} & $2.0\!\times\!10^{-3}$ & 300.0 & $1.4\!\times\!10^{-5}$ \\
 & $10^{-4}$ & 909.6 & $<\!10^{-5}$ & \textbf{78.2} & $1.3\!\times\!10^{-3}$ & $10^{-5}$ & \textbf{182.6} & $1.5\!\times\!10^{-3}$ & 339.6 & $<\!10^{-5}$ \\
\addlinespace
70--15--100--2k & $10^{-2}$ & \textbf{27.4} & $7.8\!\times\!10^{-4}$ & 67.7 & $7.1\!\times\!10^{-3}$ & $10^{-3}$ & \textbf{0.1} & $2.3$ & 235.4 & $2.5\!\times\!10^{-5}$ \\
($P$ = 25.7M) & $10^{-3}$ & \textbf{68.3} & $5.3\!\times\!10^{-4}$ & 83.7 & $3.3\!\times\!10^{-3}$ & $10^{-4}$ & \textbf{151.2} & $2.9\!\times\!10^{-4}$ & 310.9 & $1.1\!\times\!10^{-5}$ \\
 & $10^{-4}$ & \textbf{82.1} & $5.7\!\times\!10^{-4}$ & 235.4 & $1.2\!\times\!10^{-4}$ & $10^{-5}$ & \textbf{179.1} & $2.2\!\times\!10^{-4}$ & 325.6 & $<\!10^{-5}$ \\
\addlinespace
50--10--140--8k & $10^{-2}$ & \textbf{39.0} & $1.4\!\times\!10^{-4}$ & 82.2 & $4.4\!\times\!10^{-3}$ & $10^{-3}$ & \textbf{5.1} & $1.7$ & 34.6 & $1.2$ \\
($P$ = 32.8M) & $10^{-3}$ & 157.8 & $<\!10^{-5}$ & \textbf{141.4} & $3.8\!\times\!10^{-3}$ & $10^{-4}$ & \textbf{22.1} & $1.2\!\times\!10^{-1}$ & 230.7 & $<\!10^{-5}$ \\
  & $10^{-4}$ & 467.1 & $4.1\!\times\!10^{-5}$ & \textbf{202.0} & $2.1\!\times\!10^{-4}$ & $10^{-5}$ & \textbf{55.9} & $7.1\!\times\!10^{-3}$ & 678.0 & $<\!10^{-5}$ \\
\bottomrule
\end{tabular}
\end{threeparttable}
\end{table*}

\begin{table}[t]
\centering
\caption{Time (s) to reach both targets.}
\label{tab:common-accuracy-joint}
\scriptsize
\setlength{\tabcolsep}{3pt}
\begin{tabular}{@{}llrrrrrr@{}}
\toprule
 & & \multicolumn{2}{c}{$v=10^{-3}$} & \multicolumn{2}{c}{$v=10^{-4}$} & \multicolumn{2}{c}{$v=10^{-5}$} \\
\cmidrule(lr){3-4}\cmidrule(lr){5-6}\cmidrule(l){7-8}
Instance & $g$ & MP & cuPDLPx & MP & cuPDLPx & MP & cuPDLPx \\
\midrule
80--15--180--8k & $10^{-2}$ & \textbf{16.8} & 20.4 & \textbf{26.8} & 64.3 & \textbf{36.8} & 68.1 \\
($P$ = 8.77M) & $10^{-3}$ & 56.8 & \textbf{20.4} & \textbf{56.8} & 64.3 & 63.4 & 68.1 \\
 & $10^{-4}$ & 164.6 & \textbf{20.4} & 164.6 & \textbf{64.3} & 164.6 & \textbf{68.1} \\
\addlinespace
120--20--240--10k & $10^{-2}$ & \textbf{8.0} & 32.8 & \textbf{31.6} & 49.9 & \textbf{35.5} & 49.9 \\
($P$ = 9.80M) & $10^{-3}$ & \textbf{19.8} & 32.8 & \textbf{31.6} & 49.9 & \textbf{35.5} & 49.9 \\
 & $10^{-4}$ & 51.3 & \textbf{32.8} & 51.3 & 49.9 & 67.0 & \textbf{49.9} \\
\addlinespace
60--10--120--7k & $10^{-2}$ & \textbf{86.6} & 117.7 & \textbf{141.5} & 300.0 & \textbf{182.6} & 339.6 \\
($P$ = 24.6M) & $10^{-3}$ & 223.8 & \textbf{117.7} & \textbf{223.8} & 300.0 & \textbf{237.8} & 339.6 \\
 & $10^{-4}$ & 909.6 & \textbf{218.2} & 909.6 & \textbf{300.0} & 909.6 & \textbf{339.6} \\
\addlinespace
70--15--100--2k & $10^{-2}$ & \textbf{27.4} & 235.4 & \textbf{151.2} & 310.9 & \textbf{179.1} & 325.6 \\
($P$ = 25.7M) & $10^{-3}$ & \textbf{68.3} & 235.4 & \textbf{151.2} & 310.9 & \textbf{179.1} & 325.6 \\
 & $10^{-4}$ & \textbf{82.1} & 235.4 & \textbf{179.1} & 310.9 & \textbf{262.1} & 325.6 \\
\addlinespace
50--10--140--8k & $10^{-2}$ & \textbf{39.0} & 202.0 & \textbf{55.9} & 230.7 & \textbf{55.9} & 678.0 \\
($P$ = 32.8M) & $10^{-3}$ & \textbf{157.8} & 202.0 & \textbf{157.8} & 230.7 & \textbf{157.8} & 678.0 \\
  & $10^{-4}$ & 467.1 & \textbf{202.0} & 467.1 & \textbf{230.7} & \textbf{518.5} & 678.0 \\
\bottomrule
\end{tabular}
\end{table}

\subsection{D5: Scalability \& Convergence Experiments}%

\textbf{The impact of instance size on iterations.} Table \ref{tab:iteration-comparison} complements the respective Table \ref{tab:iteration-comparison-main} in the main paper by providing the number of iterations until convergence for GPU-MP, for an expanded list of instances. As expected, the actual number of iterations depends on various instance parameters, mainly the path count, but also the number of edges and commodities, and is also affected by the quality (or, difficulty) of the instance. Still, we see that GPU-MP does not exhibit an exploding number of iterations, unlike cuPDLPx which is clearly more heavily affected by the instance size. 

\begin{table}[]
\centering
\caption{Iteration counts and avg runtime (msec) for instances with different number of edges $E$, commodities $K$, paths $P$.%
}
\label{tab:iteration-comparison}
\scriptsize
\setlength{\tabcolsep}{2.2pt}
\renewcommand{\arraystretch}{0.95}
\begin{tabular}{@{}lrrrr@{}}
\toprule
& \multicolumn{2}{c}{cuPDLPx}
& \multicolumn{2}{c}{GPU-MP} \\
\cmidrule(lr){2-3}
\cmidrule(l){4-5}
\multicolumn{1}{c}{Instance $(E,K,P)$}
& \multicolumn{1}{c}{Iterations $(\times 10^3)$}
& \multicolumn{1}{c}{ms/iter.}
& \multicolumn{1}{c}{Iterations $(\times 10^3)$}
& \multicolumn{1}{c}{ms/iter.} \\
\midrule
$(124,100,1.53\mathrm{k})$
    & 1.4   & 0.047 & 4   & 0.038 \\
$(124,150,2.29\mathrm{k})$
    & 2.5   & 0.042 & 56  & 0.039 \\

$(823,3.5\mathrm{k},1.14\mathrm{M})$
    & 23.8  & 0.24  & 44  & 1.47 \\
$(853,800,7.04\mathrm{M})$
    & 21.6  & 1.63  & 14  & 4.79 \\
$(3\,064,8\mathrm{k},8.77\mathrm{M})$
    & 43.4  & 1.69  & 37  & 3.32 \\
$(4\,490,10\mathrm{k},9.80\mathrm{M})$
    & 25.6  & 1.91  & 12  & 3.96 \\
$(1\,522,3\mathrm{k},10.5\mathrm{M})$
    & 32.6  & 2.31  & 18  & 5.42 \\
$(1\,522,5\mathrm{k},17.6\mathrm{M})$
    & 43.6  & 3.92  & 25  & 9.61 \\
$(4\,490,25\mathrm{k},24.5\mathrm{M})$
    & 55.8  & 4.98  & 26  & 12.4 \\
$(1\,522,7\mathrm{k},24.6\mathrm{M})$
    & 72.8  & 5.52  & 46  & 13.6 \\
$(2\,309,2\mathrm{k},25.7\mathrm{M})$
    & 53.8  & 5.74  & 13  & 13.6 \\
$(1\,863,8\mathrm{k},32.8\mathrm{M})$
    & 81.6  & 7.30  & 21  & 16.9 \\
$(12\,744,60\mathrm{k},58.7\mathrm{M})$
    & 27.2  & 12.3  & 5   & 27.2 \\
$(1\,522,3\mathrm{k},65.0\mathrm{M})$
    & 83.8  & 15.9  & 31  & 46.1 \\
$(3\,318,7\mathrm{k},80.0\mathrm{M})$
    & 85.2  & 18.3  & 35  & 45.3 \\
$(12\,528,60\mathrm{k},83.9\mathrm{M})$
    & 48.6  & 17.7  & 11  & 39.9 \\
$(1\,522,5\mathrm{k},108\mathrm{M})$
    & 232.2 & 26.3  & 38  & 75.9 \\
$(4\,490,10\mathrm{k},111\mathrm{M})$
    & 80.6  & 25.7  & 11  & 63.2 \\
$(12\,744,120\mathrm{k},117\mathrm{M})$
    & 89.8  & 24.9  & 12  & 56.3 \\
$(21\,302,130\mathrm{k},127\mathrm{M})$
    & 77.2  & 26.9  & 20  & 69.4 \\
\midrule
$(1\,806,5\mathrm{k},144\mathrm{M})$
    & \multicolumn{2}{c}{OOM}
    & 33 & 103 \\
$(1\,522,7\mathrm{k},152\mathrm{M})$
    & \multicolumn{2}{c}{OOM}
    & 63 & 108 \\
$(3\,562,16\mathrm{k},209\mathrm{M})$
    & \multicolumn{2}{c}{OOM}
    & 32 & 132 \\
$(4\,490,25\mathrm{k},278\mathrm{M})$
    & \multicolumn{2}{c}{OOM}
    & \multicolumn{2}{c}{OOM} \\
\bottomrule
\end{tabular}
\end{table}

\textbf{Where the time goes.} Table~\ref{tab:kernels} reports a per-kernel breakdown obtained with Nsight Systems on two instances. The profile is extremely unbalanced, computing the edge loads $\sum_{p \ni e} o_k x_p$ accounts for more than $70\%$ of GPU time on both instances. The other considerable time comes from the gradient of $x$ ($13$--$16\%$) and the entropic update ($8$--$9\%$), whereas the entire $y$--$\lambda$ block costs less than $0.3\%$. From that, it is important to choose the design for edge-load kernel.

\begin{figure*}[t]
    \centering
    \begin{subfigure}[t]{0.48\linewidth}
        \centering
        \includegraphics[width=\linewidth]{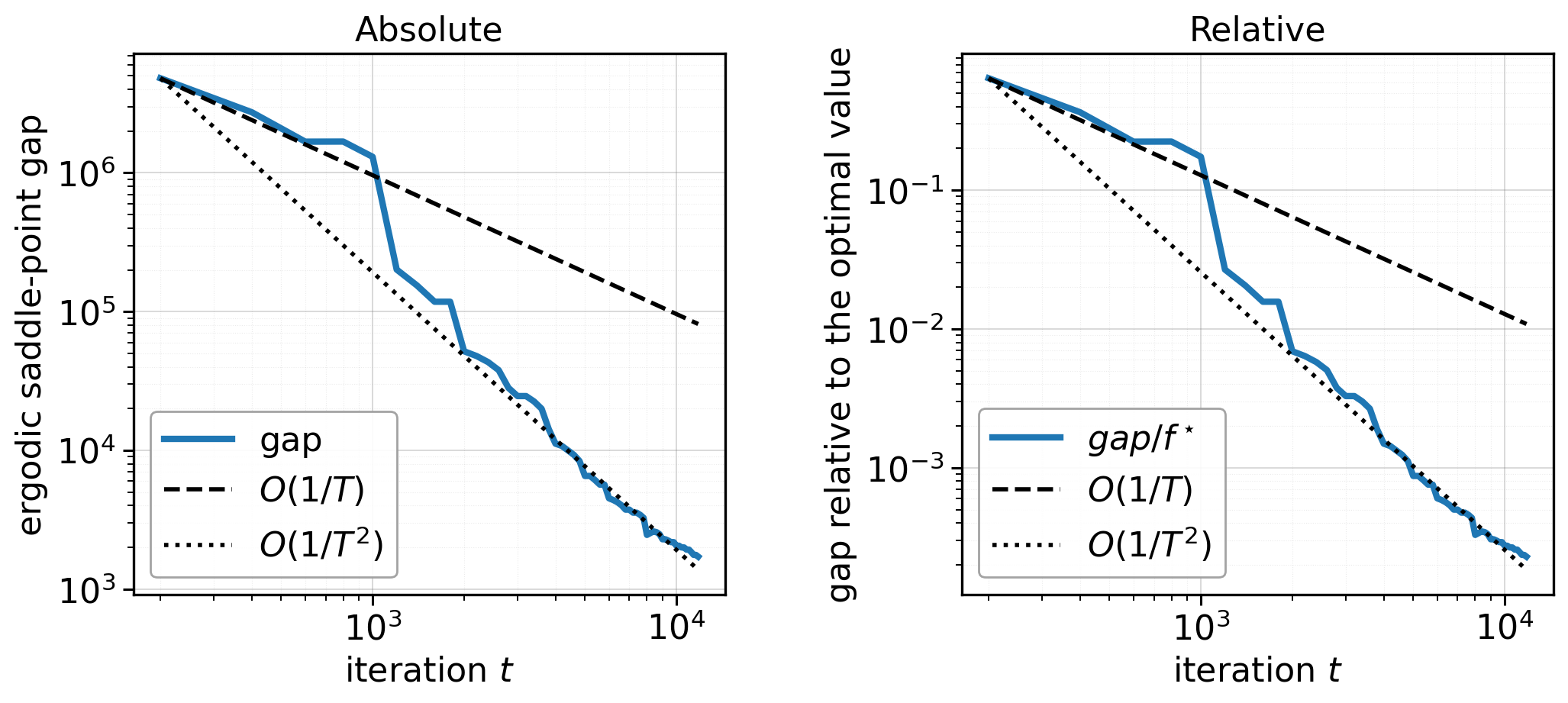}
        \caption{$120\!-\!20\!-\!240$ ($P=10$M).}
        \label{fig:gap-a}
    \end{subfigure}\hfill
    \begin{subfigure}[t]{0.48\linewidth}
        \centering
        \includegraphics[width=\linewidth]{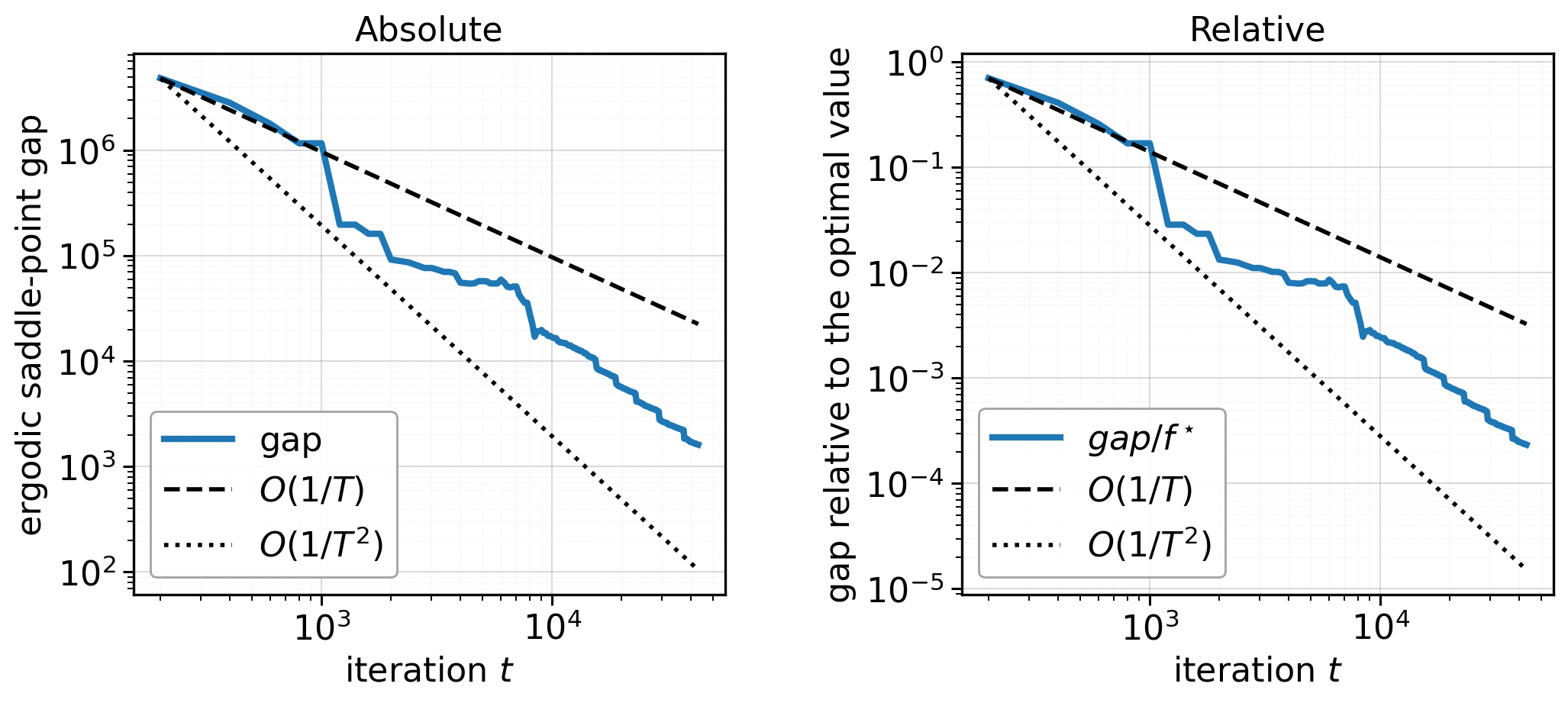}
        \caption{$60\!-\!10\!-\!120$ ($P=25$M).}
        \label{fig:gap-b}
    \end{subfigure}
    \caption{Ergodic saddle-point gap of GPU-MP. Solid curves are the primal--dual gap of $\bar{z}_t$. \emph{left} panels report the absolute gap, \emph{right} panels the gap relative to the optimal value. The observed gap decays faster than $\c O(1/t)$. %
    }
    \label{fig:saddle-point-gap}
\end{figure*}

\textbf{Ergodic saddle-point gap.} Theorem~\ref{thm:convergence-cont-mirror-prox} guarantees that the ergodic saddle-point gap of Mirror-Prox is bounded by $\c O(1/T)$ on the number of iterations $T$. Figure~\ref{fig:saddle-point-gap} compares this guarantee against the ergodic saddle-point gap of GPU-MP observed on two instances "120-20-240-10k" and "60-10-120-7k". On both instances, the observed gap decays faster than the $\c O(1/t)$ slope reference throughout the run. After $t\!=\!10^3$, where the average is still dominated by poor iterates, the curve tracks the $\c O(1/t^2)$ reference closely for the remainder of the run. For example, a log--log fit over iterations $2000$--$7000$ of instance $(a)$ gives a slope of $-2.3$. The same behaviour is observed from the relative duality gap which falls to $2.4\!\times\!10^{-4}$ after $11.8k$ iterations.

\subsection{D6: GPU Design Evaluations and Ablations}

\textbf{Comparison of kernel for edge-load computation.} As we discuss in Appendix~\ref{appendix:implementation-details}, there are two natural GPU designs for the edge-load computation, and we do an experiment to select the best. On \texttt{120-20-240-10k} the difference is significant. The gather kernel takes $1.40$\,ms per call vs $10.04$\,ms for scatter, a $7.2\times$ speedup, which translates into a $5.4\times$ reduction in total time ($19.6$\,s versus $106$\,s over $5000$ iterations). We thus use the gather design throughout, and pay for it with the memory of the edge-to-path incidence list.

\textbf{Single stream vs. two streams.}
We test whether overlapping the $y$--$\lambda$ block with the $x$-block on a second CUDA stream gives significant benefit. Two-stream execution is indeed implementable. Running profiles extracted from the Nsight Systems tool confirms thousands of overlapping kernel launches on distinct streams, e.g., \num{22013} overlapping $\mathrm{grad}_x, \mathrm{grad}_{y\lambda}$ pairs on the 120-20-240-10k instance. However, the benefit is limited, if any. As discussed in Appendix \ref{appendix:implementation-details}, the work that can run in parallel is the $(y,\lambda)$-component, whose share of total GPU kernel time is $<0.5\%$ for large instances. Consequently, even a perfect zero-overhead overlap could save only this small fraction.

Moreover, running two streams has a fixed per-iteration cost due to the cross-stream synchronization required for correctness, which includes event records and waits from the default stream that consumes the outputs of both lanes. This overhead dominates when the instance size is small. Table~\ref{tab:streams} shows the picture clearly. Two streams are slower by $66\%$ and $36\%$ on the two smallest instances, with 1527 and 2290 paths, where the gain from small $(y,\lambda)$-component does not exceed the fixed synchronization cost. On large instances (e.g. two instances with 9.8M and 58.7M paths), the difference falls to within measurement noise. Besides the upper bound of benefit as we mentioned above, at the scale, the GPU saturates. The $x$-component launches in parallel one block per commodity that consumes tens of thousands of blocks. It fully occupies the SMs and leaving no idle capacity for the $(y,\lambda)$-component to execute alongside it. The two-stream execution does not yield a meaningful speedup, and is slower in the small instance. Hence, we use a single stream, as it is simpler and needs no further synchronization.

\begin{table}[]
\centering
\caption{Per-kernel GPU-MP time over $5000$ iterations. %
\label{tab:kernels}}

\resizebox{0.45\textwidth}{!}{%
\begin{tabular}{lrrrr}
\toprule
 & \multicolumn{2}{c}{\texttt{120-20-240-10k}} & \multicolumn{2}{c}{\texttt{250-35-500-60k}} \\
\cmidrule(lr){2-3}\cmidrule(lr){4-5}
Kernel & Time (s) & \% & Time (s) & \% \\
\midrule
Edge load      & 14.03 & 71.4 & 103.35 & 76.1 \\
Gradient w.r.t.\ $x$    &  3.07 & 15.6 &  17.92 & 13.2 \\
Entropic update ($x$)   &  1.79 &  9.1 &  10.30 &  7.6 \\
Ergodic average         &  0.69 &  3.5 &   4.16 &  3.1 \\
$y$--$\lambda$ block    &  0.06 &  0.3 &   0.06 &  0.05 \\
Other (reductions, KKT) &  0.001 & $<0.01$ & 0.004 & $<0.01$ \\
\midrule
Total                   & 19.63 & 100 & 135.79 & 100 \\
\bottomrule
\end{tabular}
}
\end{table}

\begin{table}[]
    \centering
    \caption{\textbf{Ablation Study}: Single- and two-stream designs.}
    \label{tab:streams}
    \footnotesize
    \setlength{\tabcolsep}{5.5pt}
    \renewcommand{\arraystretch}{1.08}
    \begin{tabular}{@{}lrrr@{}}
        \toprule
        \multicolumn{2}{c}{\textbf{Instance}}
        & \multicolumn{2}{c}{\textbf{Runtime (s)}} \\
        \cmidrule(lr){1-2}
        \cmidrule(lr){3-4}
        \text{FC--SC--DS--K}
        & \text{Paths ($P$)}
        & \text{1 stream}
        & \text{2 streams} \\
        \midrule
        10--3--16--100
        & 1\,527
        & \textbf{0.221}
        & 0.367 \\

        10--3--16--150
        & 2\,290
        & \textbf{3.196}
        & 4.358 \\

        120--20--240--10\,000
        & 9\,798\,176
        & 43.520
        & \textbf{43.509} \\

        250--35--500--60\,000
        & 58\,710\,578
        & \textbf{136.467}
        & 136.719 \\
        \bottomrule
    \end{tabular}
\end{table}

\textbf{Parameter sensitivity} For all experiments in this paper, the step size is checked every $200$ iterations, the restart condition every $1000$ iterations, and the adaptive dual box every $2000$ iterations. We use the same configuration of these check intervals for the whole dataset rather than tuning them per instance. 
To see how much this choice matters, we change one interval at a time, keep all other settings at their fixed configurations, and report the change (in \%) in runtime relative to the chosen default in Table~\ref{tab:sensitivity}. For instance, we change the adaptive dual box check interval to do every $1000$ and $4000$ iterations. 
The step-size check interval has a strong effect as it can reduce runtime by $32\%$ or slow it down by $24\%$, depending on the instance.
The method is much less sensitive to the other two intervals. In most cases, changing the restart or dual-box check interval keeps the runtime within about $5\%$ of the default configuration.

\begin{table}[]
\centering
\caption{\textbf{Parameter sensitivity.}}
\label{tab:sensitivity}
\scriptsize
\setlength{\tabcolsep}{3pt}
\begin{tabular}{@{}lrr*{6}{r}@{}}
\toprule
 & & & \multicolumn{2}{c}{Step check} & \multicolumn{2}{c}{Restart check} & \multicolumn{2}{c}{Box check} \\
\cmidrule(lr){4-5}\cmidrule(lr){6-7}\cmidrule(l){8-9}
FC--SC--DS--K & $P$ & Default (s) & 100 & 500 & 500 & 2000 & 1000 & 4000 \\
\midrule
80--15--180--8k    & 8.77M  & 123  & $-5.2$ & $-16.5$ & $+0.0$ & $-2.7$  & $+0.2$ & $+8.2$ \\
50--10--140--8k    & 32.8M  & 359  & $-9.1$ & $-32.6$ & $-4.6$ & $-4.6$  & $+4.8$ & $+0.3$ \\
80--16--200--7k    & 80.0M  & 1587 & $-8.4$ & $+0.1$  & $-1.3$ & $+2.3$  & $+0.1$ & $-0.4$ \\
250--35--500--120k & 117.5M & 676  & $-8.0$ & $+24.6$ & $+4.1$ & $+16.3$ & $-0.3$ & $-0.5$ \\
\bottomrule
\end{tabular}
\end{table}

\begin{figure*}[]
    \begin{subfigure}[t]{0.6\linewidth}
    \vspace{0pt}
        \includegraphics[width=\linewidth,trim={0 0 0 0}]{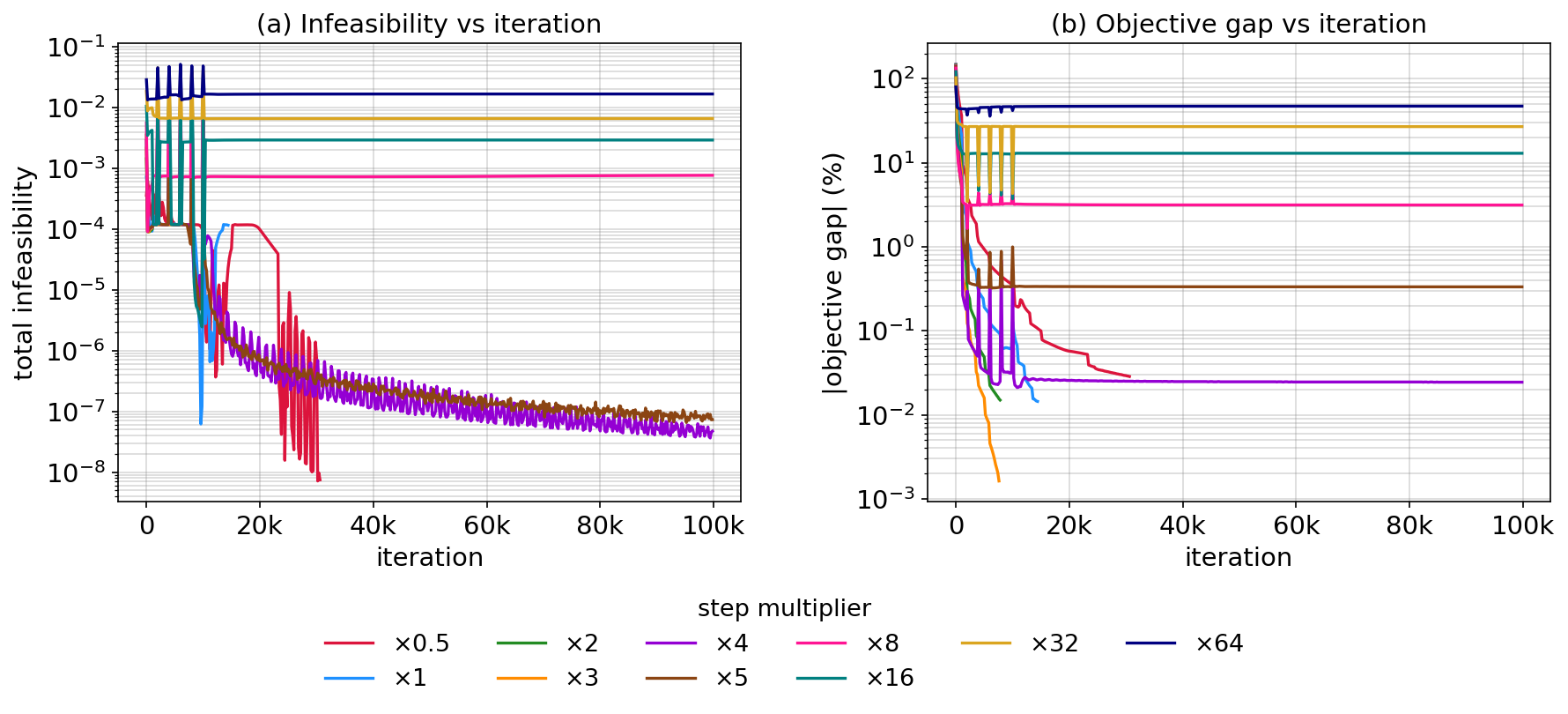}
        \caption{Evolution of Infeasibility (left) and Objective Gap (right)}\label{fig:step-viol-gap}
    \end{subfigure}\hfill
    \begin{subfigure}[t]{0.33\linewidth}
    \vspace{0pt}
    \includegraphics[width=\linewidth,trim={0 0 0 0}]{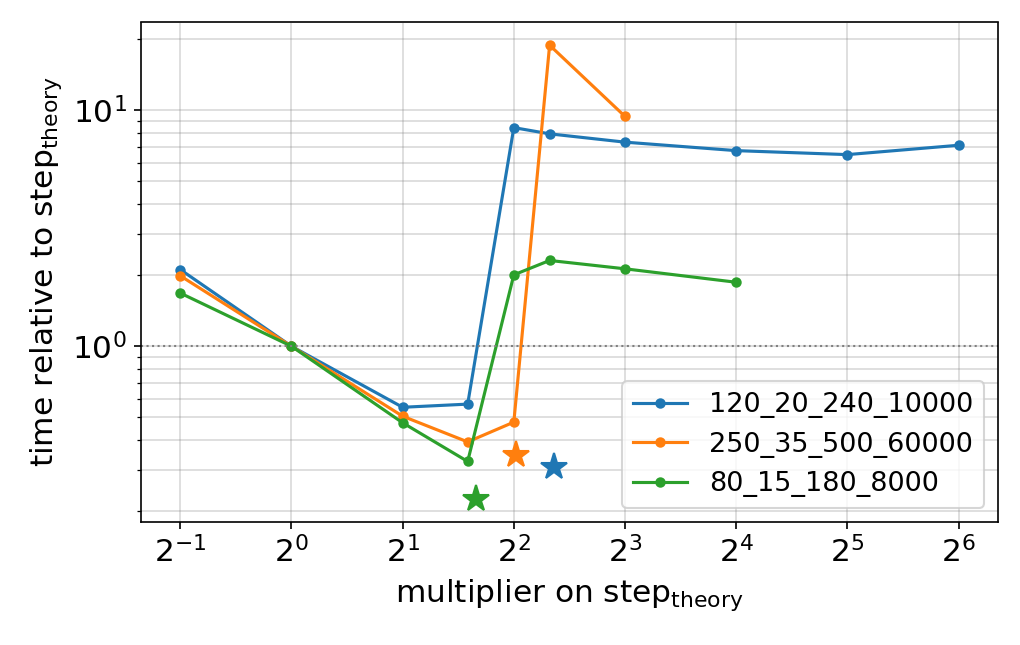}
    \caption{Various fixed steps vs adaptive step.}
    \label{fig:iter_step}
    \end{subfigure}
\caption{\textbf{Step-size Ablation Study}(a): Evaluation of fixed-step effect on FC-SC-DS-K: $120-20-240-10\mathrm{k}$; step multipliers scale the theoretical step. (b): Comparison of execution time for various fixed steps and our adaptive step on three problems. %
}
\label{fig:step-scaling-and-comparison}
\end{figure*}

\textbf{Step size study.} Theorem~\ref{thm:convergence-cont-mirror-prox} requires a step that satisfies $\eta_{\mathrm{theory}} = 1/(\sqrt{2}\, L)$, where $ L$ is the global Lipschitz constant of the operator. Since $ L$ is a worst-case quantity, we ask if, in practice, we can use a larger step size so as to expedite convergence. We explore this question experimentally. Namely, we re-run the same instances for $T\!=\!10^5$ iterations with a step scaled by a multiplier $\alpha \!\in\! \{0.5, 1, 2, 3, 4, 5, 8, 16, 32, 64\}$, and record the trajectory of the gap and of the total infeasibility. Fig.~\ref{fig:step-viol-gap} shows the convergence is achieved well beyond the regime the guarantee covers, but not indefinitely. For $\alpha\! \le\! 4$ the method still reaches the target quality: infeasibility falls below $10^{-7}$ and the objective gap below $0.03\%$. 
At $\alpha\! =\! 5$ the iterates become feasible but the gap stalls at $0.3\%$, an order of magnitude above target.
For $\alpha \ge 8$, both criteria stall. After a brief phase of large oscillations the iterates freeze, and both the gap and the infeasibility stall several orders of magnitude above their converged values. The iterates settle into a cycle far from the optimal solution, and the level at which they settle grows monotonically with the step.

Our adaptive step adjusts the step based on local (iteration trajectory) information, hence can potentially obtain a faster solution. Fig.~\ref{fig:iter_step} demonstrates its advantage, and shows it is better from the best hand-tuned step. The adaptive values are those recorded at the last iteration, and, of course, these steps are varied during the runs. We also observe that while the shape is the same, neither the depth of the ''basin'' nor the location of the ''cliff'' is common to all instances. Therefore, a single hand-chosen step multiplier is unsafe.

\begin{table}[]
    \centering
    \caption{\textbf{Ablation Study:} Effect of adaptive restart.}
    \label{tab:restart}
    \footnotesize
    \setlength{\tabcolsep}{5.5pt}
    \renewcommand{\arraystretch}{1.08}
    \begin{tabular}{@{}lrrr@{}}
        \toprule
        \multicolumn{2}{c}{\textbf{Instance}}
        & \multicolumn{2}{c}{\textbf{Runtime (s)}} \\
        \cmidrule(lr){1-2}
        \cmidrule(lr){3-4}
        \text{FC--SC--DS--K}
        & \text{Paths ($P$)}
        & \text{Restart}
        & \text{No restart} \\
        \midrule
        10--3--16--150
        & 2\,290
        & \textbf{3.181}
        & 3.225 \\

        120--20--240--10\,000
        & 9\,798\,176
        & \textbf{43.520}
        & 47.598 \\

        250--35--500--60\,000
        & 58\,710\,578
        & \textbf{136.467}
        & 136.506 \\
        \bottomrule
    \end{tabular}
\end{table}

\begin{table}[h]
\centering
\scriptsize
\begin{tabular}{lrrr}
\hline
\multicolumn{2}{c}{\textbf{Instance}}  & \multicolumn{2}{c}{\textbf{Runtime (s)}} \\ \hline
\text{FC--SC--DS--K} & \text{Paths ($P$)} & \text{Adaptive dual box} & \text{No adaptive} \\ \hline
10--3--16--100 & 1\,527 & \textbf{0.2} & 2.1 \\
10--3--16--150 & 2\,290  & \textbf{2.3} & 46.4  \\
120--20--240--10k   & 9\,798\,176 & \textbf{43.5}  & \textgreater{} 7200  \\ \hline
\end{tabular}
\caption{\textbf{Ablation Study:} Effect of adaptive dual box}
\label{tab:dual-box}
\end{table}

\textbf{Adaptive restart.} We evaluate our sufficient-decay restart schedule via the ablation in Table~\ref{tab:restart}. The proposed restart reduces runtime in all three tested instances, with improvements ranging from negligible to $8.6\%$ for the instance with $9.8$ million paths. Its overall effect remains modest, as our Slater-point initialization and adaptive dual box place the iterates in a favorable geometry from the start. Indeed, since restart is intended to remove poor transients and re-center the averaging, a well-initialized trajectory leaves less scope for such corrections. Nevertheless, its low overhead and occasional gains justify retaining it as a lightweight safeguard.

\begin{table}[]
\centering
\scriptsize
\begin{tabular}{lrrr}
\hline
\multicolumn{2}{c}{\textbf{Instance}} & \multicolumn{2}{c}{\textbf{Runtime (s)}} \\ \hline
FC--SC--DS--K &  Paths ($P$) &  Warm start &  No warm start \\ \hline
60--10--120--5\,000 & 17\,580\,092  & \textbf{220} & 230 \\
120--20--240--25\,000 & 24\,496\,319 & {291} & \textbf{270} \\
220--30--600--60\,000 & 83\,857\,080 & \textbf{439}  & 440 \\ \hline
\end{tabular}
\caption{\textbf{Ablation Study:} Effect of warm start}
\label{tab:warm-start}
\end{table}

\begin{table}[]
    \centering
    \caption{\textbf{Ablation Study:} Cumulative effect of the practical enhancements.}
    \label{tab:ablation-full}
    \scriptsize
    \setlength{\tabcolsep}{3pt}
    \renewcommand{\arraystretch}{1.08}
    \begin{tabular}{@{}lrrrrrrr@{}}
        \toprule
        \multicolumn{2}{c}{\textbf{Instance}}
        & \multicolumn{3}{c}{\textbf{Enhanced}}
        & \multicolumn{3}{c}{\textbf{Vanilla}} \\
        \cmidrule(lr){1-2}\cmidrule(lr){3-5}\cmidrule(lr){6-8}
        \text{FC--SC--DS--K} & \text{Paths ($P$)}
        & \text{\# Iter} & \text{Time (s)} & \text{ms/it}
        & \text{\# Iter} & \text{Time (s)} & \text{ms/it} \\
        \midrule
        10--3--16--100 & 1\,527
        & \textbf{5\,000} & \textbf{0.201} & 0.040
        & 54\,000 & 2.161 & 0.040 \\
        10--3--16--150 & 2\,290
        & \textbf{55\,000} & \textbf{2.256} & 0.041
        & 302\,000 & 12.044 & 0.040 \\
        120--20--240--10k & 9\,798\,176
        & \textbf{11\,000} & \textbf{43.520} & 3.956
        & - & $>$ 7200 & - \\
        \bottomrule
    \end{tabular}
\end{table}

\begin{table*}[]
\centering
\begin{threeparttable}
\caption{\textbf{Ablation study:} incremental cumulative effect of the practical enhancements.}
\label{tab:ablation-incremental}
\footnotesize
\setlength{\tabcolsep}{3pt}
\begin{tabular}{@{}lrr|cr|rr|rr|rr|rr@{}}
\toprule
\multicolumn{3}{c|}{Instance} & \multicolumn{2}{c|}{Vanilla} & \multicolumn{2}{c|}{+Box} & \multicolumn{2}{c|}{+Step} & \multicolumn{2}{c|}{+Restart} & \multicolumn{2}{c|}{+Warm (Full)} \\ \midrule
FC--SC--DS--K & $P$ & ms/it & \multicolumn{1}{r}{Iter} & Time & Iter & Time & Iter & Time & Iter & Time & Iter & Time \\ \midrule
10--3--16--100 & 1\,527 & 0.042 & \multicolumn{1}{r}{54} & 2.18 & 5 & 0.24 & 5 & 0.23 & 5 & 0.21 & 5 & 0.21 \\
120--20--240--10k & 9\,798\,176 & 3.99 & \multicolumn{2}{c|}{-} & 15 & 59.5 & 12 & 47.8 & 11 & 43.8 & 11 & 43.9 \\
60--10--120--5k & 17\,580\,092 & 9.58 & \multicolumn{2}{c|}{-} & 85 & 809.7 & 25 & 239.0 & 24 & 229.6 & 23 & 220.2 \\
120--20--240--25k & 24\,496\,319 & 11.23 & \multicolumn{2}{c|}{-} & 186 & 2078.6 & 47 & 528.4 & 24 & 270.5 & 26 & 291.9 \\ \bottomrule
\end{tabular}
\end{threeparttable}
\end{table*}

\textbf{Adaptive dual box.} We compare the full enhanced algorithm with a variant that keeps the initial dual bound fixed during the run. In that case, we compute the dual bound as described in Remark~\ref{rem:computable-dual-radius}. As shown in Table~\ref{tab:dual-box}, the adaptive dual box has a large effect as it saves the runtime by about $10\times$ and $20\times$ on the two small instances. While the full enhanced algorithm needs $43.5$ seconds to solve \texttt{120-20-240-10k} instance, the tested variant does not converge within the $2$-hour limit. This is consistent with the analysis of $\|R\|_2$ in Appendix~C2.

\textbf{Warm start.}
Table~\ref{tab:warm-start} reports the total runtime to solve several instances both when the algorithm uses warm start and when it does not. In the later case, we use the initialization at the uniform point instead of the Slater point.
The effect ranges from $0.2-7.8\%$ and does not have a consistent sign.

\textbf{GPU-MP vs. vanilla Mirror-Prox. } 
Finally, we evaluate the cumulative effect of all practical enhancements. We run the enhanced algorithm (Algorithm~\ref{alg:mirror-prox-mcnd-full}) against plain Mirror-Prox (Algorithm~\ref{alg:mirror-prox-mcnd}) with a fixed theoretical step, no dual-box adaptation, no restart, and started at $x_1\!=\!\big(\tfrac{1}{P_k}\mathbf 1_{P_k}, k\in\c K\big)$, $y_1\!=\!0$, $\lambda_1\!=\!0$.
We use instances that the \emph{enhanced} solver finishes fastest, i.e. the cases most favourable to the vanilla baseline, under the same defined stopping criteria, and limit the wall-clock time to 2 hours.

Table~\ref{tab:ablation-full} shows the comparison.
The enhancements leave the per-iteration cost unchanged and reduce the iteration count, thus wall-clock, by $5$--$11\times$ on the two small instances. On \texttt{120-20-240-10k}, the vanilla variant does not converge within the $2$-hour budget, whereas the full solver finishes in $43.5$~s.
The gap partly comes from the initialization (uniform vs.\ Slater-warm start) and the adaptive step size routine, and partly from the loose theoretical dual domain bound (as is computed in $\Call{Init}{\cdot}$, Appendix~\ref{appendix:additional-subroutines}), which results to an increased $\|R\|_2$ and thus forces a tiny step.
For example, the adaptive dual box reduces $\|R\|_2$ from $126930$ to $97.87$ on \texttt{120-20-240-10k}, and from $128266$ to $28.99$ on \texttt{250-35-500-60k}. Since the step scales inversely with $\|R\|_2$, this is several orders of magnitude in the step, e.g. improve from $\num{1.57e-13}$ to $\num{2.04e-10}$ on \texttt{120-20-240-10k}. Clearly, a rough estimation of the multiplier bound makes it far larger than the set containing the optimal multipliers, so the step size becomes unnecessarily smaller. Our adaptive dual box and step size schemes recover a competitive step, which makes the method practical.%

\textbf{Incremental ablation}
Table~\ref{tab:ablation-incremental} provides our incremental ablation. It starts from vanilla Mirror-Prox and adds the enhancements dual box, step size, restart and warm start one at a time. 
The per-iteration cost does not change significantly across variants, so we report the one of full enhanced algorithm and for other variants report the runtime in seconds (s) and number of iterations in thousands (\(\times 10^{3}\)). 
The adaptive dual box brings a significant gain that makes the method work at scale. While vanilla Mirror-Prox does not converge within $2$ hours on any of the three large instances, with the dual box added all three are solved. 
The adaptive step size also helps, especially in large instances. It improves $20\%$ on \texttt{120-20-240-10k} and rises to $3.4\times$ and $3.9\times$ on \texttt{60-10-120-5k} and \texttt{120-20-240-25k}. 
Restart contributes only about $4$--$8\%$ on the two instances with $9.7M$ and $17.5M$ paths, but on \texttt{120-20-240-25k} it saves half of the runtime.
Warm start, added last, changes runtime by at most $8\%$ in either direction.
Overall, the full enhanced algorithm is $3.7\times$ and $7.1\times$ faster than the variant with only adaptive dual box on the two large instances with  $17.5M$ and $24.5M$ paths.

\end{document}